\documentclass[a4paper,10pt]{article}

\usepackage[margin=24mm,top=22mm,bottom=22mm]{geometry}
\usepackage[T1]{fontenc}
\usepackage{lmodern}
\usepackage{amsmath,amssymb,amsthm,mathtools}
\usepackage{graphicx,booktabs,etoolbox,microtype}
\usepackage[numbers,sort&compress]{natbib}
\usepackage[hidelinks]{hyperref}

\newtheorem{theorem}{Theorem}[section]
\newtheorem{proposition}[theorem]{Proposition}
\newtheorem{lemma}[theorem]{Lemma}
\newtheorem{corollary}[theorem]{Corollary}

\newcommand{\E}{\mathbb E}
\newcommand{\Pp}{\mathbb P}
\newcommand{\one}{\mathbf1}
\newcommand{\R}{\mathbb R}
\newcommand{\calH}{\mathcal H}
\newcommand{\calC}{\mathcal C}
\newcommand{\calK}{\mathcal K}
\newcommand{\op}{o_{\Pp}}
\providecommand{\doi}[1]{\href{https://doi.org/#1}{\nolinkurl{#1}}}

\DeclareMathOperator{\Var}{Var}
\DeclareMathOperator{\supp}{supp}

\ifdefined\pdfinfoomitdate\pdfinfoomitdate=1\fi
\ifdefined\pdftrailerid\pdftrailerid{}\fi
\ifdefined\pdfsuppressptexinfo\pdfsuppressptexinfo=15\fi
\hypersetup{pdfauthor={Salim Bouzebda and Samis Trevezas},
  pdftitle={Transition counts, stationary responses and the bootstrap for countable Markov chains},
  pdfcreator={},pdfproducer={}}

\begin{document}
\raggedbottom
\allowdisplaybreaks[2]
\setlength{\abovedisplayskip}{7pt plus 2pt minus 3pt}
\setlength{\belowdisplayskip}{7pt plus 2pt minus 3pt}

\begin{center}
{\LARGE\bfseries Transition counts, stationary responses and the\\[3pt]
bootstrap for countable Markov chains\par}
\bigskip
{\large Salim Bouzebda\textsuperscript{1,*}\qquad Samis Trevezas\textsuperscript{2,3}\par}
\medskip
\begin{minipage}{0.96\linewidth}
\centering\small
\textsuperscript{1}Universit\'e de Technologie de Compi\`egne, Alliance Sorbonne Universit\'e,
Laboratoire de Math\'ematiques Appliqu\'ees de Compi\`egne, 57 avenue de Landshut,
CS 60319, 60203 Compi\`egne Cedex, France\par\smallskip
\textsuperscript{2}Department of Mathematics, National and Kapodistrian University of Athens,
Panepistimiopolis, 15784 Athens, Greece\par\smallskip
\textsuperscript{3}Universit\'e Paris-Saclay, CentraleSup\'elec, MICS,
3 rue Joliot-Curie, 91190 Gif-sur-Yvette, France\par\medskip
\textsuperscript{*}Corresponding author.
\href{mailto:salim.bouzebda@utc.fr}{\texttt{salim.bouzebda@utc.fr}}\qquad
\href{mailto:strevezas@math.uoa.gr}{\texttt{strevezas@math.uoa.gr}}
\end{minipage}
\end{center}

\medskip
\noindent\textbf{Abstract.}
We consider an irreducible positive recurrent Markov chain on a countable state space. 
We mix one unknown transition row with a known finitely supported distribution, 
allowing previously impossible transitions. The stationary response is the right derivative
 of the stationary mean of a bounded reward at zero weight on the proposed distribution.
 From a single trajectory of the original chain we fit the transition matrix using complete
 return cycles. The plug-in estimator can be efficient even when the bootstrap based on the 
same fitted matrix fails. Given the total transition counts, an observed cycle and a cycle 
simulated from the fitted matrix have the same expected count for each transition.
 The excess covariance under the fitted law is a weighted sum of outer products over closed paths
 whose deletion preserves feasibility. In the first-visit comparison, only deletions removing every
 visit to a prescribed state contribute. A finite second moment of the return time yields a mean square
 expansion of the plug-in estimator. Efficiency holds in submodels where the cycle law is differentiable
 in quadratic mean and the mean return time is differentiable. For almost every trajectory, convergence
 of a truncated second moment of the fitted return time characterizes bootstrap validity for all bounded 
stationary means and, equivalently, for all such responses. A finite return-time moment of order five halves
 suffices for every diverging simulation length. This exponent is sharp. Two coupled reversible chains 
have identical return times and estimates of a nonzero response, yet different ranges of valid simulation lengths.



\section{Introduction}\label{sec:intro}

A change in the transition probabilities at a single state of a Markov
chain may affect its stationary distribution on the whole state space.
When the transition matrix is unknown, two questions arise. How accurately
can we estimate the effect of such a change from a single trajectory?
Can we also use the estimated matrix to reproduce the sampling
fluctuations of the estimator?

At each visit to a given state, let the chain use a proposed transition
row with probability $t$ and its original row otherwise. We call the
right derivative of a stationary mean at $t=0$ the \emph{stationary
response}. The proposed row may assign positive probability to
transitions which cannot occur under the original law.

Consider, for instance, a queue which, when empty, can receive at most
one customer at the next observation time. A proposed admission rule
would occasionally allow three customers to enter together. How would
this affect the long-run proportion of time with exactly one customer
in the queue? Although the transition from zero to three is absent from
the observations, the queue may reach three during a busy period.
Even busy periods in which the queue never reaches three provide
information about the last part of the passage from three to zero.

We shall see that the empirical transition matrix can yield an efficient
estimator of the response even when simulation from the same matrix
fails to reproduce its limiting distribution.

\citet[pp.~899--900]{DiaconisDurrett2001} express the effect of changing
one row of a finite chain in terms of a ratio of expected occupation
times. We recover this ratio in the information bound for an unknown
matrix on a countable state space. Even for two states the stationary
law alone gives little information about the response. If the probability
of switching states is $p\in(0,1)$ at both zero and one, the stationary
law is uniform for all $p$. On mixing the row at zero with a unit mass
at one, the derivative of the stationary probability of one at mixing
weight zero is $(1-p)/(4p)$.

The bootstrap question arises already for a single stationary probability. In their
discussion of open problems, \citet[Section~6(a), p.~331]{AthreyaFuh1992} ask when their
Method~I, which generates a trajectory from the empirical transition matrix, succeeds or
fails for stationary probabilities and for hitting-time distributions. Their Theorem~4
concerns transition probabilities. For stationary probabilities their Theorems~6 and~7
use Method~II, which resamples complete cycles. We address the stationary
part of their question for fixed finite collections of states and, more
generally, bounded stationary means. For fits based on complete return
cycles we give a necessary and sufficient condition for almost sure
conditional validity. When the fit includes the
terminal incomplete cycle, Supplementary Proposition~B.1 gives a
criterion in probability and identifies the additional restriction
used for averages over all departure times.

\subsection{Main results}

Fit the transition matrix by relative frequencies over complete cycles
between visits to the state where the change is proposed. We estimate the
response by evaluating it at this matrix on the visited set. The known
replacement row has finite support. Its destinations need only be
accessible under the original law, possibly after several steps.

Fix a table of transition counts and consider two ways of obtaining
one cycle. Choose
an ordered sample of cycles uniformly among those giving this table and
retain its first cycle. Now simulate a cycle from the fitted matrix.
The two cycles have the same expected counts. Theorem~\ref{thm:covariance}
expresses the excess covariance of the simulated counts as a sum of
outer products of count vectors of closed paths. The weight of each
rooted path is proportional to the number of compatible samples after
its deletion divided by its length.

Every removable closed path contributes to the excess variance of the
cycle length. For the first-visit estimate of the mean reward from a
proposed destination until the next return, the same argument gives a
much smaller sum. Only deletions removing \emph{all} visits to the
destination contribute (Proposition~\ref{lem:cuts}). When we average
over samples, the probability of missing a fixed destination in every
cycle decreases exponentially. This yields the mean square bound in
Lemma~\ref{lem:cutbound}. Conditioning on the counts then identifies the
first-order term of the plug-in estimator. With a finite second moment of the return time,
the estimator attains the information bound in the local models of
Theorem~\ref{thm:main}, whether we observe a fixed number of cycles
or a fixed number of transitions.

Among the weights of Proposition~\ref{prop:visits}, first visits minimize
the asymptotic variance. The covariance matrix for all visits minus
that for first visits has nonnegative entries but can be indefinite.
For a difference of two responses the variance ordering can reverse.

For the bootstrap let $m$ denote the number of observed cycles and $N$
the number of simulated transitions. Write $Q$ and $\widehat Q_m$ for
the original and fitted cycle laws, $L$ for the return time and $Qh$
for the mean of a function $h$ under $Q$. For $N\to\infty$ the bootstrap
is conditionally valid almost surely for the stationary mean of
every fixed bounded reward if and only if
\begin{equation*}
 \widehat Q_m[L(L\wedge\sqrt N)]\longrightarrow QL^2 .
\end{equation*}
Theorem~\ref{thm:boot} shows that the same condition characterizes
validity for the family of stationary responses. It suffices to check
the bootstrap for the mass of the return state alone. The criterion
also gives a choice of $N$ based on the observations
(Corollary~\ref{cor:adaptive}). For estimation of the response, another
possibility is to resample one projected value per observed cycle.
Corollary~\ref{cor:resample} justifies this procedure under the second
moment assumption alone.

A return-time moment of order five halves suffices for every diverging
simulation length (Theorem~\ref{thm:moment}). No smaller exponent suffices,
even for reversible chains with at most four possible successors per
state. The condition is not necessary for an individual chain.
In Section~\ref{sec:tree} we follow a walk on a binary tree and record
either its vertex or its distance from the root, distinguishing one
additional branch in both cases. The two chains have identical return
times whose moment of order five halves is infinite
(Theorem~\ref{thm:tree}). The estimates of a particular nonzero
response agree at every sample size. For this response
any diverging $N$ works on the radial chain. On the tree the exact range
is $N=o(\log^6 m)$ (Corollary~\ref{cor:cutoff}). For a simulation as long
as the original trajectory the conditional fluctuations on the tree
are larger by a factor of order $\sqrt{\log m}$.

How long must a simulation be for its validity to imply validity at all
diverging lengths? Theorem~\ref{thm:all} gives a sufficient choice,
$N=\lceil m^{4/3}\rceil$, and relates this question to convergence of
the covariance matrix of the transition counts in the sum of absolute
entries. The distinction between a fixed pair of edges and the full
matrix is made precise in Proposition~\ref{prop:local} and
Corollary~\ref{cor:modelvar}. In the family of birth and death chains
of Section~\ref{sec:birth}, length $m$ always works under the second
moment assumption, even when the fitted second moment is almost surely
unbounded along a subsequence. Corollary~\ref{cor:birth} explains why
the order $m\log\log m$ suffices in this family.

\subsection{Relation to previous work}

\emph{Changing a transition row.}
Perturbation formulae for finite and denumerable chains were developed by
\citet{Schweitzer1968} and \citet{Altman2004}, among others. For differentiation of
stationary means and likelihood ratio methods see \citet{HeidergottHordijkWeisshaupt2006}
and \citet{GlynnOlvera2019}. \citet{CaoYuanQiu1996} give a single-path sensitivity
formula for finite chains. \citet[Algorithm~1c]{CaoWan1998} estimate potential
differences from passage times and accumulated costs. Here a proposed transition may be
impossible under the original law, so that a likelihood ratio for the proposed change
need not exist. What we need is that each destination can be reached by some path. The
local models used for inference concern the unknown original matrix, not the change.

\smallskip\noindent
\emph{First and successive visits.}
For a single starting state, \citet[Theorem~10 and Appendix~A.7]{SinghSutton1996} compare
first and every visit in estimating the expected reward up to absorption. For mean
passage times, \citet[Theorem~2]{Zazanis2007} obtains the exact asymptotic variance
ratio. In the first version of their paper, \citet[Proposition~2]{MouQian2024} give the
asymptotic covariance matrix for returns from every visit in a Markov reward process. In
our problem, the stationary mean and the mean length are estimated on the same trajectory
as the returns. The corresponding terms disappear from the variance differences after
projection. A coupling of paths at a marked visit then gives a convex order for the
accumulated weights at departures from each state.

\smallskip\noindent
\emph{Conditioning on transition counts.}
For deterministic rewards, \citet[Theorem~2 and (23)]{GruenewaelderObermayer2011}
condition a first-visit estimator on initial and transition counts.
\citet{CheikhiRusso2023} compare direct estimation of returns and estimation using
transitions in finite Markov reward processes. The argument closest to ours is that of
\citet{MouQian2026}, for independent trajectories in a finite absorbing reward process.
Their Lemma~11 expresses the difference between a fitted value and a conditional mean as
a sum over singular cuts. Their Lemma~12 bounds the first absolute moment of this
difference by the probability that every trajectory misses the target, multiplied by the
expected sum of absolute residuals along a path from the target. Their Lemma~13 uses interpolation, the bounds on all moments of the
trajectory length in their condition~(2) and the coverage condition~(13). The first bound of our Lemma~\ref{lem:cutbound} has the same form as
their Lemma~12.

The state space here may be infinite and we assume only a finite second
moment of the return time. To pass to a mean square bound, we combine
a deterministic inequality for each table (Lemma~\ref{lem:cutbound})
with normalization by the mean cycle length. The cycles come from one
trajectory, a case mentioned by \citet[p.~38]{MouQian2026} as a possible
extension. A maximal inequality handles the random number of cycles
completed by a given time. Finally, marking two transitions gives the
covariance identity \eqref{eq:covariance}. In the first-visit comparison
a deleted loop must account for every visit to the destination.
Every removable loop contributes to the excess variance of the return
time. This distinction explains how the bootstrap can fail when the
estimator is efficient.

\smallskip\noindent
\emph{Loop measures and multiple regeneration.}
Weighting a rooted loop by the reciprocal of its length and accounting for the multiplicities
of periodic words are classical in the theory of Markov loop measures
\cite[Propositions~5.1 and~5.2]{Lawler2018}. For the law of the Eulerian
network generated by a Poisson ensemble of loops see
\citet[Proposition~4.1 and Section~6.2]{LeJan2015}. For equiprobability
of loop configurations conditional on edge counts see
\citet[pp.~407--409]{LeJan2017}. The weights in \eqref{eq:covariance}
involve a prescribed number of excursions from one state. On averaging,
the ratio of the numbers of compatible samples after and before deletion
gives the product of the transition probabilities around the loop times
the probability that at least one of the observed cycles meets it
(Lemma~\ref{lem:loop}).

For finite chains,
\citet[Theorem~1 and the remarks following it]{CalvinGlynnNakayama1999}
obtain a minimum variance unbiased estimator of a mixed moment by averaging over
permutations of regenerative cycles, and discuss the bias of nonlinear combinations. The
response is such a nonlinear functional. See also \citet{CalvinNakayama2000} for
simulation with several regeneration sequences. In Section~\ref{sec:projection}
we recover the correction of \citet{CalvinNakayama2015} by taking the passages between
regeneration states as the transitions. The full table in our problem
retains the transitions within these passages.

\smallskip\noindent
\emph{Efficient estimation.}
For efficient estimation of the stationary law and of joint laws of a fixed number
of consecutive observations see \citet{Penev1991}, \citet{GreenwoodWefelmeyer1995} and
\citet{SchickWefelmeyer2002}. See also \citet[Example~3]{BickelKwon2001} and the
discussion by Greenwood, Schick and Wefelmeyer on p.~904 for the use of empirical
transitions in estimating a function of three observations.
\citet{MullerSchickWefelmeyer2001} use known linear restrictions on stationary laws to
improve estimators. Their blockwise procedure \cite{MullerSchickWefelmeyer2026} uses
growing blocks and a fixed number of restrictions. Here a return path may have
arbitrarily many transitions. The restrictions are the equalities of the probabilities of
tuples of paths with equal total counts. We show that these equalities determine the
whole orthogonal complement of the score space. This also leads to a least squares
estimate of the information bound.

In finite dimension, the matrix delta method applies to smooth functionals at an
irreducible transition matrix \cite{GavrilopoulosTrevezasVotsi2026}. For inference on
value functions and policy gradients in models with actions see \citet{ZhuDongLam2024},
\citet{KallusUehara2020} and \citet{Liao2022}. In our setting the fitted matrix acts on a
random finite subset of the state space. The projection argument requires no uniform
approximation of the transition rows.

\smallskip\noindent
\emph{Simulation from estimated transitions.}
The asymptotic distribution of empirical transition probabilities on a denumerable space
goes back to \citet{Derman1956}. For finite chains \citet{KulpergerPrakasaRao1989}
studied simulation from empirical transition probabilities and \citet{Fuh1993} compared
bootstrap confidence intervals in small samples. For finite controlled chains,
\citet[Theorem~1]{SuBanerjeeKlabjan2026} give sufficient conditions for
almost sure conditional consistency of the bootstrap for transition
probabilities when the simulated and observed trajectories have the same
length. \citet{WangLiWuJing2026} treat the value of a policy over a finite horizon. On a
finite state space the second moment of the return time is a continuous function of the
matrix near an irreducible one with the same support. Thus, for a fixed finite irreducible
chain, the fit based on complete cycles satisfies \eqref{eq:C} and gives
first-order bootstrap validity for every diverging simulation length.

\citet{DattaMcCormick1995} obtained
second-order accuracy for the bootstrap of a sample mean under a conditional nonlattice
assumption. \citet{Horowitz2003} simulates from an estimated transition density and
compares the errors with those of the block bootstrap. The occupation of a given state is
a lattice statistic. On a countable space
\citet[Theorem~1]{Kulperger1999} mixes empirical rows with an auxiliary kernel. Fitting
on complete cycles gives an irreducible matrix on the visited set without smoothing.
Irreducibility of this matrix alone gives no control of its return-time tails.

\smallskip\noindent
\emph{Resampling of cycles.}
Resampling complete cycles preserves the path between successive returns. For additive
functionals see \citet{DattaMcCormick1993} and \citet{BertailClemencon2006}. Under a
finite second moment of the return time, \citet[Theorem~2.1]{Radulovic2004} shows that a
central limit theorem for the sample mean carries over to the renewal bootstrap in
probability. For uniform limit theorems and for $U$-processes see \citet{Ciolek2016} and
\citet{SoukariehBouzebda2023}, respectively. The two reversible chains of
Section~\ref{sec:tree} show what can change when a new path is generated transition by
transition.

\subsection{Organization of the paper}

Section~\ref{sec:cycles} introduces the response, the information bound and
the estimators based on successive visits. Section~\ref{sec:projection}
derives the covariance and first-visit identities and identifies the
projection obtained by conditioning on transition counts. In
Section~\ref{sec:inference} we prove the mean square expansions and give a
variance estimator and a resampling procedure. Section~\ref{sec:boot}
characterizes the validity of the Markov bootstrap.
Section~\ref{sec:loops} derives the moment condition by averaging over
closed paths. Sections~\ref{sec:tree} and~\ref{sec:birth} determine the
valid simulation lengths on the tree and for birth and death chains,
respectively. Section~\ref{sec:queue} returns to the queue and
Section~\ref{sec:discussion} discusses the choice of inferential procedure.
The supplementary material treats local experiments and risk in
Appendix~A, the terminal excursion in Appendix~B and visit weights
in Appendix~C. Appendix~D gives the proof of Theorem~\ref{thm:birth}.

\section{The response and the information bound}\label{sec:cycles}

Let $P=(p_{ij})_{i,j\in E}$ be an unknown irreducible positive recurrent transition
matrix on a countable set $E$ with invariant probability $\pi$. We observe the successive
states, including the initial state, so that every transition is recorded. We fix a state
$a$, a bounded real function $f$ on $E$ and a known probability row $q$ of finite
support. Let $P_t$ agree with $P$ off row $a$, with
\begin{equation*}
 (P_t)_a=(1-t)p_a+tq,\qquad 0\le t<1.
\end{equation*}
We write $\theta=\pi f$ and $S=S(P)=\left.(d/dt)\pi_{P_t}f\right|_{t=0+}$. The derivative
is taken from the right, since we allow $p_{aj}=0$ when $q_j>0$.

Starting from $a$, let $L$ be the first strictly positive return time to $a$ and $Q=Q_P$
the law of the complete cycle $C=(X_0,\ldots,X_L)$. Unless otherwise specified, sums over
times in a cycle range from $0$ to $L-1$. Let $\calC$ denote the countable set of such
words, including words of probability zero. Write $Qh$ for the expectation of a cycle
function $h$. Powers of functions are taken pointwise. Thus $Qh^2=\sum_c h^2(c)Q(c)$ and
$(Qh)^2$ denotes the square of the mean. We use $N_{ij}$ for the number of $i$ to $j$
transitions, $N_i=\sum_jN_{ij}$ and $Y=\sum_{s<L}f(X_s)$. By the cycle formula for the
invariant law and conditioning on the departure state,
\begin{equation*}
 Q(c)=\prod_{ij}p_{ij}^{N_{ij}(c)},\qquad M=QL=1/\pi_a,\qquad
 \mu_i=QN_i=M\pi_i,\qquad QN_{ij}=\mu_i p_{ij}.
\end{equation*}
For estimation we assume throughout that
\begin{equation}\label{eq:moment}
 QL^2<\infty .
\end{equation}
We impose no aperiodicity condition. For a chain starting at $i$ put
$\tau_a=\inf\{s\ge0:X_s=a\}$ and define
\begin{equation*}
 U_{ij}=\E_i\sum_{s<\tau_a}\one_{\{X_s=j\}},\qquad
 d_i=\E_i\tau_a,\qquad g(i)=\E_i\sum_{s<\tau_a}\{f(X_s)-\theta\}.
\end{equation*}
In particular $U_{a\cdot}=0$ and $g(a)=d_a=0$. All these quantities are finite by
positive recurrence. Put $\nu=\delta_a+p_aU$, $\nu^{\,q}=\delta_a+qU$ and $M_q=1+qd$.
The first visit to $a$ contributes $\delta_a$. Conditional on the first step to $j$, the
mean occupation measure for the rest of the cycle is $U_{j\cdot}$, independently of $t$.
Thus the cycle occupation measure is $(1-t)\nu+t\nu^{\,q}$, of mass $(1-t)M+tM_q<\infty$
by finite support. Every original edge remains possible. This proves positive recurrence
and irreducibility of $P_t$. Normalizing the measure and differentiating the ratio at
zero, using $\nu^{\,q}(f-\theta)=f(a)-\theta+qg$, gives
\begin{equation}\label{eq:responsecycle}
 \pi_{P_t}=\frac{(1-t)\nu+t\nu^{\,q}}{(1-t)M+tM_q},
 \qquad S=\frac{f(a)-\theta+qg}{M}.
\end{equation}

\subsection{The plug-in and first-visit estimators}

Let $C_1,\ldots,C_m$ be the complete cycles after the first visit to $a$, $F_m$ their
empirical measure and $\mathcal T_m=(n_{ij})$ their total transition counts. Put
$n_i=\sum_j n_{ij}$, $E_m=\{i:n_i>0\}$, $M_m=F_mL$ and
\begin{equation*}
 \widehat p_{ij}=n_{ij}/n_i \quad(i,j\in E_m),\qquad
 \widehat P_m=(\widehat p_{ij})_{i,j\in E_m},\qquad \widehat Q_m=Q_{\widehat P_m}.
\end{equation*}
Each visited state communicates with $a$ along observed paths. Since $\sum_j n_{ji}=n_i$,
the invariant mass at $i$ equals $n_i/(mM_m)$ and
\begin{equation}\label{eq:balance}
 \widehat Q_mN_i=F_mN_i,\qquad \widehat Q_m L=M_m,\qquad
 \widehat\theta_m=\pi_{\widehat P_m} f=F_mY/M_m .
\end{equation}
Multiplying the first identity by $\widehat p_{ij}$ also gives
$\widehat Q_mN_{ij}=F_mN_{ij}$, since departures from $i$ have law $\widehat p_i$ under
the fitted chain. Under the fitted law we set counts involving unvisited states to zero.

Write $\calK=\supp(q)\setminus\{a\}$. If $\calK\subseteq E_m$, our estimate is
$\widehat S_m=S(\widehat P_m)$. In \eqref{eq:responsecycle} use $\widehat\theta_m,M_m$
and solve for $\widehat g(a)=0$ and
\begin{equation*}
 \widehat g(i)=f(i)-\widehat\theta_m+\sum_{j\in E_m\setminus\{a\}}\widehat p_{ij}\widehat g(j),
 \qquad i\in E_m\setminus\{a\}.
\end{equation*}
Uniqueness follows from absorption at $a$ on the finite visited set.

For $j\ne a$, let $T_j$ be the first hitting time of $j$ in a cycle, with $T_j=\infty$ if
the cycle misses $j$. Put
\begin{equation*}
 A_j=\one_{\{T_j<L\}},\quad D_j=(L-T_j)_+,\quad
 Y_j=\sum_{T_j\le s<L}f(X_s),\quad H_j=Y_j-\theta D_j .
\end{equation*}
The empty sum and $(L-\infty)_+$ are both zero. With $\alpha_j=QA_j>0$, the strong Markov
property gives
\begin{equation}\label{eq:firsthit}
 \theta=QY/M,\qquad d_j=QD_j/\alpha_j,\qquad h_j:=g(j)=QH_j/\alpha_j .
\end{equation}
Substitution of $F_m$ for $Q$ in \eqref{eq:firsthit} and then in \eqref{eq:responsecycle}
defines the first-visit estimator $\widetilde S(F_m)$. We set both estimates to zero if a
required destination is absent or if there is no complete cycle. For $m\ge1$ the
probability of missing a destination is at most $\sum_{j\in\calK}(1-\alpha_j)^m$.

\subsection{Information per cycle and per transition}

Write $L^2_0(Q)$ for the space of centred square integrable functions of a cycle. The
score space $\calH$ in $L^2_0(Q)$ consists of the functions
\begin{equation}\label{eq:space}
 B_b=\sum_{ij}N_{ij}b_{ij},\qquad
 \sum_j p_{ij}b_{ij}=0,\qquad \sum_{ij}\mu_i p_{ij} b_{ij}^2<\infty .
\end{equation}
First regard the right side of \eqref{eq:responsecycle} for $S$ as a function of the
cycle moments in \eqref{eq:firsthit}. At this stage the cycle law need not come from a
transition matrix. Along $dQ_u=(1+u h)\,dQ$, with $h$ bounded and $Qh=0$, denote
derivatives at zero by a dot. The quotient rule gives
\begin{equation*}
 \dot M=Q(hL),\qquad \dot\theta=Q[h(Y-\theta L)]/M,\qquad
 \dot h_j=\frac{Q[h(H_j-A_jh_j)]}{\alpha_j}-d_j\dot\theta .
\end{equation*}
Since $M\dot S=\sum_{j\in\calK}q_j\dot h_j-\dot\theta-S\dot M$, we have $\dot S=Q(h\phi)$ with
\begin{equation}\label{eq:phihit}
 \phi=\frac1M\sum_{j\in\calK}\frac{q_j}{\alpha_j}(H_j-A_jh_j)
 -\frac{M_q}{M^2}(Y-\theta L)-\frac S M(L-M).
\end{equation}
The coefficient of $\dot\theta$ in $M\dot S$ is $-1-qd=-M_q$. By \eqref{eq:firsthit},
$Q\phi=0$, and $|\phi|\le C L$ for a finite constant $C$. Here and below $C$ in
inequalities may change from line to line. For a function $v$ with $P|v|<\infty$ put
$\Delta v(i,j)=v(j)-(Pv)(i)$. Define
\begin{align}
 r_i&=(qU)_i/\mu_i,\qquad c_i=r_i-M_q/M,\nonumber\\
 \psi(i,j)&=c_i\Delta g(i,j)-S\Delta d(i,j),\qquad
 \Phi=\frac1M\sum_{s<L}\psi(X_s,X_{s+1}).\label{eq:gradient}
\end{align}
For $i\ne a$, $r_i$ is the ratio of the expected numbers of visits to $i$ before the
return to $a$ when the first step has law $q$ and when it has law $p_a$, respectively.
For a finite chain and $q=\delta_j$ with $j\ne a$, this is the occupation ratio in the
perturbation formula of \citet[p.~900]{DiaconisDurrett2001}. Indeed,
$U_{ji}/\mu_i=\Pp_j(T_i<\tau_a)/\alpha_i$, where $T_i$ includes a possible visit at time
zero. We shall recover this ratio by projection.

Write $\Pi_{\calH}$ for orthogonal projection onto $\calH$ and
$\Var_{p_i}(g)$ for the variance of $g(X_1)$ starting at $i$.
For inference we vary the unknown matrix $P$ and keep $q$ fixed.
Let $P_u$ be an irreducible positive recurrent submodel on $E$ through
$P$, with $u$ in a neighbourhood of zero in $\R^p$ and cycle law $Q_u$.
Regularity means that the normalized error centred at the local parameter
has the same limit for every $u=h_k/\sqrt k$ with $h_k\to h$, where $k$
counts cycles or transitions in the respective experiment. Efficiency
means attainment of the Gaussian convolution bound
\cite[Chapters~8 and 25]{vdV1998}.

\begin{theorem}\label{thm:main}
Under \eqref{eq:moment}, consider all such submodels for which $Q_u$
is differentiable in quadratic mean at zero with score $s$ and
$Q_uL=M+u^{\,\mathsf T}Q(Ls)+o(\|u\|)$ as $u\to0$. Then $\calH$ is the
closed tangent space, $\Phi=\Pi_{\calH}\phi$ is the canonical gradient, and
\begin{equation}\label{eq:aslin}
 \widehat S_m-S=F_m\Phi+o_{L^2}(m^{-1/2}),\qquad
 \widetilde S(F_m)-S=F_m\phi+o_{L^2}(m^{-1/2}).
\end{equation}
The plug-in estimator is regular and efficient relative to these submodels. For $m$
cycles and for $n$ transitions with a fixed initial distribution, respectively,
\begin{align*}
 \sqrt m\,(\widehat S_m-S)&\ \Longrightarrow\ \mathcal N(0,V_C),&
 V_C&=Q\Phi^2,\\
 \sqrt n\,(\widehat S_{K_n}-S)&\ \Longrightarrow\ \mathcal N(0,V_{\mathrm{time}}),&
 V_{\mathrm{time}}&=M V_C=\sum_{ij}\pi_i p_{ij}\psi^2(i,j),
\end{align*}
where $K_n$ is the number of complete cycles after the first visit to $a$ by time $n$.
With $W_s=\sum_{j\in\calK}(q_j/\alpha_j)\one_{\{T_j\le s\}}$, the gain per cycle is
\begin{equation}\label{eq:gain}
 Q\phi^2-Q\Phi^2
  =\frac1{M^2}Q\sum_{s<L}(W_s-r_{X_s})^2\Var_{p_{X_s}}(g).
\end{equation}
\end{theorem}

The proof starts with the linear expansion of the first-visit estimator.
Conditional expectation given the transition counts preserves the score
component of its linear term. To remove the orthogonal component we use
differences of path tuples having the same counts. There remains a
discrepancy between the conditional expectation and the plug-in.
Formula~\eqref{eq:count} restricts this discrepancy to deletions leaving
no visit to the proposed destination. Sections~\ref{sec:projection}
and~\ref{sec:inference} use this restriction to prove \eqref{eq:aslin}.

The projection replaces $W_s$ by its mean over departures from $X_s$.
Thus \eqref{eq:gain} vanishes precisely when the current state determines
the accumulated weight at almost every visit with positive conditional
variance of $g(X_{s+1})$. Section~\ref{sec:countdown-example} gives a
simple example. In the queue of Section~\ref{sec:queue} the variance
reduction relative to first visits is $41.14\%$.

The expansions in \eqref{eq:aslin} at the fixed law require only
\eqref{eq:moment}. Supplementary Appendix~A proves efficiency and
clarifies the role of the derivative of $Q_uL$. For $q=\delta_a$ and
$f=\one_{\{j\}}$ with $j\ne a$, this derivative condition is necessary
for regularity of the plug-in based on complete cycles (Supplementary
Proposition~A.2). The same response suffices to test bootstrap validity
in Theorem~\ref{thm:boot}. The quadratic risk limits are pointwise,
as the example in Supplementary Appendix~A.6 shows.

\subsection{Passages starting at successive visits}\label{sec:visits}

A cycle visiting $i$ several times gives several observations of the reward up to the
return to $a$. They have a common terminal part. We compare the use of these observations
with the use of the first one alone.

Write $T_{i,k}$ for the $k$th visit to $i\in\calK$ before $L$, with $T_{i,1}=T_i$ and
missing times set to infinity. For each $i$ fix a bounded sequence of nonnegative weights
$(w_{ik})_{k\ge1}$ with $w_{i1}=1$. Put
\begin{align*}
 A_i^{\,w}&=\sum_{k=1}^{N_i}w_{ik},&
 D_i^{\,w}&=\sum_{k=1}^{N_i}w_{ik}(L-T_{i,k}),&
 Y_i^{\,w}&=\sum_{k=1}^{N_i}w_{ik}\sum_{s=T_{i,k}}^{L-1}f(X_s).
\end{align*}
At each visit before $L$, the strong Markov property gives the law of the remaining path
as that of the chain from $i$ stopped at $a$. Hence, with $\beta_i^{\,w}=QA_i^{\,w}$,
\begin{equation*}
 QD_i^{\,w}=\beta_i^{\,w} d_i,\qquad Q(Y_i^{\,w}-\theta D_i^{\,w})=\beta_i^{\,w} h_i .
\end{equation*}
This gives the estimator
\begin{equation*}
 \widetilde S_w(F_m)=\frac1{M_m}\left\{f(a)-\widehat\theta_m+
 \sum_{i\in\calK}q_i\frac{F_mY_i^{\,w}-\widehat\theta_m F_mD_i^{\,w}}{F_m A_i^{\,w}}\right\}
\end{equation*}
with the same convention for missing visits. We use $\mathrm F$ for
$w_{ik}=\one_{\{k=1\}}$ and $\mathrm O$ for $w_{ik}=1$. Thus
$\widetilde S_{\mathrm F}=\widetilde S$ and $\widetilde S_{\mathrm O}$ uses all
overlapping passages.

Let $T_i^+$ be the first positive return time to $i$ and put
\begin{equation*}
 \rho_i=\Pp_i(T_i^+<\tau_a),\qquad
 \sigma_i^2=\Var_i\left(\sum_{s<\tau_a}\{f(X_s)-\theta\}\right).
\end{equation*}
For $i\ne j$ let $H_{ij}=\Pp_i(T_j<\tau_a)$ and $b_{i\mid j}=Q(T_i<T_j\wedge L)$. Here
$T_j$ under $\Pp_i$ denotes the first hitting time of $j$. Define the symmetric matrix
$\Gamma$ on $\calK$ by
\begin{align}
 \Gamma_{ii}&=\frac{\rho_i\sigma_i^2}{\alpha_i},\nonumber\\
 \Gamma_{ij}&=\frac{H_{ij}H_{ji}}{\alpha_i\alpha_j}
      \left(b_{i\mid j}\sigma_i^2+b_{j\mid i}\sigma_j^2\right),\qquad i\ne j .
 \label{eq:visitmatrix}
\end{align}

We compare the limiting variances for the different visit rules. The mixed terms in
\eqref{eq:visitmatrix} enter the comparison when the replacement row has several
destinations.

\begin{proposition}\label{prop:visits}
Under \eqref{eq:moment}, the plug-in and any finite collection of the weighted
estimators, centred at $S$ and multiplied by $\sqrt m$, have a joint Gaussian limit.
Denote the limiting variance for weights $w$ by $V_w$, so that $V_{\mathrm F}=Q\phi^2$.
Then
\begin{equation*}
 V_C\le V_{\mathrm F}\le V_w,\qquad
 V_w\le V_{\mathrm O}\quad\text{if } w_{i,k+1}\le w_{ik}\text{ for all }i,k .
\end{equation*}
For the vector of responses to the rows $(\delta_i)_{i\in\calK}$, the limiting covariance
matrix for all visits minus that for first visits is $\Gamma/M^2$. For the given row $q$,
\begin{equation}\label{eq:visitgain}
 V_{\mathrm O}-V_{\mathrm F}
 =\frac1{M^2}\sum_{i,j\in\calK}q_iq_j\Gamma_{ij}.
\end{equation}
Let $V^{\,(k)}$ correspond to using the first $k$ visits to each destination with unit
weights. Then $V^{\,(k)}\uparrow V_{\mathrm O}$ from $V^{\,(1)}=V_{\mathrm F}$. If
$\rho_i\sigma_i^2>0$ for some $i\in\calK$, every increase is strict. Otherwise
$V_{\mathrm F}=V_{\mathrm O}$. For $n$ transitions and the $K_n$ complete cycles, the
covariance matrix of the Gaussian limit on the scale $\sqrt n$ is multiplied by $M$.
\end{proposition}

Supplementary Appendix~C proves the proposition by comparing the accumulated weights in
convex order at departures from each state. A mixed term in \eqref{eq:visitmatrix}
vanishes if one of the two states cannot be reached from the other before hitting $a$.

For estimating $d_i$ alone, the overlapping and first-visit asymptotic variances have
ratio $1+\rho_i$ when $\Var_i(\tau_a)>0$ \cite[Theorem~2, (15)]{Zazanis2007}. For the
stationary response with $q=\delta_i$, the variance difference is
$\rho_i\sigma_i^2/(M^2\alpha_i)$. Estimating $\theta$ and $M$ from the same cycles
contributes to both variances.

The sign of the coefficients matters. On $\{a,i,j\}$ let each state lead to either of the
other two with probability $1/2$. Take $f(a)=f(i)=-1/2$ and $f(j)=1$. Then $\theta=0$,
$M=3$, $g(i)=0$ and $g(j)=1$. The first-step equations give $\sigma_i^2=1/3$ and
$\sigma_j^2=1/6$. Since $\rho_i=\rho_j=1/4$, $\alpha_i=\alpha_j=3/4$ and
$H_{ij}=H_{ji}=b_{i\mid j}=b_{j\mid i}=1/2$,
\begin{equation*}
 \Gamma=\frac1{18}\begin{pmatrix}2&2\\2&1\end{pmatrix},\qquad
 \frac1{M^2}(1,-1)\Gamma(1,-1)^{\,\mathsf T}=-\frac1{162}.
\end{equation*}
Thus for the difference between the two responses to $\delta_i$ and $\delta_j$, estimated
on the same trajectory, using all visits gives a smaller limiting variance than using
first visits.

The matrix $\Gamma$ compares two rules applied to the observed cycles.
We turn to a different covariance comparison, between a simulated cycle
and an observed cycle conditional on the transition counts. Its sign
will hold for every linear combination of edge rewards.

\section{Conditioning on transition counts}\label{sec:projection}

To compare the two cycle laws we mark two arrivals at the same state.
If the arrivals belong to different cycles we can exchange their
continuations. If they belong to the same cycle the intervening segment
is a closed path. We first use these operations to compare covariances
and first-visit estimates. We then study the effect of conditioning on
a function of the entire cycle.

\subsection{Two laws on paths with the same mean counts}

Fix a table $n=(n_{xy})$ of $m$ complete cycles. Let $A_m(n)$ be the number of
ordered $m$-tuples of cycle words with this table, with value zero for an
infeasible table. Write $\E_n$ for expectation under the uniform law on
these tuples. This is the conditional law given $\mathcal T_m=n$ whenever the
table has positive probability, since each tuple has probability
$\prod_{xy}p_{xy}^{n_{xy}}$. For the distribution of the counts at a fixed
path length see \citet[formula~(8)]{Whittle1955}. By exchangeability and
\eqref{eq:balance}, $\E_n N_{xy}(C_1)=n_{xy}/m=\widehat Q_m N_{xy}$.

For an edge reward $w$ put $Y_w=\sum_{xy}w_{xy}N_{xy}$. A loop is a word
$\gamma=(x_0,\ldots,x_l=x_0)$ of length $|\gamma|=l\ge1$ avoiding $a$.
Write $N(\gamma)$ for its transition counts. Sums over $\gamma$ are over
distinct rooted words, so rotations giving the same word are counted only
once. For rewards $v,w$ let
\begin{equation*}
 \mathcal D_{m,n}(v,w)=\operatorname{Cov}_{\widehat Q_m}(Y_v,Y_w)
       -\operatorname{Cov}_n(Y_v(C_1),Y_w(C_1)).
\end{equation*}
All quantities in the next theorem are finite for a fixed feasible table.
The fitted chain is finite and irreducible, and only rewards on observed
edges enter the formula.

\begin{theorem}\label{thm:covariance}
For every feasible table of $m$ cycles,
\begin{equation}\label{eq:covariance}
 \mathcal D_{m,n}(v,w)=
 \frac{2}{m A_m(n)}
 \sum_\gamma\frac{Y_v(\gamma)Y_w(\gamma)}{|\gamma|}
                     A_m(n-N(\gamma)).
\end{equation}
In particular the difference of the two covariance matrices of the
transition counts is positive semidefinite and has nonnegative entries.
A reward has equal variances under the two laws exactly when its sum
vanishes on every loop whose deletion leaves a feasible table.
\end{theorem}

A loop may use observed transitions and still have coefficient zero.
For instance, in the word $a,i,j,j,i,a$ deletion of $i,j,i$ would leave
the transition $j,j$ disconnected from $a$. To prove the theorem, we first determine the mean reward after
a specified transition by solving the fitted first-step equations.

\begin{proof}
\emph{The reward after a marked transition.}
Give all occurrences of each transition distinct labels. There are
$Z=D(n)A_m(n)$ labelled tuples, where $D(n)=\prod_{xy}n_{xy}!$.
For a label $e$ ending at $j$, let $S_e$ be the sum of rewards $w$
strictly after $e$ until the end of its cycle. Write $H_e$ for the sum
of $S_e$ over the $Z$ labelled tuples.
Let $R_e$ be the sum of $Y_w(\lambda)$
over pairs $(\lambda,\eta)$ consisting of an unrooted labelled loop
containing $e$ and an ordered tuple of $m$ cycles using all remaining
labels. We claim that $H_e+R_e$ is constant over the arrivals at $j$.

Take two such arrivals $e,e'$. When they belong to different cycles,
interchanging the two paths after these arrivals is an involution which
reverses $S_e-S_{e'}$. In the same cycle with $e$ first, the difference
is the reward on the segment from just after $e$ through $e'$. Delete
this segment. It gives a loop containing $e'$ but not $e$. Conversely,
read such a loop from just after $e'$ through $e'$ and insert it after
$e$ in the remaining tuple. Reversing the order of the arrivals changes
the sign. Pairs with both labels on the loop cancel in $R_{e'}-R_e$.
Thus $H_e-H_{e'}=R_{e'}-R_e$.

\emph{Identification of the common value.}
Write $Z u_j$ for this value. At $a$ both terms are zero. At $j\ne a$
each arrival has a successor and each departure has a predecessor.
Consequently the sum of the $H_e$ over arrivals is the sum over
departures plus $Z\sum_y n_{jy}w_{jy}$. The sums of the $R_e$ agree
since every loop has as many arrivals as departures at $j$. Hence
\begin{equation}\label{eq:marked}
 H_e+R_e=Z u_j,\qquad
 u_j=\sum_{y\in E_m}\widehat p_{jy}(w_{jy}+u_y)\quad(j\ne a),\qquad u_a=0 .
\end{equation}
Absorption at $a$ identifies $u_j$ as the fitted mean reward from $j$
up to the first hit of $a$.

\emph{Two marked transitions.}
Write $v_s=v_{X_sX_{s+1}}$ and similarly for $w_s$. Put
$J_{v,w}=\sum_{0\le s<t<L}v_sw_t$. By exchangeability,
$\sum_e v(e)H_e=mZ\E_n J_{v,w}(C_1)$. Under the
fitted law the expected reward following a transition to $j$ is $u_j$.
By \eqref{eq:balance},
$\sum_{ij}n_{ij}v_{ij}u_j=m\widehat Q_m J_{v,w}$. Multiplying
\eqref{eq:marked} by $v(e)$ and summing over labels now gives
\begin{equation*}
 mZ\{\widehat Q_m J_{v,w}-\E_n J_{v,w}(C_1)\}
   =\sum_e v(e)R_e=\sum_{(\lambda,\eta)}Y_v(\lambda)Y_w(\lambda).
\end{equation*}
Add the equality with $v,w$ interchanged. The
diagonal contribution $\sum_s v_sw_s$ and the products of the means
agree under the two laws. Finally each unrooted labelled loop has exactly
$|\lambda|$ possible roots, even if its vertex word is periodic. Each
specified rooted word and remaining tuple admit $D(n)$ joint labellings.
Dividing by the number of roots and cancelling $D(n)$ proves
\eqref{eq:covariance}. The remaining assertions follow by taking
individual edge indicators and by setting $v=w$.
\end{proof}

The connection with the classical loop measure can be written explicitly.
Introduce variables $\mathbf z=(z_{xy}:x,y\in E_m)$, put
$\mathbf z^n=\prod_{xy}z_{xy}^{n_{xy}}$ and denote coefficient extraction
by $[\mathbf z^n]$. Let $Z^\circ=(z_{xy})_{x,y\ne a}$. Set $F=\sum_c\mathbf z^{N(c)}$,
summing over first-return words in $E_m$, and
$\partial_v=\sum_{xy}v_{xy}z_{xy}\partial/\partial z_{xy}$.
The formal power series identity $-\log\det(I-Z^\circ)=
\sum_{l\ge1}\operatorname{tr}((Z^\circ)^l)/l$ enumerates rooted loops
with weight $1/l$ \cite[Proposition~5.2]{Lawler2018}. Thus
\begin{equation*}
 \frac{m A_m(n)}2\mathcal D_{m,n}(v,w)
 =[\mathbf z^n]\Big\{F^m\partial_v\partial_w
             \big[-\log\det(I-Z^\circ)\big]\Big\}.
\end{equation*}
Indeed the two derivatives multiply each monomial by the two loop
rewards, while $[\mathbf z^{n-N(\gamma)}]F^m=A_m(n-N(\gamma))$.
The latter coefficient imposes the feasibility requirement in
\eqref{eq:covariance}.

\subsection{First visits and all visits}

For $j\ne a$ with $d=n_j>0$, denote by $\widetilde u_j$ the average reward
from the first visit to $j$ to the end of the cycle over the cycles
visiting $j$. Write $\overline u_j$ for the corresponding average over
all $d$ visits, and $v_j(x,y)=\one_{\{y=j\}}$. Formula~\eqref{eq:marked} leads to two different sums, depending on
whether we mark every arrival or only the first one.

\begin{proposition}\label{lem:cuts}
With $u_j$ as in \eqref{eq:marked},
\begin{align}
 u_j-\E_n\overline u_j&=\frac{m}{2d}\mathcal D_{m,n}(v_j,w),
 \label{eq:allgap}\\
 u_j-\E_n\widetilde u_j
 &=\frac1{A_m(n)}\sum_{\gamma:N_j(\gamma)=d}
      \frac{Y_w(\gamma)}{|\gamma|}A_m(n-N(\gamma)).
 \label{eq:count}
\end{align}
Thus $\E_n\overline u_j\le\E_n\widetilde u_j\le u_j$ for $w\ge0$.
\end{proposition}
\begin{proof}
Sum \eqref{eq:marked} over the $d$ arrivals. Each loop contributes its
reward once per arrival on the loop. Removing labels gives
\eqref{eq:allgap} by \eqref{eq:covariance}. To pass to first visits,
let $k$ count the cycles hitting $j$ in a labelled tuple. Denote by $e_0$
their first arrivals at $j$ and by $e$ all arrivals. Then
\begin{equation*}
 d\widetilde u_j-\sum_e S_e=\frac1k\sum_{e_0,e}(S_{e_0}-S_e).
\end{equation*}
Sum over tuples. For distinct cycles the interchange in the preceding
proof preserves $k$ and the first arrival $e_0$, giving cancellation.
In the same cycle a distinct $e$ follows $e_0$. Deleting the segment
through $e$ leaves a tuple still visiting $j$ in $k$ cycles. Conversely,
given such a tuple and a labelled loop through $j$, one can choose any
of the $k$ first arrivals for insertion and any arrival at $j$ on the
loop for its last edge. For each remaining tuple $\eta$ the number of
insertion sites cancels its own factor $1/k$. Thus
\begin{equation*}
 \sum_{\text{labelled tuples}}\left(d\widetilde u_j-\sum_e S_e\right)
 =\sum_{(\lambda,\eta)}N_j(\lambda)Y_w(\lambda)
   \one_{\{\eta\ \mathrm{visits}\ j\}} .
\end{equation*}
The sum of the $R_e$ over arrivals is the same sum without the indicator.
In the difference, $\eta$ avoids $j$, whence $N_j(\lambda)=d$.
Division by $dZ$ and removal of the labels prove \eqref{eq:count}.
The inequalities follow by retaining the corresponding terms for $w\ge0$.
\end{proof}

For the word $a,i,j,j,i,a$ and unit reward, the two remaining lengths at
$j$ are three and two. Thus $\E_n\overline u_j=5/2$ and $\E_n\widetilde u_j=3$.
The fitted equations $u_i=1+u_j/2$ and $u_j=1+(u_i+u_j)/2$ give $u_j=6$. Formula~\eqref{eq:count} isolates the
case of a remaining tuple avoiding $j$. This is the singular case in the
first-visit comparison of \citet[Lemmas~11 and~12]{MouQian2026}.
In Section~\ref{sec:inference} we exploit its probability of occurrence.

\emph{Two regeneration states.}
One can recover the correction of \citet[Theorem~6.1, equation~(12)]{CalvinNakayama2015}
by recording only passages between visits to $\{a,j\}$. Represent each
observed passage by a distinct labelled edge bearing its total reward.
Equivalently, insert a different intermediate vertex on each edge and
place the reward on the first step. The fitted chain then chooses an
outgoing passage uniformly with replacement. Conditioning uses every
passage once. Suppose there are $k>0$ passages from $a$ to $j$ and
$r$ from $j$ to $j$, the latter with rewards $z_1,\ldots,z_r$.
If $r=0$ the correction vanishes. For a specified subset of $s$ returns,
$1\le s\le r$, the weight of the deleted loop in the labelled sum,
before multiplication by $2/m$, is
\begin{equation*}
 (s-1)!\frac{(k+r-s-1)!}{(k+r-1)!}
 =\int_0^1 x^{s-1}(1-x)^{k+r-s-1}\,dx .
\end{equation*}
Indeed there are $(s-1)!$ cyclic orders. After ordering the departures
from $a$ and the $k$ exits from $j$, the $r$ returns are placed in
$k$ ordered lists in $(k+r-1)!/(k-1)!$ ways. Deletion replaces $r$ by
$r-s$. Summing the integral over subsets containing one specified return
gives $1/k$, and over those containing two specified returns gives
$1/\{k(k+1)\}$. Thus for $S_l=\sum_i z_i^l$ the variance difference is
$2(S_2+S_1^2/k)/\{m(k+1)\}$, as in their comparison of the two second
moment estimates. In \eqref{eq:covariance} the conditioning is on the
original transition counts and a deleted loop can visit any number of states.

\subsection{The space of transition scores}\label{sec:scores}

Write $\|h\|_Q^2=Qh^2$ and let $\mathcal F_s^{\,X}$ be generated by the path up to
$s\wedge L$. For an array $b$ as in \eqref{eq:space}, the variables
$\one_{\{s<L\}}b_{X_sX_{s+1}}$ are martingale differences with respect to
$(\mathcal F_{s+1}^{\,X})_{s\ge0}$. Their second moments sum to
$\sum_{ij}\mu_i p_{ij}b_{ij}^2$, since $QN_{ij}=\mu_i p_{ij}$. Thus the partial sums
converge in $L^2(Q)$ to $B_b$ and
\begin{equation*}
 \|B_b\|_Q^2=\sum_{ij}\mu_i p_{ij}b_{ij}^2 .
\end{equation*}
Centring each row with respect to $p_i$ is an orthogonal projection in the weighted space
on the right. Consequently the space of row-centred arrays is closed, as is its isometric
image $\calH$. Bounded row-centred arrays with finitely many nonzero rows give a dense
set of scores. Indeed, one may first restrict the rows and truncate the entries, then
apply this projection.

\subsection{Finite relations among paths}

Paths with the same initial state and transition counts have the same probability. This
is the partial exchangeability of \citet{DiaconisFreedman1980}. By concatenating complete
cycles we obtain such paths with fixed initial state $a$. We use the resulting equalities
to identify all directions orthogonal to the scores.

Consider two ordered tuples $(c_1,\ldots,c_k)$ and $(c'_1,\ldots,c'_k)$ of
positive-probability cycles with the same total counts. The number of cycles is
determined by the departures from $a$. Associate with the pair the function
\begin{equation}\label{eq:contrasts}
 D(C)=\sum_{\ell=1}^k\left\{
 \frac{\one_{\{C=c_\ell\}}}{Q(c_\ell)}
 -\frac{\one_{\{C=c'_\ell\}}}{Q(c'_\ell)}\right\}.
\end{equation}
These finite relations suffice to describe the entire orthogonal complement.

\begin{lemma}\label{lem:relations}
The closed span of the functions \eqref{eq:contrasts} is the orthogonal complement of
$\calH$ in $L^2_0(Q)$.
\end{lemma}
\begin{proof}
Each $D$ is centred. For $B_b$ in \eqref{eq:space}, $Q(DB_b)$ is the difference of the
sums of $B_b$ over the two tuples and is therefore zero. Conversely, let $h\in L^2_0(Q)$
be orthogonal to every $D$.

\smallskip\noindent
\emph{Representation by edge counts.}
Let $N(c)=(N_{ij}(c))_{ij}$ and take any finite list of positive-probability cycles. A
real linear relation among their count vectors is a linear combination of integer
relations. Indeed, only finitely many edges occur on this list, so Gaussian elimination
gives a rational basis of the null space. In an integer relation the coefficients sum to
zero, since $\sum_jN_{aj}(c)=1$. By separating positive and negative coefficients and
repeating words with their multiplicities we recover two tuples as in
\eqref{eq:contrasts}. Orthogonality to $D$ gives the same relation among the values
$h(c)$.

It follows that $N(c)\mapsto h(c)$ defines a linear functional on the span of these
vectors over all positive-probability words. Extend a basis of this span to one of the
space of finitely supported edge arrays, setting the functional to zero on the additional
basis elements. Its values $\kappa_{ij}$ on the coordinate vectors give
\begin{equation*}
 h(c)=\sum_{ij}N_{ij}(c)\kappa_{ij}\qquad (Q(c)>0).
\end{equation*}

\smallskip\noindent
\emph{Centring the increments.}
For each $i\ne a$ choose a positive-probability path from $a$ to $i$ with no intermediate
visit to $a$. Conditional on this prefix, the remaining sum of $\kappa$ has the law of
the sum from $i$ until the first hit of $a$. It is square integrable, since the prefix
has fixed cost and $Qh^2<\infty$. Denote its mean by $u_i$ and put $u_a=0$. The Markov
property gives
\begin{equation*}
 \E[h(C)\mid\mathcal F_s^{\,X}]
   =\sum_{t<s\wedge L}\kappa_{X_tX_{t+1}}+u_{X_{s\wedge L}},
\end{equation*}
where the identity at $s=0$ uses $Qh=0$. Hence the successive differences are
$\one_{\{s<L\}} b_{X_s X_{s+1}}$ with $b_{ij}=\kappa_{ij}+u_j-u_i$. The conditional mean
of each difference is zero. Since every state occurs with positive probability as a
departure state, each row of $b$ is centred. Since the stopped path determines $C$ in the
limit, this conditional expectation martingale converges to $h(C)$ in $L^2$.
Orthogonality of its differences gives
\begin{equation*}
 \sum_{ij}\mu_i p_{ij}b_{ij}^2
   =\sum_{s\ge0}\E\big[\one_{\{s<L\}} b_{X_sX_{s+1}}^2\big]
   =Qh^2 .
\end{equation*}
The terms in $u$ telescope along the cycle. Thus $h=B_b\in\calH$ without any separate
integrability assumption on $\kappa$. Taking orthogonal complements proves the lemma.
\end{proof}

The following assertion will also be used for the bootstrap, where the cycle law changes
with the observations.

\begin{proposition}\label{prop:projection}
For every $h\in L^2_0(Q)$,
\begin{equation}\label{eq:projection}
 \sqrt m\,\{\E[F_mh\mid\mathcal T_m]-F_m\Pi_{\calH}h\}
 \xrightarrow{L^2}0 .
\end{equation}
\end{proposition}
\begin{proof}
For the projected part the assertion is exact, since $mF_mB_b=\sum_{ij}n_{ij}b_{ij}$. We
first bound the conditional average of a single contrast $D$ in \eqref{eq:contrasts}.
Write $\mathbf c,\mathbf c'$ for the two tuples and put
\begin{equation*}
 \mathcal A(z_1,\ldots,z_k)=
 \frac{\one_{\{(z_1,\ldots,z_k)=\mathbf c\}}}{\prod_{\ell=1}^k Q(c_\ell)}
 -\frac{\one_{\{(z_1,\ldots,z_k)=\mathbf c'\}}}{\prod_{\ell=1}^k Q(c'_\ell)} .
\end{equation*}
For $m\ge k$ average $\mathcal A(C_{i_1},\ldots,C_{i_k})$ over the $(m)_k=m!/(m-k)!$
ordered choices of distinct indices and denote the average by $U_m$. Fix the cycles at
the other indices. Either both tuples give the prescribed total table or neither does. In
the first case each tuple probability cancels its denominator. It follows that
$\E[U_m\mid\mathcal T_m]=0$.

Integrating $\mathcal A$ over all arguments but the $\ell$th under the product law gives
\begin{equation*}
 \mathcal A_\ell(z)=\frac{\one_{\{z=c_\ell\}}}{Q(c_\ell)}
          -\frac{\one_{\{z=c'_\ell\}}}{Q(c'_\ell)} .
\end{equation*}
Then $Q\mathcal A_\ell=0$, $\sum_\ell \mathcal A_\ell=D$, and the kernel
\begin{equation*}
 \mathcal A_0(z_1,\ldots,z_k)=\mathcal A(z_1,\ldots,z_k)-\sum_{\ell=1}^k \mathcal A_\ell(z_\ell)
\end{equation*}
has conditional mean zero given any one argument. Its average over the same ordered
choices is $U_m-F_mD$, since each index occurs equally often in each position. Two terms
in this average have zero covariance if they share at most one observation, by
conditioning on the shared observation when there is one. For $k\ge2$ only $O(m^{2k-2})$
pairs remain, and for $k=1$ the remainder vanishes. Boundedness of $\mathcal A_0$ gives
\begin{equation*}
 \|\E[F_mD\mid\mathcal T_m]\|_2\le\|F_mD-U_m\|_2=O(m^{-1}).
\end{equation*}
The constant can be chosen uniformly if the words are fixed and their probabilities stay
bounded away from zero.

Put $v=h-\Pi_{\calH}h$. By Lemma~\ref{lem:relations}, for every $\epsilon>0$ there is a
finite linear combination $D'$ of contrasts with $\|v-D'\|_Q<\epsilon$. Independence and
contraction of conditional expectation give
\begin{equation*}
 \sqrt m\,\|\E[F_mv\mid\mathcal T_m]\|_2
 \le \|v-D'\|_Q+\sqrt m\,\|\E[F_mD'\mid\mathcal T_m]\|_2 .
\end{equation*}
Let $m\to\infty$ and then $\epsilon\downarrow0$.
\end{proof}

\subsection{Projection of the first-visit influence function}

For representations of solutions of Poisson's equation by sums up to a return time and
the associated martingales, see \citet[Theorem~2]{GlynnInfanger2024}. For computable
bounds under Lyapunov conditions on general Harris chains see \citet{GlynnLinLiu2026}.
Here we need the sum of the second moments of the increments over one cycle.

First-step conditioning gives $(I-P)g=f-\theta$ and $(I-P)d=1-M\one_{\{a\}}$. At $a$
these equations follow from $Q(Y-\theta L)=0$ and $QL=M$. Telescoping along the cycle
yields
\begin{equation*}
 \sum_{s<L}\Delta g(X_s,X_{s+1})=Y-\theta L,\qquad
 \sum_{s<L}\Delta d(X_s,X_{s+1})=L-M.
\end{equation*}
The stopped increments on the left are precisely those of the conditional expectations of
the two right sides given $\mathcal F_s^{\,X}$. Indeed, for $0<s<L$ the expected
remaining centred reward and length are $g(X_s)$ and $d(X_s)$. At $s=0$ both conditional
expectations of the centred totals are zero. The first increments are therefore
$f(a)-\theta+g(X_1)=\Delta g(a,X_1)$ and $1-M+d(X_1)=\Delta d(a,X_1)$. By
\eqref{eq:moment} their martingale differences therefore have finite total second moment,
even when $g,d$ are unbounded.

Starting the reward sum at $T_j$ gives $H_j-A_jh_j$, with value zero on a missed visit.
Substitute these sums in \eqref{eq:phihit} to obtain
\begin{equation*}
 M\phi=\sum_{s<L}\big\{(W_s-M_q/M)\Delta g(X_s,X_{s+1})
                       -S\Delta d(X_s,X_{s+1})\big\}.
\end{equation*}
Here $W_s$ is known at time $s$. By the strong Markov property at $T_j$,
\begin{equation*}
 Q\sum_{s<L}\one_{\{X_s=i,\ T_j\le s\}}=\alpha_j U_{ji},\qquad
 Q\sum_{s<L}\one_{\{X_s=i\}}W_s=(qU)_i=\mu_i r_i .
\end{equation*}
In particular $W_s$ and $r_i$ both lie in $[0,\sum_{j\in\calK}q_j/\alpha_j]$. Replacing
$W_s$ by $r_{X_s}$ in the last representation of $M\phi$ gives $M\Phi$ by
\eqref{eq:gradient}. The bounded coefficients and finite total second moments above imply
$\Phi\in\calH$.

To check orthogonality, for $B_b$ in \eqref{eq:space} put
$\eta_i=\sum_j p_{ij}\Delta g(i,j)b_{ij}$. In the inner product of the two martingale
sums, terms at different times are orthogonal. Conditioning the remaining terms on the
path through the departure time gives
\begin{equation*}
 M Q[(\phi-\Phi)B_b]=
 \sum_i\eta_i\, Q\sum_{s<L}\one_{\{X_s=i\}}(W_s-r_i)=0 .
\end{equation*}
The sums are absolutely convergent by Cauchy--Schwarz and the preceding second moment
bounds. Thus $\Phi=\Pi_{\calH}\phi$. The same martingale isometry applied to
$M(\phi-\Phi)$ gives \eqref{eq:gain}. Applying the isometry of Section~\ref{sec:scores} to $M\Phi=B_\psi$ gives $M Q\Phi^2=\sum_{ij}\pi_i p_{ij}\psi^2(i,j)$.

\section{The empirical transition matrix}\label{sec:inference}

The plug-in may differ from the conditional mean of the first-visit estimator even on a
single cycle. For example, for distinct states $a,i,j$ the counts of $a,i,j,i,a$
determine the entire word. The observed duration from $j$ is two. Under the fitted law
each visit to $i$ leads to $a$ or $j$ with equal probabilities, so the mean duration from
$j$ is four. With $q=\delta_j$ and $f=\one_{\{a\}}$, both procedures use
$\widehat\theta_1=1/4$ and $M_1=4$. Thus the plug-in minus the conditional mean is
$-(4-2)/16=-1/8$.

\subsection{The cost of a missing visit}

For $w=1$ denote the difference in \eqref{eq:count} by $D^{\,\mathrm{cut}}_{j,m}$,
setting it to zero if $j$ is absent. Write $p_\gamma$ for the product of the
transition probabilities around $\gamma$ and $h_\gamma$ for the probability
that a $Q$-cycle meets a vertex of $\gamma$. For a fixed $j$, the first-visit comparison only involves loops through $j$. Their mean
contribution decreases exponentially in the number of cycles, as in
\citet[Lemma~12]{MouQian2026} for independent absorbed trajectories. The second bound
below holds for every table and allows us to pass to squares.

\begin{lemma}\label{lem:cutbound}
For every fixed $j\ne a$,
\begin{equation*}
 \E D^{\,\mathrm{cut}}_{j,m}\le(1-\alpha_j)^m d_j,\qquad
 D^{\,\mathrm{cut}}_{j,m}\le 2m^2 M_m^2 .
\end{equation*}
Moreover, writing $\Delta_m=\widehat S_m-\E[\widetilde S(F_m)\mid\mathcal T_m]$, we have
\begin{equation}\label{eq:squarecut}
 |\Delta_m|^2\le 8\|f\|_\infty^2 m^2\sum_{j\in\calK}q_j D^{\,\mathrm{cut}}_{j,m}.
\end{equation}
\end{lemma}
\begin{proof}
\emph{Mean length lost in conditioning.}
A loop can be inserted in a residual tuple precisely when it meets it.
Indeed, one may then insert the loop at a common vertex. Otherwise the
combined counts have a component disconnected from $a$. Multiply
\eqref{eq:count} for $w=1$ by $A_m(n)\prod_{xy}p_{xy}^{n_{xy}}$ and
sum over feasible tables. After deletion the $m$ cycles must avoid $j$
but at least one must meet $\gamma$. Since $j\in\gamma$, we obtain
\begin{equation*}
 \E D^{\,\mathrm{cut}}_{j,m}
 =\sum_{\gamma\ni j} p_\gamma\{(1-\alpha_j)^m-(1-h_\gamma)^m\}.
\end{equation*}
Recall $\rho=\rho_j=\Pp_j(T_j^+<\tau_a)$ from Section~\ref{sec:visits} and
$b_i=\E_j[(T_j^+)^i\one_{\{T_j^+<\tau_a\}}]$ for $i=1,2$.
Rerooting at $j$ gives
\begin{equation*}
 \sum_{\gamma\ni j}p_\gamma=\frac{b_1}{1-\rho}\le d_j,\qquad
 \sum_{\gamma\ni j}|\gamma|p_\gamma
 =\frac{b_2}{1-\rho}+\frac{b_1^2}{(1-\rho)^2}=:c_j^{\,\mathrm{cut}} .
\end{equation*}
In fact, for a loop visiting $j$ exactly $r$ times, the proportion of
distinct rotations starting at $j$ is $r/|\gamma|$, including periodic
words. Concatenate $r$ first returns to $j$ before hitting $a$ and
integrate their total length and its square, each divided by $r$.
This gives $b_1\rho^{r-1}$ and $b_2\rho^{r-1}+(r-1)b_1^2\rho^{r-2}$,
respectively, omitting the second term for $r=1$. The inequality follows
from $(1-\rho)d_j=\E_j(T_j^+\wedge\tau_a)$. Also
$b_2\le\E_j\tau_a^2\le QL^2/\alpha_j$. With $p=1-\alpha_j$, weighting by
the total length before deletion and dropping the meeting requirement gives
\begin{equation}\label{eq:weightedcut}
 \E[mM_mD^{\,\mathrm{cut}}_{j,m}]
 \le m p^{m-1}Q[L(1-A_j)]d_j+p^m c_j^{\,\mathrm{cut}} .
\end{equation}
The two terms in \eqref{eq:weightedcut} correspond to the residual tuple
and the deleted loop. We use this estimate in Supplementary Appendix~A.

\emph{Bound for a fixed table.}
Let $\widehat d_x$ denote the fitted mean time to hit $a$, with
$\widehat d_a=0$, and put $D=\max_{x\in E_m}\widehat d_x$.
Balance and the first-step equations give
\begin{equation*}
 \tfrac12\sum_{xy}n_{xy}(\widehat d_x-\widehat d_y)^2
   =\sum_{x\ne a}n_x\widehat d_x\le mM_m D .
\end{equation*}
Along a simple observed path from a maximizer to $a$ of length at most
$mM_m$, the differences telescope to $D$. Cauchy--Schwarz gives
$D^2\le2(mM_m)^2 D$. Since $D^{\,\mathrm{cut}}_{j,m}\le D$, this proves
the second bound.

\smallskip\noindent
\emph{Passage to the response.}
On a table containing all required destinations, $\widehat\theta_m$ and $M_m$ are fixed
by \eqref{eq:balance}. In Proposition~\ref{lem:cuts} take $w(x,y)=f(x)-\widehat\theta_m$. The
two reward averages then give the fitted and conditional first-visit terms in
\eqref{eq:responsecycle} and \eqref{eq:firsthit}. Hence
\begin{equation*}
 |\Delta_m|\le\frac{2\|f\|_\infty}{M_m}\sum_{j\in\calK}q_jD^{\,\mathrm{cut}}_{j,m}.
\end{equation*}
Square this inequality and bound one factor of the sum by $2m^2M_m^2$. The factor $M_m^2$
cancels, giving \eqref{eq:squarecut}. On a missing-destination table the difference is
zero.
\end{proof}

\subsection{A maximal estimate and the observation horizon}

Conditioning at a random number of cycles can change the law of the cycles involved. We
will condition separately at each deterministic index and bound the maximum of the
resulting errors. For a common cycle law $R$ put
\begin{equation*}
 \mathcal G_k=\sigma(\mathcal T_k,C_{k+1},C_{k+2},\ldots).
\end{equation*}
These sigma fields decrease with $k$, since adding the counts of $C_{k+1}$ to
$\mathcal T_k$ gives $\mathcal T_{k+1}$.

\begin{lemma}\label{lem:max}
For independent cycles with common law $R$ and integrable $h$,
$\E_R[F_kh\mid\mathcal T_k]=\E_R[h(C_1)\mid\mathcal G_k]$. If $l\le u$ and each
integrable variable $Z_k$ depends on the first $k$ cycles, then
\begin{align*}
 \left\|\max_{l\le k\le u}|\E_R[Z_k\mid\mathcal T_k]|\right\|_2
 &\le2\left\|\max_{l\le k\le u}|Z_k|\right\|_2,\\
 \Pp_R\left(\max_{l\le k\le u}|\E_R[Z_k\mid\mathcal T_k]|>x\right)
 &\le x^{-1}\E_R\max_{l\le k\le u}|Z_k|\qquad(x>0).
\end{align*}
For $Z_k=F_kh$ one may replace the maximum on both right sides by $|\E_R[F_lh\mid\mathcal T_l]|$.
\end{lemma}
\begin{proof}
Independence of the future gives $\E_R[Z_k\mid\mathcal T_k]=\E_R[Z_k\mid\mathcal G_k]$.
For $Z_k=F_kh$, exchangeability of the first $k$ cycles gives the first identity. These
conditional averages form a martingale in the order $u,u-1,\ldots,l$, so Doob's
inequalities apply with the terminal value at $l$. In general, put
$Z=\max_{l\le k\le u}|Z_k|$. The absolute conditional means are bounded by the martingale
$\E_R[Z\mid\mathcal G_k]$ in the same order. Apply Doob's inequalities and contraction at
$l$.
\end{proof}

\smallskip\noindent
\emph{The first-visit remainder.}
Let $v$ be the vector consisting of $L,Y$ and the triples $A_j,D_j,Y_j$ for $j\in\calK$.
For any cycle law $R$ with finite mean length and positive hit probabilities at the
required destinations, \eqref{eq:responsecycle} and \eqref{eq:firsthit} define the
function
\begin{equation*}
 \Psi(Rv)=\frac{f(a)-RY/RL}{RL}
 +\sum_{j\in\calK}\frac{q_j}{RA_j}
 \left(\frac{RY_j}{RL}-\frac{RY}{RL}\frac{RD_j}{RL}\right).
\end{equation*}
In particular $\Psi(Qv)=S$. Its derivative at $Qv$ applied to $(F_k-Q)v$ is $F_k\phi$ by
\eqref{eq:phihit}. Fix $0<c<1$ and let $l=\lceil cn\rceil$. We first prove the following
mean square estimate for the first-visit remainder.
\begin{equation*}
 Z_k=\widetilde S(F_k)-S-F_k\phi,\qquad
 \sqrt n\max_{l\le k\le n}|Z_k|\xrightarrow{L^2}0 .
\end{equation*}

For any square integrable vector $z$ put
$\mathcal M_n(z)=\sqrt n\max_{l\le k\le n}\|(F_k-Q)z\|$. Doob's inequality gives
\begin{equation*}
 \|\mathcal M_n(z)\|_2
 \le\frac1{c\sqrt n}\left\|\max_{k\le n}
 \left\|\sum_{\ell=1}^k(z(C_\ell)-Qz)\right\|\right\|_2
 \le\frac2c\big(Q\|z\|^2\big)^{1/2}.
\end{equation*}
For bounded $z$ the fourth moments of $\mathcal M_n(z)$ are bounded as well, since the
centred sum at $n$ has fourth moment $O(n^2)$. Approximate $v$ by bounded $z$ in
$L^2(Q)$, using \eqref{eq:moment}. The inequality
$|\mathcal M_n(v)-\mathcal M_n(z)|\le \mathcal M_n(v-z)$ and Cauchy--Schwarz give
approximation of $\mathcal M_n^2(v)$ by $\mathcal M_n^2(z)$ in $L^1$, uniformly in $n$.
Thus the former sequence is uniformly integrable.

Let $\mathcal D_n$ be the event that $F_kA_j\ge\alpha_j/2$ for all $j\in\calK$ and
$l\le k\le n$. On $\mathcal D_n$ the derivative of $\Psi$ is uniformly bounded along the
segments from $Qv$ to $F_kv$. Indeed for the corresponding mixtures $R$ we have $RL\ge1$,
$RA_j\ge\alpha_j/2$, $RD_j\le RL$ and $|RY|\vee |RY_j|\le\|f\|_\infty RL$. The mean value
formula then gives
\begin{equation*}
 \sqrt n\max_{l\le k\le n}|Z_k|
 \le \mathcal M_n(v)\max_{l\le k\le n}\sup_{0\le t\le1}
 \|D\Psi(Qv+t(F_k-Q)v)-D\Psi(Qv)\|
 .
\end{equation*}
The second factor tends to zero almost surely by the strong law and continuity. Uniform
integrability therefore gives convergence in mean square on $\mathcal D_n$. The
complement has exponentially small probability by the Bernoulli exponential bound and
summation over $k\ge l$. Everywhere $|\widetilde S(F_k)|\le Ck$, since any positive
empirical hit frequency is at least $1/k$. This controls the nonlinear statistic on the
complement, and the squared normalized linear term is bounded by $C\mathcal M_n^2(v)$.
This proves the claimed convergence.

\smallskip\noindent
\emph{Conditioning and projection.}
Since $F_k\Phi$ is determined by the table, we have the exact decomposition
\begin{equation*}
 \widehat S_k-S-F_k\Phi
 =\Delta_k+\E[Z_k\mid\mathcal T_k]
           +\E[F_k(\phi-\Phi)\mid\mathcal T_k].
\end{equation*}
For the first term, Lemma~\ref{lem:cutbound} and \eqref{eq:squarecut} give
\begin{equation*}
 n\E\max_{l\le k\le n}|\Delta_k|^2
 \le 8\|f\|_\infty^2 n\sum_{j\in\calK}q_jd_j
               \sum_{k=l}^n k^2(1-\alpha_j)^k\longrightarrow0 .
\end{equation*}
For the second, apply Lemma~\ref{lem:max} to the remainder just estimated. For the third,
the last assertion of that lemma bounds the $L^2$ norm of the normalized maximum by
\begin{equation*}
 2\sqrt n\,\|\E[F_l\phi\mid\mathcal T_l]-F_l\Phi\|_2
 =o\big(\sqrt{n/l}\big)
\end{equation*}
by \eqref{eq:projection} and $\Phi=\Pi_{\calH}\phi$. We have proved
\begin{equation}\label{eq:maxlin}
 \sqrt n\max_{l\le k\le n}|\widehat S_k-S-F_k\Phi|\xrightarrow{L^2}0 .
\end{equation}

\smallskip\noindent
\emph{The two observation schemes.}
Taking $k=n$ in the two maximal estimates proves \eqref{eq:aslin}. The independent-cycle
central limit theorem gives the first normal limit in Theorem~\ref{thm:main}. Also
$m\E[(\widehat S_m-S)^2]\to Q\Phi^2$, by convergence of the remainder in mean square.

For a fixed number of transitions, the first hit of $a$ is almost surely finite under any
fixed initial law. The renewal strong law gives $K_n/n\xrightarrow{\mathrm{a.s.}}1/M$.
Take $c<1/M$, put $k_n=\lfloor n/M\rfloor$ and let
$\mathcal S_k(h)=\sum_{\ell=1}^k h(C_\ell)$ for $h\in L^2_0(Q)$. Applying Kolmogorov's
maximal inequality to the sums forward and backward from $k_n$ gives, for $0<\delta<1/M$,
\begin{equation*}
 \Pp\left(\max_{|k-k_n|\le\delta n}|\mathcal S_k(h)-\mathcal S_{k_n}(h)|>\epsilon\sqrt n\right)
 \le 2\delta Qh^2/\epsilon^2 .
\end{equation*}
Since $\Pp(|K_n-k_n|>\delta n)\to0$, letting $\delta\downarrow0$ justifies replacing
$K_n$ by $k_n$ in the normalized sum. Thus \eqref{eq:maxlin} and
$n/K_n\xrightarrow{\mathrm{a.s.}} M$ give
\begin{equation*}
 \sqrt n(\widehat S_{K_n}-S)=\frac M{\sqrt n}\mathcal S_{k_n}(\Phi)+\op(1)
 \ \Longrightarrow\ \mathcal N(0,M Q\Phi^2).
\end{equation*}
This argument controls the estimation error on $K_n\ge cn$, an event of probability
tending to one. For the quadratic risk, even the event of no visit to $a$ by time $n$ can
matter, since the error there is $-S$. Supplementary Proposition~A.1 gives the precise tail
condition when $S\ne0$.

\subsection{An example with two independent choices}\label{sec:countdown-example}

A simple countable chain illustrates the term removed by projection. From $a$ go to $b$
with probability $p\in(0,1)$ and to $d$ otherwise. From $b$ go to $d$. From $d$ jump to a
positive integer $K$ with an arbitrary law of full support and finite second moment.
Descend deterministically to one and then return to $a$. The states $a,b,d$ are distinct
from the positive integers. If $I$ indicates a visit to $b$, then $I$ and $K$ are
independent, $L=K+2+I$ and $M=\E K+2+p$. For $q=\delta_b$ and $f=\one_{\{a\}}$ we have
$S=-(1-p)/M^2$. Whenever $b$ is observed, $\widehat S_m=-(1-F_m I)/M_m^2$.

Put $U=K-\E K$ and $V=I-p$ in this example. Only the rows at $a$ and $d$ admit more than
one transition, so the score space in \eqref{eq:space} consists of sums of centred square
integrable functions of $I$ and of $K$. Here $H_b-A_b h_b=-IU/M$, and $VU$ is orthogonal
to this space by independence. Substitution in \eqref{eq:phihit} gives
\begin{equation*}
 \Phi=\frac{M+2(1-p)}{M^3}V+\frac{2(1-p)}{M^3}U,\qquad
 \phi-\Phi=-\frac{VU}{pM^2}.
\end{equation*}
By independence, the reduction in variance relative to first visits is
\begin{equation*}
 V_{\mathrm F}-V_C=Q[(\phi-\Phi)^2]
      =\frac{1-p}{pM^4}\Var(K).
\end{equation*}
For example, take $p=1/2$ and $\Pp(K=k)=2^{-k}$ for $k\ge1$. Substituting $M=9/2$,
$\Var(U)=2$ and $\Var(V)=1/4$ in the two preceding displays gives a reduction of
$80.9\%$. The product estimate based on the separate averages is already efficient, since
it agrees with the plug-in except possibly on the event of no visit to $b$.

\subsection{Estimation of the bound}\label{sec:variance}

For a finite chain, \citet[Theorem~2]{TrevezasLimnios2009} prove consistency of a plug-in
estimator of the asymptotic variance of an additive functional and derive its limiting
distribution when this variance is positive. To estimate the information bound for the
derivative on a countable space, we use a least squares fit to the observed cycles.

Let $h_m$ be the centred function obtained from \eqref{eq:phihit} by substituting the
empirical first-visit moments. In particular use
\begin{equation*}
 1+\sum_{j\in\calK}q_j\frac{F_mD_j}{F_m A_j}
 \quad\text{for }M_q,\qquad
 \widetilde S(F_m)\quad\text{for }S .
\end{equation*}
Form a matrix with rows indexed by cycles and columns $N_{ij}$ for the observed
transitions. Regress the vector $(h_m(C_\ell))_{\ell\le m}$ on these columns by least
squares and denote the fitted values by $\widehat\Phi_m$. The constant vector is present
since $\sum_jN_{aj}=1$. Only the fitted values are needed. If a required destination is
missing, set the fitted values and the variance estimates to zero. With no complete
cycle, set the variance estimates and the resampled statistic below to zero. We use these
conventions also in simulated samples.

The number of columns may grow with the sample. We prove consistency by bounding the
norms of both the fitted vector and the residual from below.

\begin{proposition}\label{prop:variance}
Almost surely
\begin{equation*}
 \widehat V_C=F_m\widehat\Phi_m^{\,2}\longrightarrow V_C,\qquad
 \widehat V_{\mathrm{time}}=M_m\widehat V_C\longrightarrow V_{\mathrm{time}}.
\end{equation*}
These conclusions hold also along $m=K_n$.
\end{proposition}
\begin{proof}
We give a deterministic argument for any sequence of empirical laws such that
$F_m(c)\to Q(c)$ for every word and $F_m L^2\to QL^2$. The sum of
$L^2(c)\min\{F_m(c),Q(c)\}$ tends to $QL^2$ by dominated convergence. Thus
\begin{equation*}
 \sum_c L^2(c)|F_m(c)-Q(c)|\longrightarrow0 .
\end{equation*}
In particular all the moments in the first-visit formula converge, and all required
empirical hit frequencies are eventually positive. The coefficients in $h_m$ tend to
those in $\phi$, so $|h_m|\le CL$ eventually and $F_mh_m^2\to Q\phi^2$.

For a bounded row-centred $b$ with finitely many nonzero rows, $B_b$ belongs to the
empirical column space on the sample and $|B_b|\le\|b\|_\infty L$. Expanding
$F_m[(\widehat\Phi_m-B_b)^2]\ge0$ and using orthogonality of the residual to $B_b$ gives
\begin{equation*}
 F_m\widehat\Phi_m^{\,2}
 \ge 2F_m(h_m B_b)-F_m B_b^2
 \longrightarrow 2Q(\phi B_b)-QB_b^2 .
\end{equation*}
Since $\Pi_{\calH}\phi=\Phi$, the limit is $Q\Phi^2-Q[(\Phi-B_b)^2]$. Its supremum is
$Q\Phi^2$ by the density proved in Section~\ref{sec:scores}.

Conversely, let $D$ be a finite linear combination of \eqref{eq:contrasts}. Replace its
denominators by $F_m(c)$ to obtain $D_m$, well defined for large $m$. For a single
contrast,
\begin{equation*}
 F_m(N_{ij}D_m)=\sum_{\ell=1}^k\{N_{ij}(c_\ell)-N_{ij}(c'_\ell)\}=0 .
\end{equation*}
By linearity $D_m$ is orthogonal to the column space for every such $D$. Since only
finitely many words occur in $D$, the same argument for the residual gives
\begin{equation*}
 F_m[(h_m-\widehat\Phi_m)^2]
 \ge 2F_m(h_mD_m)-F_m D_m^2
 \longrightarrow 2Q(\phi D)-QD^2 .
\end{equation*}
By Lemma~\ref{lem:relations} the supremum is $Q[(\phi-\Phi)^2]$. The bounds for the two
lower limits must both be attained, since orthogonality gives
\begin{equation*}
 F_m\widehat\Phi_m^{\,2}+F_m[(h_m-\widehat\Phi_m)^2]
 =F_mh_m^2\longrightarrow Q\phi^2=Q\Phi^2+Q[(\phi-\Phi)^2].
\end{equation*}
Thus each squared norm converges to its bound. Multiplication by $M_m\to M$ gives the
second conclusion. The assumed limits hold almost surely by the strong law and
countability, also along $K_n\to\infty$.
\end{proof}

The fitted values can also be resampled. Draw $I_1,\ldots,I_m$ independently and
uniformly from $\{1,\ldots,m\}$ given the observations. The resulting law estimates the
limit law under the sole moment assumption \eqref{eq:moment}.

\begin{corollary}\label{cor:resample}
Almost surely the conditional law of $m^{-1/2}\sum_{\ell=1}^m\widehat\Phi_m(C_{I_\ell})$
converges weakly to $\mathcal N(0,V_C)$.
\end{corollary}
\begin{proof}
Since $h_m$ is empirically centred and the constant vector belongs to the design, each
draw has conditional mean zero. Its conditional variance tends to $V_C$ by
Proposition~\ref{prop:variance}. If $V_C=0$, Chebyshev's inequality suffices.

To check the conditional Lindeberg condition, fix a bounded row-centred array $b$ with
finitely many nonzero rows. The cycle score $B_b$ need not be bounded. By the
orthogonality and convergence just proved,
\begin{equation*}
 F_m[(\widehat\Phi_m-B_b)^2]
 =\widehat V_C-2F_m(h_m B_b)+F_m B_b^2\longrightarrow Q[(\Phi-B_b)^2] .
\end{equation*}
For every $\epsilon>0$ the empirical second moment of $B_b$ on $|B_b|>\epsilon\sqrt m/2$
tends to zero, by $|B_b|\le\|b\|_\infty L$ and the convergence with weight $L^2$ above.
The inequality $x^2\one_{\{|x|>2t\}}\le4(x-y)^2+2y^2\one_{\{|y|>t\}}$ therefore gives
\begin{equation*}
 \limsup_m F_m\big[\widehat\Phi_m^{\,2}\one_{\{|\widehat\Phi_m|>\epsilon\sqrt m\}}\big]
 \le4Q[(\Phi-B_b)^2].
\end{equation*}
The right side can be made arbitrarily small by density. The conditional central limit
theorem for independent arrays now proves the assertion.
\end{proof}

This procedure resamples one number attached to each observed cycle. Resampling the
original first-visit moments and differentiating their ratios instead would reproduce the
variance $Q\phi^2$. We next study a different experiment in which a trajectory is
generated anew.

\section{Simulation from the fitted chain}\label{sec:boot}

For a fixed regenerative law, the central limit theorem for an additive functional can be
expressed in terms of the moments of the centred reward in a cycle
\cite{GlynnWhitt1993,GlynnWhitt2002}. For the indicator of the return state this reward
is $1-L/M$. In the Markov bootstrap the cycle law changes with the observations.
\citet[Theorem~2]{AthreyaFuh1993} give sufficient conditions of Lindeberg type for sums
in a double array of Harris chains. Here we derive a criterion which is also necessary,
using the frequency of visits to the return state.

From $\widehat P_m$ simulate $N=N_m$ transitions starting at $a$. The integer $N_m$ may
be selected from the original observations before simulation. Let $K_N^{\,*}$ be the
number of completed cycles, $F_k^{\,*}$ the empirical law of the first $k$ simulated
cycles and $\widehat S^{\,*}$ the result of fitting the transition matrix again on the
$K_N^{\,*}$ cycles. Write
$\widehat\theta^{\,*}=F_{K_N^{\,*}}^{\,*}Y/F_{K_N^{\,*}}^{\,*}L$ when $K_N^{\,*}>0$, and
zero otherwise. Stars on probabilities, expectations and laws indicate conditioning on
the observations. For $b\ge1$ put
\begin{equation*}
 H_m(b)=\widehat Q_m[L(L\wedge b)] .
\end{equation*}

Fix an original trajectory and a sequence $N_m\to\infty$. We call the bootstrap valid
for a functional if, along this trajectory, the conditional law of the simulated error
multiplied by $\sqrt{N_m}$ converges weakly to the normal limit for the original
estimator on the time scale. The same condition on $H_m$ characterizes validity for
both families of functionals.

\begin{theorem}\label{thm:boot}
Under \eqref{eq:moment}, for almost every original trajectory and any sequence
$N_m\to\infty$, the following statements are equivalent.
\begin{enumerate}
\item The fitted return lengths satisfy
\begingroup
\renewcommand{\theHequation}{criterion.C}
\begin{equation}\tag{C}\label{eq:C}
 H_m(\sqrt{N_m})\longrightarrow QL^2 .
\end{equation}
\endgroup
\item For every fixed bounded $f$ and finitely supported $q$,
\begin{equation}\label{eq:boot}
 \mathcal L^{\,*}\{\sqrt N(\widehat S^{\,*}-\widehat S_m)\}
 \ \Longrightarrow\ \mathcal N(0,M Q\Phi^2).
\end{equation}
\item For every fixed bounded $f$,
\begin{equation*}
 \mathcal L^{\,*}\{\sqrt N(\widehat\theta^{\,*}-\widehat\theta_m)\}
 \ \Longrightarrow\ \mathcal N(0,Q[(Y-\theta L)^2]/M).
\end{equation*}
\end{enumerate}
In the third assertion $f=\one_{\{a\}}$ alone suffices. If $E$ has at least two states,
in the second assertion it suffices to take $q=\delta_a$ and $f=\one_{\{j\}}$ for one
$j\ne a$. Under \eqref{eq:C}, the variance estimates in Proposition~\ref{prop:variance}
computed from the simulated complete cycles converge in conditional probability to their
respective limits.
\end{theorem}

Each assertion concerns fixed functions. A particular response, for instance the response
of a constant reward, may have a valid limit without \eqref{eq:C}. The result for
stationary means includes any finite vector by linear combinations. Convergence of the
whole signed measure in $\ell^1$ would require a separate tightness argument.

Here is why the truncation in \eqref{eq:C} has this form. Up to length
$\sqrt N$ we need the second moment for a central limit theorem. Longer
cycles are unlikely to be sampled, but their contribution to the centring
must be negligible on multiplication by $\sqrt N$. These are the two
terms in \eqref{eq:tail} below. For sufficiency we carry the projection
argument through with both bounds. For necessity the return count first
allows us to replace the random number of cycles by a deterministic index.
The real and imaginary parts of the logarithm of the characteristic
function then recover both terms, including the effect of centring.

\subsection{The fitted cycle law and the number of returns}\label{sec:boot-prelim}

Fix an observed trajectory along which $M_m\to M$ and every empirical transition
probability converges to the corresponding entry of $P$. The strong law,
\eqref{eq:balance} and countability give a single event of probability one on which these
limits hold. Put $R_m=\widehat Q_m$. Products along each fixed word give
$R_m(c)\to Q(c)$, and $R_mL=M_m\to QL$. Consequently
\begin{equation}\label{eq:word}
 \sum_c L(c)|R_m(c)-Q(c)|\longrightarrow0 .
\end{equation}
Indeed, the sum equals $R_mL+QL-2\sum_c L(c)\min\{R_m(c),Q(c)\}$, and the last sum tends
to $QL$ by dominated convergence.

We shall use the proof also in Supplementary Appendix~B. It applies to any sequence
of irreducible transition matrices on finite subsets of $E$ containing $a$ whose cycle
laws $R_m$ satisfy \eqref{eq:word}. In this case $\widehat P_m$ throughout the proof
denotes the generating matrix, $M_m=R_mL$, $\widehat\theta_m=R_mY/M_m$ and
$\widehat S_m=S(\widehat P_m)$. We then use $H_m(b)=R_m[L(L\wedge b)]$ in \eqref{eq:C}.
In particular the centring is always at the generating matrix. To see that the rows
converge, observe that
\begin{equation*}
 \widehat p_{ij}=\frac{R_mN_{ij}}{R_mN_i}\longrightarrow
 \frac{QN_{ij}}{QN_i}=p_{ij}.
\end{equation*}
Here $N_{ij}\le N_i\le L$ and $QN_i>0$, so that any fixed row is eventually present.
Since the limiting row has mass one, the minimum argument above also gives convergence of
each row in total variation.

Let $C_1^{\,*},C_2^{\,*},\ldots$ be independent cycles of law $R_m$, extending the
simulation beyond time $N$ when needed. Write $K=K_N^{\,*}$ and
$U_k^{\,*}=\sum_{\ell=1}^kL(C_\ell^{\,*})$, with $U_0^{\,*}=0$. Then
$U_K^{\,*}\le N<U_{K+1}^{\,*}$. For any functions $w_m$ with $|w_m|\le CL$,
\eqref{eq:word} gives
\begin{equation*}
 \frac1N\max_{k\le AN}\left|\sum_{\ell=1}^k
     \{w_m(C_\ell^{\,*})-R_mw_m\}\right|
 \xrightarrow{\Pp^{\,*}}0\qquad (0<A<\infty).
\end{equation*}
Centre the restrictions to $L\le D$ and $L>D$ separately. For the first part the squared
$L^2$ norm of the displayed maximum after normalization is at most $4AC^2D^2/N$ by Doob's
inequality. For the other part the $L^1$ norm is bounded by $2AC R_m[L\one_{\{L>D\}}]$,
uniformly small for large $D$. Taking $w_m=L$ and $A=2$, we obtain
$U_K^{\,*}=KM_m+o_{\Pp^{\,*}}(N)$ and $U_{K+1}^{\,*}=(K+1)M_m+o_{\Pp^{\,*}}(N)$ since
$K\le N$. Squeezing $N$ between these times and applying the preceding bound at $K$ gives
\begin{equation*}
 K/N\xrightarrow{\Pp^{\,*}}1/M,\qquad
 F_K^{\,*}w_m-R_mw_m\xrightarrow{\Pp^{\,*}}0 .
\end{equation*}
All expressions involving $F_K^{\,*}$ may be assigned value zero on $\{K=0\}$, whose
probability tends to zero. These conclusions use only \eqref{eq:word}.

\subsection{Sufficiency}\label{sec:boot-sufficiency}

\begin{proof}[Proof that assertion~1 implies assertions~2 and~3]
Put $b=\sqrt N$. For each fixed $D$, the contribution to $H_m(b)$ from $L\le D$ tends to
$Q[L^2\one_{\{L\le D\}}]$ by \eqref{eq:word}. Since $QL^2<\infty$, \eqref{eq:C} is
equivalent to
\begin{equation}\label{eq:tail}
 \lim_{D\to\infty}\limsup_m\left\{
 R_m[L^2\one_{\{D<L\le b\}}]+bR_m[L\one_{\{L>b\}}]\right\}=0 .
\end{equation}

\emph{Centred sums up to the last return.}
Consider functions $z_m$ with $R_m z_m=0$, $|z_m|\le CL$ and $z_m(c)\to z(c)$ for
$Q(c)>0$. For $0<c_0<1/M$ set $l=\lceil c_0 N\rceil$. We first establish
\begin{equation}\label{eq:triangular}
 \limsup_m \sqrt N\,\E^{\,*}\max_{l\le k\le N}|F_k^{\,*}z_m|
 \le (2/c_0)\|z\|_Q .
\end{equation}
Write $z_m=z_{m,1}+z_{m,2}$ by centring separately its restrictions to $L\le b$ and
$L>b$. With $\mathcal S_k^{\,*}(w)=\sum_{\ell=1}^k w(C_\ell^{\,*})$, Doob's inequality
and the triangle inequality give
\begin{align*}
 \E^{\,*}\left[\left(\frac1b\max_{k\le N}|\mathcal S_k^{\,*}(z_{m,1})|\right)^2\right]
 &\le4R_m[z_m^2\one_{\{L\le b\}}],\\
 \frac1b\E^{\,*}\max_{k\le N}|\mathcal S_k^{\,*}(z_{m,2})|
 &\le 2CbR_m[L\one_{\{L>b\}}].
\end{align*}
The second bound tends to zero. In the first, $R_m[z_m^2\one_{\{L\le b\}}]\to Qz^2$ by
\eqref{eq:tail} and convergence on $L\le D$. For the latter convergence one may first
restrict to finitely many words, since $|z_m|\le CD$ there and \eqref{eq:word} implies
total variation convergence. Now $b/k\le 1/(c_0 b)$ for $k\ge l$. This proves
\eqref{eq:triangular} and uniform integrability of the normalized maxima on its left.

The same decomposition gives
\begin{equation*}
 \sqrt N F_K^{\,*}z_m\ \Longrightarrow\ \mathcal N(0,M Qz^2)
\end{equation*}
under the conditional law. Indeed, $R_m[z_{m,1}^2]\to Qz^2$, since the subtracted mean
tends to zero. For each $\varepsilon>0$, the event $|z_{m,1}|>\varepsilon b$ requires
$\varepsilon b/(2C)<L\le b$ for large $m$. Thus \eqref{eq:tail} gives Lindeberg's
condition. At $k_0=\lfloor N/M\rfloor$ the sum of $z_{m,1}$ divided by $b$ has limit
$\mathcal N(0,Qz^2/M)$, including the degenerate case by Chebyshev's inequality. For
$0<\delta<1/M$ the argument of Section~\ref{sec:inference} with the forward and backward
sums gives
\begin{equation*}
 \Pp^{\,*}\left(\max_{|k-k_0|\le\delta N}
 \left|\mathcal S_k^{\,*}(z_{m,1})-\mathcal S_{k_0}^{\,*}(z_{m,1})\right|
 >\varepsilon b\right)
 \le\frac{2\delta}{\varepsilon^2} R_m[z_{m,1}^2].
\end{equation*}
Since $|K-k_0|/N\xrightarrow{\Pp^{\,*}}0$, we may let $\delta\downarrow0$, discard
$z_{m,2}$ by the preceding bound, and multiply by $N/K\xrightarrow{\Pp^{\,*}}M$.

For assertion~3 take $z_m=Y-\widehat\theta_m L$. By the definition of the simulated mean,
\begin{equation*}
 \sqrt N(\widehat\theta^{\,*}-\widehat\theta_m)
 =\frac{\sqrt N F_K^{\,*}z_m}{F_K^{\,*}L}\qquad(K>0).
\end{equation*}
The denominator tends to $M$ by Section~\ref{sec:boot-prelim}, giving the asserted variance.

\emph{Linearization before conditioning.}
For assertion~2 let $v$ be the vector of first-visit statistics used in
Section~\ref{sec:inference}. The map $\Psi$ there satisfies $\Psi(R_mv)=\widehat S_m$ by
\eqref{eq:firsthit} and \eqref{eq:responsecycle}. Denote by $\phi_m^0$ the function in
\eqref{eq:phihit} evaluated at $R_m$. It is centred, converges wordwise to $\phi$ on the
positive words and satisfies $|\phi_m^0|\le CL$, since $R_mv\to Qv$ and
$R_m A_j\to\alpha_j>0$ for $j\in\calK$. We claim that
\begin{equation*}
 b\,\E^{\,*}\max_{l\le k\le N}
 |\widetilde S(F_k^{\,*})-\widehat S_m-F_k^{\,*}\phi_m^0|\longrightarrow0 .
\end{equation*}
By \eqref{eq:triangular} applied to each centred coordinate,
$b\max_{l\le k\le N}\|(F_k^{\,*}-R_m)v\|$ is uniformly integrable. On the event
$F_k^{\,*}A_j\ge\alpha_j/2$ throughout the window for every $j\in\calK$, the derivatives
along the segments joining $F_k^{\,*}v$ to $R_mv$ are bounded as in the proof of
\eqref{eq:maxlin}. The maximum change of the derivative along these segments tends to
zero in probability by continuity at $Qv$. The mean value formula and uniform
integrability prove the claim on this event. Its complement has probability at most
$CN\exp(-c l)$ by the binomial tail bound. There the statistic is $O(N)$ by the positive
hit frequency bound $1/k$, and the linear term is controlled by the same uniform
integrability.

\emph{Conditioning and approximation by scores.}
For a statistic $Z$ write $\mathcal E_k^{\,*} Z=\E^{\,*}[Z\mid\mathcal T_k^{\,*}]$, where
$\mathcal T_k^{\,*}$ is the table of the first $k$ simulated cycles. Denote by
$\widehat S_k^{\,*}$ the corresponding plug-in. Lemma~\ref{lem:max} applied to the
preceding remainders gives convergence to zero in probability after conditioning,
uniformly in $k$ and on multiplication by $b$. Moreover, \eqref{eq:squarecut} and
Lemma~\ref{lem:cutbound} give
\begin{equation*}
 N\sum_{k=l}^N \E^{\,*}
 \big[(\widehat S_k^{\,*}-\mathcal E_k^{\,*}\widetilde S(F_k^{\,*}))^2\big]
 \le C N\sum_{k=l}^N k^2 \exp(-ck)\longrightarrow0,
\end{equation*}
since $R_m A_j$ is bounded below and $R_mD_j/(R_m A_j)\le M_m/(R_m A_j)$ for the finitely
many destinations. It follows that
\begin{equation*}
 b\max_{l\le k\le N}
 |\widehat S_k^{\,*}-\widehat S_m-\mathcal E_k^{\,*}(F_k^{\,*}\phi_m^0)|
 \xrightarrow{\Pp^{\,*}}0 .
\end{equation*}

Fix $\eta>0$. By the density argument in Section~\ref{sec:scores} and
Lemma~\ref{lem:relations} choose a bounded row-centred array $\beta$ with finitely many
nonzero rows and a finite linear combination $D$ of \eqref{eq:contrasts} such that
\begin{equation*}
 \|\Phi-B_\beta\|_Q+\|\phi-\Phi-D\|_Q<\eta .
\end{equation*}
Centre each row of $\beta$ under $\widehat P_m$ to obtain the score $B^{\,(m)}$. Then
$|B^{\,(m)}|\le2\|\beta\|_\infty L$ and $B^{\,(m)}\to B_\beta$ on each positive word by
row convergence in total variation. In $D$ replace the probabilities of the finitely many
words by $R_m(c)$ to obtain $D^{\,(m)}$. These denominators stay bounded away from zero.
The remainder $z_m=\phi_m^0-B^{\,(m)}-D^{\,(m)}$ is centred, bounded by $C_\eta L$ and
converges on positive words to $\phi-B_\beta-D$, of norm less than $\eta$. By
Lemma~\ref{lem:max} and \eqref{eq:triangular}, for $x>0$,
\begin{equation*}
 \limsup_m \Pp^{\,*}\left(
 b\max_{l\le k\le N}|\mathcal E_k^{\,*}(F_k^{\,*}z_m)|>x\right)
 \le\frac{2\eta}{c_0x}.
\end{equation*}
For $D^{\,(m)}$ the tuple calculation in Proposition~\ref{prop:projection} gives
$\|\mathcal E_l^{\,*}(F_l^{\,*}D^{\,(m)})\|_2\le C_\eta/l$ uniformly in large $m$, since
each tuple kernel is uniformly bounded. By the last assertion of Lemma~\ref{lem:max}, the
$L^2$ norm of the corresponding normalized maximum is at most $2C_\eta b/l\to0$. Finally
$F_k^{\,*}B^{\,(m)}$ is measurable with respect to the counts.

Since $\Pp^{\,*}(K<l)\to0$, we may evaluate these bounds at $K$. The centred sum result
above applied to $B^{\,(m)}$ gives a normal limit of variance $M QB_\beta^2$. More
precisely, for $x>0$ the preceding decomposition gives
\begin{equation*}
 \limsup_m \Pp^{\,*}\!\left(
 b\left|\widehat S^{\,*}-\widehat S_m-F_K^{\,*}B^{\,(m)}\right|>x\right)
 \le \frac{4\eta}{c_0x}.
\end{equation*}
Let $\eta\downarrow0$. Since $QB_\beta^2\to Q\Phi^2$, approximation in probability gives
\eqref{eq:boot}.

\emph{Estimation of the variance.}
The probability that one of the first $N$ lengths exceeds $b$ is at most
$NR_m(L>b)\le bR_m[L\one_{\{L>b\}}]\to0$. On $K\ge l$ we have
\begin{equation*}
 F_K^{\,*}[L^2\one_{\{D<L\le b\}}]
 \le (N/l) F_N^{\,*}[L^2\one_{\{D<L\le b\}}].
\end{equation*}
The expectation on the right tends to zero in the iterated limit of \eqref{eq:tail}. The
weak law in Section~\ref{sec:boot-prelim} for the bounded part gives
$F_K^{\,*}L^2\xrightarrow{\Pp^{\,*}}QL^2$ and likewise
$F_K^{\,*}(c)\xrightarrow{\Pp^{\,*}}Q(c)$ for each word. These are precisely the two
deterministic convergence conditions in the proof of Proposition~\ref{prop:variance}. By
countability one can extract from every subsequence a further subsequence with
simultaneous almost sure convergence on a common product space. This proves conditional
consistency. If $V_{\mathrm{time}}>0$, division in \eqref{eq:boot} by the simulated
estimate of $\sqrt{V_{\mathrm{time}}}$ gives a standard normal limit, with value zero
assigned when the denominator vanishes.
\end{proof}

\subsection{Necessity}\label{sec:boot-necessity}

The stationary mass of $a$ and the response in assertion~2 for $q=\delta_a$,
$f=\one_{\{j\}}$, $j\ne a$, are functions of just one or two means. By
\eqref{eq:responsecycle} and \eqref{eq:balance}, the respective functions are
$u\mapsto 1/u$ and $(u,v)\mapsto-v/u^2$, where $u=QL$ and $v=QN_j$. These formulae apply
at the true, fitted and refitted laws. We give the converse for functions of this form
with any finite collection of counts, since it will be used again in
Section~\ref{sec:tree}.

Let $J$ comprise finitely many counts $N_i$ or $N_{ij}$, possibly none. Put $W=(L,J)$ and
let $h$ be continuously differentiable in a neighbourhood of $QW$ with
$\partial_1h(QW)\ne0$. Write
\begin{equation*}
 G_m=[\nabla h(R_mW)]^{\,\mathsf T}(W-R_mW),\qquad
 G=[\nabla h(QW)]^{\,\mathsf T}(W-QW).
\end{equation*}
We show that under \eqref{eq:word} the conditional convergence
\begin{equation*}
 b\{h(F_K^{\,*}W)-h(R_mW)\}
 \ \Longrightarrow\ \mathcal N(0,M QG^2),\qquad b=\sqrt N ,
\end{equation*}
implies \eqref{eq:C}. The statistic may be defined arbitrarily outside this
neighbourhood, since $F_K^{\,*}W$ converges in probability to $QW$ by
Section~\ref{sec:boot-prelim}.

\begin{proof}[Proof of the converse]
Replacing $h$ by $-h$ if necessary, take $\partial_1h(QW)>0$. We first recover the
fluctuation of the empirical mean length and then use the characteristic function of a
sum at a fixed index.

\emph{The random index.}
Each count in $J$ has a uniform geometric tail under $R_m$ for all large $m$. Indeed,
$N_{ij}\le N_i$ and $N_a=1$. From any other fixed $i$ there is a positive path to $a$
with no intervening return to $i$. Its probability under $\widehat P_m$ is bounded below
by the row convergence in Section~\ref{sec:boot-prelim}. Apply the Markov property at
successive visits to $i$. The maximal inequality for the centred count sums up to $N$,
together with $K/N\to1/M$, gives
\begin{equation*}
 b(F_K^{\,*}J-R_mJ)=O_{\Pp^{\,*}}(1).
\end{equation*}
On a small convex neighbourhood of $QW$ the first partial derivative of $h$ is bounded
below by a positive constant and its other derivatives are bounded. The mean value
formula therefore bounds $|F_K^{\,*}L-M_m|$ by a constant times
$|h(F_K^{\,*}W)-h(R_mW)|+\|F_K^{\,*}J-R_mJ\|$ with probability tending to one. Tightness
of the normalized statistic yields $b(F_K^{\,*}L-M_m)=O_{\Pp^{\,*}}(1)$.

For the elapsed time $A_N^{\,*}=N-U_K^{\,*}$ since the last return, summation over the
possible last renewal times gives
\begin{equation*}
 \Pp^{\,*}(A_N^{\,*}>u)
 \le\sum_{s>u} R_m(L>s)
 \le R_m[L\one_{\{L>u\}}].
\end{equation*}
At time $N-s$ the renewal probability is at most one, and the next length must exceed
$s$. Thus $A_N^{\,*}=O_{\Pp^{\,*}}(1)$ by \eqref{eq:word}. From
$KM_m-N=-A_N^{\,*}-K(F_K^{\,*}L-M_m)$ we conclude that
\begin{equation*}
 K-k=O_{\Pp^{\,*}}(b),\qquad k=\lfloor N/M_m\rfloor .
\end{equation*}

The variables $G_m$ are centred and $|G_m|\le CL$. In either of the two windows of width
$\lfloor Bb\rfloor$ adjacent to $k$, the maximal absolute partial sum divided by $b$
tends to zero in probability for each fixed $B$. Indeed, the truncation argument of
Section~\ref{sec:boot-prelim} applies with $b$ in place of $N$ and the left window read
backwards. Letting $B$ increase proves
\begin{equation*}
 b\{h(F_K^{\,*}W)-h(R_mW)\}
 =\frac{N}{K}\frac1b\sum_{\ell=1}^k G_m(C_\ell^{\,*})+o_{\Pp^{\,*}}(1).
\end{equation*}
Here the Taylor remainder is negligible by continuity of $\nabla h$ and tightness of
$b(F_K^{\,*}W-R_mW)$. The sum divided by $b$ must therefore converge to
$\mathcal N(0,QG^2/M)$.

\emph{Recovery of the two tail terms.}
For $0\le t\le1$ let $z_m(t)=R_m[\exp(itG_m/b)-1]$. Subtracting the linear term, of mean
zero, bounds $\sup_t b|z_m(t)|$ by
$C R_m[|G_m|((|G_m|/b)\wedge1)]$, which tends to zero by \eqref{eq:word}. Hence
\begin{equation*}
 k\log(1+z_m(t))=kz_m(t)+o(1)
\end{equation*}
uniformly on this interval, using the branch near $1$. The characteristic functions
$(1+z_m(t))^k$ converge uniformly on the same interval to $\exp\{-t^2QG^2/(2M)\}$, which
is bounded away from zero. For large $m$ they lie in the open right half-plane. Their
principal logarithms agree with $k\log(1+z_m(t))$ by continuity and equality at zero.
Consequently $kz_m(1)\to-QG^2/(2M)$. Taking the negative of the sum of its real and
imaginary parts, and using $R_mG_m=0$, gives, for $\chi(x)=1-\cos x+x-\sin x$,
\begin{equation}\label{eq:chi}
 k R_m\chi(G_m/b)\longrightarrow QG^2/(2M).
\end{equation}
For fixed $D$ the contribution from $L\le D$ tends to $Q[G^2\one_{\{L\le D\}}]/(2M)$ by
\eqref{eq:word}, $k/b^2\to1/M$ and $\chi(x)=x^2/2+O(|x|^3)$ near zero.

For $x\ge0$, $\chi(x)\asymp x(x\wedge1)$ by strict positivity for $x>0$, the expansion at
zero and linear growth at infinity. For all real $x$, $|\chi(x)|\le Cx^2$. Choose
$\delta>0$ small. The coefficient of $L$ in $G_m$ is bounded below by a positive
constant, and the constant term and the coefficients of $J$ are bounded. Thus for large
$D,m$ on $\{L>D,\ \|J\|\le\delta L\}$ one has $G_m\ge c L$ and
\begin{equation*}
 k\chi(G_m/b)\ge c' L(L\wedge b).
\end{equation*}
On the rest of $\{L>D\}$ the expectation under $R_m$ of $k|\chi(G_m/b)|+L(L\wedge b)$ is at most
$C_\delta R_m[(1+\|J\|)^2\one_{\{\|J\|>\delta D\}}]$, uniformly negligible by the
geometric tails. In particular, allowing for either sign of $\chi$ on
this exceptional set, subtraction in \eqref{eq:chi} gives
\begin{align*}
 \limsup_m R_m[L(L\wedge b)\one_{\{L>D\}}]
 &\le C Q[G^2\one_{\{L>D\}}]\\
 &\quad + C_\delta\limsup_m R_m[(1+\|J\|)^2\one_{\{\|J\|>\delta D\}}].
\end{align*}
The second term is zero when $J$ is absent. Letting $D\to\infty$ proves
\eqref{eq:tail}.
\end{proof}

For the mass at $a$, $G=-(L-M)/M^2$, and the variance in assertion~3 is $M QG^2$. For the
response, put $\mu_j=QN_j>0$. Then
\begin{equation*}
 G=\frac{2\mu_j}{M^3}(L-M)-\frac{N_j-\mu_j}{M^2}.
\end{equation*}
This is $\phi$ by \eqref{eq:phihit}. It is also $\Phi$, since a centred linear
combination of counts is orthogonal to \eqref{eq:contrasts} and belongs to $\calH$ by
Lemma~\ref{lem:relations}. Thus the converse applies with exactly the variance in
\eqref{eq:boot}. In a one-state chain $L=1$ identically. This completes the proof of
Theorem~\ref{thm:boot}.

\subsection{A choice of the simulation horizon}

Set $\epsilon_m=1/\log\log(m+\exp(e))$ and choose
\begin{equation}\label{eq:choice}
 \widehat N_m=\max\{1\le r\le m:H_m(\sqrt r)\le F_mL^2+\epsilon_m\},
\end{equation}
where $r$ is integral. This set contains one by \eqref{eq:balance}. For computation use
\begin{equation*}
 H_m(b)=b M_m-\sum_{1\le l<b}l(b-l)\widehat Q_m(L=l).
\end{equation*}
If $A$ is the fitted submatrix off $a$ and $v$ the fitted row from $a$ restricted to the
other states, $\widehat Q_m(L>l)=v A^{l-1}\one$ for $l\ge1$. Thus \eqref{eq:choice}
involves only finite calculations. This choice gives a diverging horizon for which the
bootstrap is valid.

\begin{corollary}\label{cor:adaptive}
Under \eqref{eq:moment}, $\widehat N_m\xrightarrow{\mathrm{a.s.}}\infty$ and \eqref{eq:C}
holds with $N_m=\widehat N_m$.
\end{corollary}
\begin{proof}
If $L$ is unbounded, \eqref{eq:word} gives
$H_m(\sqrt r)\to Q[L(L\wedge\sqrt r)]<QL^2$ for every fixed $r$. Since $F_m L^2\to QL^2$
almost surely, each such $r$ is eventually accepted.

Suppose $L$ is bounded. A positive closed path avoiding $a$ would allow arbitrarily many
repetitions within an excursion, by irreducibility. Thus no such path exists. By
Theorem~\ref{thm:covariance} with $v=w=1$, $\widehat Q_m L^2=\E[F_mL^2\mid\mathcal T_m]$. Write
$Z_m=F_mL^2-QL^2$. For all real $t$, conditional Jensen's inequality and the exponential
bound for independent bounded observations give
\begin{equation*}
 \E\exp\{t\,\E[Z_m\mid\mathcal T_m]\}\le\E\exp(tZ_m)\le\exp(Ct^2/m).
\end{equation*}
Optimizing in $t$ and applying Borel--Cantelli to both variables gives
$|\widehat Q_mL^2-F_mL^2|=O(\sqrt{\log m/m})=o(\epsilon_m)$ almost surely. Hence $m$ is
eventually accepted.

In both cases $\widehat N_m\to\infty$ almost surely. For each fixed $D$ and all
sufficiently large $m$,
\begin{equation*}
 \widehat Q_m[L^2\one_{\{L\le D\}}]\le H_m(\sqrt{\widehat N_m})
 \le F_mL^2+\epsilon_m .
\end{equation*}
Apply \eqref{eq:word} and the strong law, then let $D$ increase.
\end{proof}

When the original observations consist of $m$ cycles, divide the simulated statistic in
\eqref{eq:boot} by $\sqrt{M_m}$ to estimate the law on the cycle scale. For a fixed
number of original transitions the time scale in \eqref{eq:boot} applies directly.
Supplementary Appendix~B discusses fitting on all transitions.

\subsection{One simulation length and the full covariance matrix}

Condition~\eqref{eq:C} tests only part of the second moment. Can a single
choice of $N_m$ determine whether every diverging simulation length works?
The answer uses the fact that the fitted transition probabilities are
ratios of integer counts from complete cycles.

Index matrices by ordered pairs of directed edges and write
$\|K\|_1=\sum_{e,e'}|K(e,e')|$. Let $\Sigma,\widehat\Sigma_m,\Sigma_m^\circ$
be the covariance matrices of the vector of all transition counts of
one cycle under $Q$, under $\widehat Q_m$ and under the conditional law
of $C_1$ given $\mathcal T_m$, respectively. Set
\begin{equation*}
 \mathsf D_m=\widehat\Sigma_m-\Sigma_m^\circ,\qquad
 B_m=\widehat Q_m L^2-\E[F_mL^2\mid\mathcal T_m].
\end{equation*}
Theorem~\ref{thm:covariance} and equality of the first moments give
\begin{equation}\label{eq:mass}
 \|\mathsf D_m\|_1=\sup_{\|w\|_\infty\le1}\mathcal D_{m,\mathcal T_m}(w,w)=B_m .
\end{equation}
Indeed, every entry is nonnegative and $w=1$ attains the supremum.

\begin{theorem}\label{thm:all}
Under \eqref{eq:moment}, on a single event of probability one, the
following assertions are equivalent.
\begin{enumerate}
\item $\|\widehat\Sigma_m-\Sigma\|_1\to0$.
\item $\widehat Q_m L^2\to QL^2$.
\item Condition~\eqref{eq:C} holds for every $N_m\to\infty$.
\item The bootstrap for the mass at $a$ is valid for $N_m=\lceil m^{4/3}\rceil$.
\end{enumerate}
\end{theorem}
\begin{proof}
\emph{The conditional matrix.}
Use the decreasing sigma-fields $\mathcal G_m$ of Lemma~\ref{lem:max}.
Their intersection is trivial by the Hewitt--Savage law, since its events
are invariant under finite permutations of the cycles. For each pair
$e,e'$, the conditional mean of $N_e(C_1)N_{e'}(C_1)$ given $\mathcal G_m$
equals that given $\mathcal T_m$ and tends to $Q(N_eN_{e'})$ by reverse
martingale convergence. This holds simultaneously for all pairs and for
the sum $L^2$. Nonnegativity and convergence of the sums imply convergence
in $\ell^1$ by taking minima as in \eqref{eq:word}. The same argument for
the first moments gives convergence of their outer products. Thus
$\|\Sigma_m^\circ-\Sigma\|_1\to0$. By \eqref{eq:mass},
\begin{equation*}
 \|\widehat\Sigma_m-\Sigma\|_1=B_m+o(1)=\widehat Q_m L^2-QL^2+o(1).
\end{equation*}
This proves the first equivalence. Assertion~2 implies assertion~3 by
\eqref{eq:word} and truncation at a fixed length. Theorem~\ref{thm:boot}
gives assertion~4.

\emph{What a large passage mean would imply.}
Assume assertion~4 and put $b=\sqrt{\lceil m^{4/3}\rceil}$. Then
\eqref{eq:tail} holds. As in Lemma~\ref{lem:cutbound}, let
$D=\max_x\widehat d_x$. For $D>0$ put
$A=\{x:\widehat d_x>D/2\}$, $V=\sum_{x\in A}n_x$ and
$v_x=(\widehat d_x-D/2)_+$. On $A$, $(I-\widehat P_m)v\le1$ by the
first-step equations. Balance gives
\begin{equation*}
 \sum_{xy}n_{xy}(v_x-v_y)^2
   =2\sum_x n_x v_x((I-\widehat P_m)v)_x\le D V .
\end{equation*}
Follow a simple observed path from a maximizer to its first exit from
$A$. Its length is at most $|A|\le V$ and every edge has count at least
one. Hence $D^2/4\le D V^2$.

If $D\ge\varepsilon b$ along a subsequence for some $0<\varepsilon\le1$,
put $t=\lfloor\varepsilon b/4\rfloor$. For $x\in A$,
$\widehat d_x\le t+D\Pp_x^{\widehat P_m}(\tau_a>t)$, so the probability
is at least $1/4$. Conditioning at each departure and using \eqref{eq:balance},
\begin{equation*}
 \widehat Q_m[L\one_{\{L>t\}}]
 \ge \widehat Q_m\sum_{s<L}\one_{\{X_s\in A,\,L-s>t\}}
 =\frac1m\sum_{x\in A}n_x\Pp_x^{\widehat P_m}(\tau_a>t)
 \ge \frac{V}{4m}.
\end{equation*}
Since $t\le b$ and $V\ge\sqrt D/2$, we obtain
\begin{equation*}
 \widehat Q_m[L(L\wedge b)\one_{\{L>t\}}]
 \ge \frac{tV}{4m}\ge c\varepsilon^{3/2}\frac{b^{3/2}}m
\end{equation*}
eventually, contradicting \eqref{eq:tail}. Thus $D=o(b)$.

Finally $L^3-L=6\sum_{s=1}^{L-1}s(L-s)$. Conditioning at time $s$
bounds the fitted mean of $L-s$ on $\{s<L\}$ by $D$. It follows that
\begin{equation*}
 0\le \widehat Q_m L^2-H_m(b)\le b^{-1}\widehat Q_m L^3
 \le b^{-1}(1+3D)\widehat Q_m L^2 .
\end{equation*}
The coefficient tends to zero, so \eqref{eq:C} gives assertion~2.
\end{proof}

The exponent $4/3$ is sufficient for this implication. The proof does not show that it
is the smallest possible. Section~\ref{sec:birth} determines the exact order for
a family of birth and death chains.

The information bound can be estimated in two ways.
Proposition~\ref{prop:variance} projects using the observed cycles.
Alternatively one could calculate the bound under the fitted Markov law. Denote the latter quantity by $V_C(\widehat P_m)$,
setting it to zero for a missing destination.

\begin{corollary}\label{cor:modelvar}
Under \eqref{eq:moment}, on the event in Theorem~\ref{thm:all}, the
following statements are equivalent.
\begin{enumerate}
\item $\widehat Q_m L^2\to QL^2$.
\item $V_C(\widehat P_m)\to V_C(P)$ for every fixed bounded $f$ and
every finitely supported probability row $q$.
\end{enumerate}
If $E$ has at least two states, it suffices in the second assertion to
take $q=\delta_a$ and $f=\one_{\{j\}}$ for one $j\ne a$.
\end{corollary}
\begin{proof}
Assume convergence of the second moments. By \eqref{eq:word} and
the minimum argument of Proposition~\ref{prop:variance}, we have
convergence in total variation with weight $L^2$. Under the fitted law
the span of the edge counts consists of the constants and the scores.
Indeed, the constant is the sum of the counts out of $a$ and any centred
linear combination of counts belongs to the score space by
Lemma~\ref{lem:relations} for that law. Thus the projection of the fitted
first-visit influence function on these counts has squared norm
$V_C(\widehat P_m)$. Both lower bounds in the proof of
Proposition~\ref{prop:variance} apply with $\widehat Q_m$ in place of
$F_m$. Each word used in a fixed contrast eventually has positive fitted
probability. This proves sufficiency.

For the specified response, write $\mu_{j,m}=\widehat Q_m N_j$. By
Section~\ref{sec:boot-necessity} the fitted gradient is
\begin{equation*}
 \frac{2\mu_{j,m}}{M_m^3}(L-M_m)-\frac{N_j-\mu_{j,m}}{M_m^2}.
\end{equation*}
The first coefficient tends to a strictly positive limit and $N_j$
has a uniform geometric tail by Section~\ref{sec:boot-necessity}. Boundedness of the squared norm therefore
implies $\sup_m\widehat Q_m L^2<\infty$. Now
$\widehat Q_m(LN_j)\to Q(LN_j)$ by \eqref{eq:word} after truncating $N_j$,
with a uniformly small remainder by Cauchy--Schwarz. Also the first two
moments of $N_j$ converge. Expanding the squared norm leaves only
$\widehat Q_m L^2$ to be determined, which proves necessity. For a single
state the conclusion is immediate.
\end{proof}

\section{Closed paths and the moment of order five halves}\label{sec:loops}

We now average \eqref{eq:covariance} for unit rewards. Recall that
$p_\gamma$ is the product of the transition probabilities around a loop,
and $h_\gamma$ is the probability that a cycle meets the loop. Put
$\Lambda=\sum_\gamma|\gamma|p_\gamma h_\gamma$. The next identity
expresses the mean discrepancy in \eqref{eq:mass} in terms of these two
quantities. We write $B_m(n)$ for the value of $B_m$ at table $n$.

\begin{lemma}\label{lem:loop}
For every feasible table $n$ of $m$ cycles,
\begin{equation}\label{eq:loop}
 \frac m2 A_m(n)B_m(n)=\sum_\gamma |\gamma|\,A_m(n-N(\gamma)).
\end{equation}
In particular $B_m\ge0$ and
\begin{equation}\label{eq:meanloop}
 \frac m2\E B_m=\sum_\gamma |\gamma|p_\gamma\{1-(1-h_\gamma)^m\}.
\end{equation}
\end{lemma}
\begin{proof}
For $v=w=1$, \eqref{eq:covariance} gives \eqref{eq:loop} directly.
A loop can be inserted into a feasible residual tuple precisely when the tuple meets the
loop. Necessity follows from connectedness and sufficiency from insertion at a common
vertex. For fixed $\gamma$ put $n'=n-N(\gamma)$. The transition product at $n$ factors as
$p_\gamma\prod_{xy}p_{xy}^{n'_{xy}}$. Summing the latter product times $A_m(n')$ over the
admissible residual tables gives the probability that at least one of $m$ independent
cycles meets $\gamma$, namely $1-(1-h_\gamma)^m$. All summands are nonnegative. Summation
over $\gamma$ proves \eqref{eq:meanloop}.
\end{proof}

\subsection{Convergence of the fitted second moment}

The loop series characterizes convergence of the fitted second moment in $L^1$. The
following bound on the series gives a sufficient condition in terms of the return time
alone. To prove almost sure convergence we compare the numbers of
possible insertions into a subsample and into the whole sample. For the
moment bound, we assign each loop to the first vertex where the observed
cycle meets it. The numbers of later returns to these vertices, suitably
centred and scaled, give martingale differences. Summing them before
applying H\"older's inequality is what yields the exponent $5/2$.

\begin{theorem}\label{thm:moment}
Under \eqref{eq:moment}, $\widehat Q_mL^2\xrightarrow{L^1}QL^2$ if and only if
$\Lambda<\infty$. In this case convergence also holds almost surely. Moreover, for a
universal constant $C$,
\begin{equation}\label{eq:five}
 \Lambda\le C QL^{5/2}.
\end{equation}
Consequently $QL^{5/2}<\infty$ suffices for \eqref{eq:C} for every diverging simulation horizon.
\end{theorem}
\begin{proof}
\emph{Convergence in mean.}
Let $\mathcal G_m=\sigma(\mathcal T_m,C_{m+1},C_{m+2},\ldots)$ as in Lemma~\ref{lem:max}.
By that lemma,
\begin{equation*}
 \widehat Q_mL^2=B_m+\E[L^2(C_1)\mid\mathcal G_m].
\end{equation*}
An event in every $\mathcal G_m$ is invariant under each finite permutation of the
cycles. The Hewitt--Savage zero-one law and reverse martingale convergence therefore give
convergence of the second term to $QL^2$ almost surely and in $L^1$. By nonnegativity of
$B_m$, convergence of the fitted moment in $L^1$ is equivalent to $\E B_m\to0$. In
\eqref{eq:meanloop}, $m^{-1}\{1-(1-h)^m\}\le h$ and the left side of this inequality
tends to zero for each $h\in[0,1]$. Dominated convergence applies if $\Lambda<\infty$. If
$\Lambda=\infty$, the bound $1-(1-h)^m\ge h$ gives $\E B_m=\infty$ for every $m$.

\emph{Almost sure convergence.}
Suppose $\Lambda<\infty$ and fix $l\le m$. We prove $\E[B_l\mid\mathcal G_m]\ge B_m$. The
future cycles are independent, so condition on $\mathcal T_m=n$. Use $A_0(0)=1$ and
$A_0(u)=0$ for $u\ne0$. For a table $u$, the number of ordered tuples with first $l$
cycles of table $u$ is $A_l(u)A_{m-l}(n-u)$. Consequently \eqref{eq:loop} gives
\begin{equation*}
 \frac l2 A_m(n)\E[B_l\mid\mathcal T_m=n]
   =\sum_{\gamma}|\gamma|\!
       \sum_{u:\, A_l(u)>0} A_l(u-N(\gamma)) A_{m-l}(n-u).
\end{equation*}
For a fixed loop, the inner sum counts the residual $m$-tuples with table $n-N(\gamma)$
whose first $l$ cycles meet the loop. Indeed this meeting is exactly the feasibility
condition on $u$ after insertion. Every residual tuple counted by $A_m(n-N(\gamma))$
meets the loop somewhere, since $n$ is feasible. Under a uniform permutation a specified
meeting cycle lies among the first $l$ with probability $l/m$. Thus the inner sum is at
least $(l/m)A_m(n-N(\gamma))$. A second use of \eqref{eq:loop} proves the claim.

The sequence $B_u,B_{u-1},\ldots,B_l$ is therefore a nonnegative submartingale in that
order. Apply the maximal inequality and let $u\to\infty$ to obtain
\begin{equation*}
 \Pp\left(\sup_{m\ge l} B_m>x\right)\le \E B_l/x,\qquad x>0 .
\end{equation*}
The right side tends to zero as $l\to\infty$. Hence $B_m\to0$ almost surely. For each
fixed $d$ and eventually $\sqrt{N_m}\ge d$,
\begin{equation*}
 \widehat Q_m[L^2\one_{\{L\le d\}}]\le H_m(\sqrt{N_m})\le\widehat Q_m L^2.
\end{equation*}
Use \eqref{eq:word} on the left and let $d\to\infty$ to obtain \eqref{eq:C}.

\emph{Proof of the moment bound.}
Assume $QL^{5/2}<\infty$. The series $\Lambda$ is the expectation of the total mass of
the loops met by a cycle, where the mass of $\gamma$ is $|\gamma|p_\gamma$. Assign each
of these loops to the time of its first meeting with the cycle. This time is necessarily
a first visit to a vertex. Write $A(t)$ for the assigned mass at time $t$, zero if there
is no such meeting. We shall construct martingale differences $Z_t$ such that
\begin{equation*}
 \E A(t)\le\E[L^2 Z_t],\qquad
 \sup_{u\ge1}\E\left|\sum_{t=1}^u Z_t\right|^5\le C QL^{5/2}.
\end{equation*}
These two estimates allow us to sum over $t$ before applying H\"older's inequality.

\emph{The conditional return law.}
On a cycle consider the first visit at time $t<L$ to a state $i\ne a$. Put
$A_t^0=\{X_0,\ldots,X_{t-1}\}$, $q_t=\Pp_i(T_{A_t^0}<T_i^+)$ and $r_t=1-q_t$, where $T_B$
denotes the hitting time of a set $B$. Here $q_t>0$ by irreducibility. Let $K_t^0$ count
the returns to $i$ before the first subsequent hit of $A_t^0$. Put
\begin{equation*}
 Z_t=q_t(K_t^0+1)-1
\end{equation*}
on these first visits, and set $Z_t=K_t^0=0$ elsewhere. Let $\mathcal F_t$ be generated
by the path stopped at $t\wedge L$ and the variables $K_s^0$, $s<t$. On a first visit,
\begin{equation*}
 \Pp(K_t^0=k\mid\mathcal F_t)=q_t r_t^k,\qquad k\ge0 .
\end{equation*}
To verify this under the enlarged conditioning, fix an atom of $\mathcal F_t$
of positive probability giving a first visit. Split the continuation
into $k$ first returns from $i$ to $i$ avoiding $A_t^0$ and a terminal
path from $i$ to $a$ hitting $A_t^0$ before returning to $i$. Deleting
the $k$ returns leaves all earlier $K_s^0$ unchanged, since $X_s$ and
its predecessors belong to $A_t^0$. Inserting any such returns has the
same property. Thus the restrictions from the earlier counts specify
a set $\mathcal B$ of possible terminal paths, independent of $k$.
Writing $p(\xi)$ for the product of the transitions of a path $\xi$,
the mass of these continuations, apart from the fixed prefix, is
\begin{equation*}
 \sum_{\xi_1,\ldots,\xi_k}\prod_{l=1}^k p(\xi_l)
                \sum_{\eta\in\mathcal B}p(\eta)
 = r_t^k\sum_{\eta\in\mathcal B}p(\eta).
\end{equation*}
Here each $\xi_l$ ranges over the admissible first returns. Normalizing
over $k\ge0$ proves the conditional law. The product also gives conditional
independence of the return paths and the terminal path given $k$. Each
return has the law conditioned on $T_i^+<T_{A_t^0}$ when $r_t>0$, and the
conditional law of the terminal path is independent of $k$.

\emph{The mass at a new vertex.}
At a first visit to $i$ the assigned loops are precisely those containing $i$ and
avoiding $A_t^0$. Write $q=q_t$ and $r=r_t$ temporarily. For $r>0$ denote a successful
return length by $D$ and take its moments under the conditional return law just
described. For $r=0$ set $D=0$, since then $K_t^0=Z_t=0$ and the assigned mass vanishes.

For a loop of length $l$ with $k$ occurrences of $i$ among its $l$ departure sites, the
ratio of the number of distinct rotations to the number starting at $i$ is $l/k$. Indeed,
if the loop is the $h$-fold repetition of a primitive word, the respective numbers are
$l/h$ and $k/h$. Thus the mass assigned at this visit, counting the factor $|\gamma|$ and
all roots, equals
\begin{equation*}
 \sum_{k\ge1}\frac{r^k}{k}\E[(D_1+\cdots+D_k)^2]
 =\frac rq\E[D^2]+\frac{r^2}{q^2}(\E D)^2 ,
\end{equation*}
where the $D_\ell$ are independent copies of $D$. In fact, a word rooted at $i$ with $k$
occurrences of $i$ splits uniquely into $k$ first returns. These words have total
probability $r^k$. For a length $l$ the change of root contributes $l/k$ and the mass
itself contributes a further factor $l$. Expanding the square now gives the two series
$\sum_{k\ge1}r^k$ and $\sum_{k\ge1}(k-1)r^k$.

Write $L=R+\sum_{\ell=1}^{K_t^0}D_\ell$ with $R$ equal to the prefix and terminal lengths
combined. Conditional on $\mathcal F_t$, $Z_t$ has mean zero and the expectations of
$K_t^0Z_t$ and $K_t^0(K_t^0-1)Z_t$ are $r/q$ and $4r^2/q^2$, respectively, by the
factorial moment formula $\E[(K_t^0)_j\mid\mathcal F_t]=j!(r/q)^j$, where
$(k)_j=k(k-1)\cdots(k-j+1)$.

Expanding the conditional second moment of $L$ given $K_t^0$, the term in $R^2$ cancels
after multiplication by $Z_t$ and averaging over $K_t^0$. Independence of the terminal
part gives
\begin{equation*}
 \E[L^2 Z_t\mid\mathcal F_t]
 =\frac rq\E[D^2]+2\E[R\mid\mathcal F_t]\frac rq\E D
      +\frac{4r^2}{q^2}(\E D)^2 .
\end{equation*}
This dominates $A(t)$, including when $r=0$. All the displayed return moments at a
possible first visit are finite by $\alpha_i\E_i\tau_a^2\le QL^2$. The previous
factorization gives a terminal path of finite conditional second moment as well, since
$q>0$.

\emph{Summation over new vertices.}
The variables $Z_t$ are martingale differences with respect to $\mathcal F_{t+1}$, with
conditional second and fifth absolute moments bounded by constants times
$\one_{\{t<L\}}$, by the geometric law. In particular $L^2 Z_t$ is integrable by
H\"older's inequality and the assumed moment of $L$. For the uniform moment bounds,
observe that $\Pp(q_t(K_t^0+1)>x\mid\mathcal F_t)\le\exp(1-x)$ on a first visit,
uniformly in $q_t$. For integer $u\ge1$ put $S_u^0=\sum_{t=1}^u Z_t$ and
$Y_u^0=\E|S_u^0|^5$. Applying Taylor's inequality to $|x+y|^5$, with remainder after the
linear term bounded by $C(|x|^3y^2+|y|^5)$, and conditioning at each step gives
\begin{equation*}
 Y_u^0\le C\E\left[L\left(1+\max_{v\le u}|S_v^0|^3\right)\right]
 \le C QL+C(QL^{5/2})^{2/5}(Y_u^0)^{3/5}.
\end{equation*}
Here $S_0^0=0$. For the first inequality the linear terms have zero expectation and
$\sum_{t\le u}\one_{\{t<L\}}\le L$. For the second, apply H\"older's inequality with
exponents $5/2,5/3$, followed by Doob's $L^5$ inequality. Young's inequality bounds the
product by $Y_u^0/2+C QL^{5/2}$. Absorbing the first term gives $Y_u^0\le C QL^{5/2}$
uniformly in $u$.

The expected mass assigned up to $u$ is bounded by $\E[L^2\sum_{t=1}^u Z_t]$. H\"older's
inequality with exponents $5/4$ and $5$ bounds this by $C QL^{5/2}$. Monotone convergence
for the assigned masses proves \eqref{eq:five}.
\end{proof}

\subsection{The discrepancy on a fixed pair of edges}

The sum in \eqref{eq:mass} may fail to converge to zero even though
each of its entries is of order $1/m$. The following limit shows why inspecting a fixed finite set
of entries can miss this discrepancy. For a fixed pair, the limit is obtained
by replacing the ratio of the numbers of compatible samples in \eqref{eq:covariance} by the transition product $p_\gamma$.

\begin{proposition}\label{prop:local}
Let $e=(x,y)$ and $e'=(z,t)$ have all endpoints different from $a$. Then
almost surely and in $L^1$,
\begin{equation*}
 m \mathsf D_m(e,e')\longrightarrow
 2\{\one_{\{e=e'\}}p_{xy}U_{yx}+p_{xy}p_{zt}U_{yz}U_{tx}\}.
\end{equation*}
If either edge is incident to $a$, the entry is identically zero.
\end{proposition}
\begin{proof}
For $b_\gamma\ge0$ such that $c=\sum_\gamma b_\gamma p_\gamma<\infty$ put
\begin{equation*}
 G_m=\sum_\gamma b_\gamma
 \frac{A_m(\mathcal T_m-N(\gamma))}{A_m(\mathcal T_m)} .
\end{equation*}
By the insertion argument of Lemma~\ref{lem:loop},
$\E G_m=\sum_\gamma b_\gamma p_\gamma\{1-(1-h_\gamma)^m\}\uparrow c$,
since every loop is hit with positive probability. The residual tuples
in the proof of Theorem~\ref{thm:moment} whose first $l$ cycles meet a
given loop form a subset of all residual tuples. Hence
$\E[G_l\mid\mathcal G_m]\le G_m$ for $l\le m$. Fix $l$ and put
$D_{l,m}=G_m-\E[G_l\mid\mathcal G_m]$. These differences form a
nonnegative supermartingale in the order $u,u-1,\ldots,l$. Stopping
at the first excess over $\varepsilon>0$ gives
\begin{equation*}
 \Pp\left(\max_{l\le m\le u}D_{l,m}>\varepsilon\right)
 \le\frac{\E G_u-\E G_l}{\varepsilon}
 \le\frac{c-\E G_l}{\varepsilon}.
\end{equation*}
Since $\E[G_l\mid\mathcal G_m]\to\E G_l$ almost surely, $\liminf_m G_m
\ge\E G_l$ for each $l$. Letting $u\to\infty$ bounds
$\Pp(\limsup_m G_m>c+\varepsilon)$ by $(c-\E G_l)/\varepsilon$.
Now let $l\to\infty$. This proves almost sure convergence to $c$,
and convergence of the means gives convergence in $L^1$.

Take $b_\gamma=N_e(\gamma)N_{e'}(\gamma)/|\gamma|$.
By \eqref{eq:covariance}, $2G_m=m \mathsf D_m(e,e')$. Root at a marked
occurrence of $e$. The fraction of roots beginning with $e$ is
$N_e(\gamma)/|\gamma|$. If the second mark coincides with the first,
the rest of the walk goes from $y$ to $x$ before absorption, giving
$p_{xy}U_{yx}$ when $e=e'$. For distinct marks the two intervening
walks go from $y$ to $z$ and from $t$ to $x$, respectively. Summation
over both lengths, including zero, gives $p_{xy}U_{yz}p_{zt}U_{tx}$.
These sums are finite by Section~\ref{sec:cycles}. Loops avoid $a$,
which proves the last assertion.
\end{proof}

Theorem~\ref{thm:moment} gives a sufficient moment condition over the
whole class of chains. The next example shows how the same return-time
law can lead to different conclusions about \eqref{eq:C}.

\section{Two reversible chains with the same estimates}\label{sec:tree}

Consider the infinite binary tree with root $a$. Put $c=1/10$ and
$a_r=c r^{-4}$ for $r\ge1$. Each edge from level $r-1$ to level $r$
has conductance $2^{-r}a_r$. Add a branch $a,s,z$ with conductance $c$
on both edges, and a loop at $a$ of weight $1-2c$, counted once.
The transition probabilities are proportional to the conductances at
the departure vertex. The second chain records only the level on the
binary tree and distinguishes $a,s,z$. At each vertex of level $r\ge1$
the probability of a move to the parent is $a_r/(a_r+a_{r+1})$.
Thus the projected process is Markov with conductance $a_r$ between
levels $r-1$ and $r$. We call it the radial
chain. Both chains are reversible and have at most four possible
successors at each state. The sums of incident conductances give
an invariant measure. Its mass at $a$ is one and its total mass,
which equals the common mean return time, is
\begin{equation*}
 M=1+2c+2\sum_{r\ge1}a_r.
\end{equation*}
In particular both chains are positive recurrent.

We take $q=\delta_z$ and $f=\one_{\{a\}}$, so that $p_{az}=0$.
A cycle through $s$ has length $2+2N_z$, where $N_z$ counts visits
to $z$ and has the geometric law on $\{0,1,\ldots\}$ with mean one.
The mean time from $s$ to $a$ is $1+2\E[N_z\mid X_1=s]=3$.
From $z$ one more step is needed. Hence $M_q=5$, and
\eqref{eq:responsecycle} gives $S=1/M-5/M^2$. If $z$ has been visited,
write $\overline N_z$ for the average of $N_z$ over the cycles through $s$.
The fitted probability of going from $s$ to $z$ is
$\overline N_z/(1+\overline N_z)$, giving
\begin{equation*}
 \widehat S_m=\frac{1}{M_m}-\frac{3+2\overline N_z}{M_m^2}.
\end{equation*}
The radial projection preserves the length of every cycle and the
visits to $s,z$. Thus the two estimates coincide for every $m$,
including samples on which $z$ is absent. We shall see that the fitted
return times nevertheless have different second moments. We use
natural logarithms unless the base is indicated.

\begin{theorem}\label{thm:tree}
For each chain and every $p>0$, $QL^p<\infty$ if and only if $p<5/2$.
For the radial chain $\widehat Q_m L^2\to QL^2$ almost surely and in
$L^1$, so that \eqref{eq:C} holds for every $N_m\to\infty$.
For the binary tree, $\E[\widehat Q_m L^2]=\infty$ for each $m\ge1$.
Put $A=4c/27$. On this tree, almost surely,
\begin{equation*}
 \frac{H_m(\sqrt m)}{\log m}\longrightarrow A,\qquad
 \frac{H_m(x\sqrt{m\log m})}{\log m}\longrightarrow A
 \quad (x>0).
\end{equation*}
On the same event, for every $N=N_m$ with $N_m/m\to\lambda\in(0,\infty)$,
\begin{equation*}
 \mathcal L^{\,*}\!\left(\sqrt{\frac{N}{\log m}}\,
       (\widehat S^{\,*}-\widehat S_m)\right)
 \ \Longrightarrow\
 \mathcal N\!\left(0,MA\left(\frac{10-M}{M^3}\right)^2\right).
\end{equation*}
In particular the conditional laws at scale $\sqrt N$ are not tight.
\end{theorem}

On the radial chain all visits to one level are pooled when fitting a
transition row. On the tree, two visits to that level may concern
different rows. We shall express the difference in terms of the
numbers of entries into subtrees. For a subtree visited in just one
cycle, the variation in the time spent there contributes to the fitted
second moment even when the number of observed cycles is large.

\subsection{Passage times and the return-time moments}\label{sec:tree-passage}

Let $D$ denote the greatest level attained during a cycle in the
binary part of the tree, with $D=0$ on other cycles. Write $h_r$ for the expected
number of distinct vertices visited at level $r$. To hit a specified
vertex at level $r$, the chain must first take the unique edge from
$a$ on the path to this vertex. Label the successive edge
conductances on the path by $w_l=2^{-l}a_l$. Side excursions return
almost surely. Thus, for the probabilities $p_l$ of reaching the
vertex before $a$ starting at position $l$ on the path,
\begin{equation*}
 p_0=0,\quad p_r=1,\quad
 w_l(p_l-p_{l-1})=w_{l+1}(p_{l+1}-p_l),\qquad 1\le l<r .
\end{equation*}
The hitting probability per cycle is $w_1p_1=(\sum_{l=1}^r 1/w_l)^{-1}$.
Summing over the $2^r$ vertices, and repeating the calculation on the
radial chain with $w_l=a_l$, gives
\begin{equation*}
 h_r=\frac{2^r}{\sum_{l=1}^r 2^l/a_l}
     =\frac{a_r}{2}\{1+O(r^{-1})\},\qquad
 \Pp(D\ge r)=\left(\sum_{l=1}^r 1/a_l\right)^{-1}\asymp r^{-5}.
\end{equation*}
For the first estimate use
$\sum_{j=0}^{r-1}2^{-j}(1-j/r)^4=2+O(r^{-1})$.

\emph{Passages to a parent.}
For an integer $t\ge2$ let $R_t$ count the times $0\le l<L$ spent at
$a,s,z$ or at levels $1$ through $t$. Delete the times spent at
deeper levels. An excursion from a vertex at level $t$ to a child
and back becomes a self-transition of that vertex. Its conductance
is the total conductance $2^{-t}a_{t+1}$ of the two edges to the
children. The retained path is therefore a cycle of a reversible
finite chain with the same mean visit counts at the retained vertices.

Denote the mean and variance of the time from level $r$ to the parent
in this chain by $u_{r,t}$ and $v_{r,t}$. At each visit to the vertex
the probability of moving to the parent is $1/(1+\beta_r)$, where
$\beta_r=a_{r+1}/a_r$. The number of child excursions before that move
has a geometric distribution with mean $\beta_r$ and variance
$\beta_r(1+\beta_r)$. At $r=t$ each excursion takes one step, whence
$u_{t,t}=1+\beta_t$ and $v_{t,t}=\beta_t(1+\beta_t)$. At $r<t$,
conditional on their number, the excursions have independent lengths
of mean $1+u_{r+1,t}$ and variance $v_{r+1,t}$. Consequently
\begin{align*}
 u_{r,t}&=1+\beta_r(1+u_{r+1,t}),\\
 v_{r,t}&=\beta_r v_{r+1,t}
       +\beta_r(1+\beta_r)(1+u_{r+1,t})^2 .
\end{align*}
Multiplication by $a_r$ and summation give, for $1\le r\le t$,
\begin{align*}
 a_r u_{r,t}&=a_r+2\sum_{l=r+1}^t a_l+a_{t+1},\\
 a_r v_{r,t}&=a_t v_{t,t}
     +\sum_{l=r}^{t-1} a_{l+1}(1+\beta_l)(1+u_{l+1,t})^2 .
\end{align*}
Since $\sum_{l>r} l^{-4}=1/(3r^3)+O(r^{-4})$, the first identity
gives $u_{r,t}=2r/3+O(1+r^4/t^3)$. Inserting this in the second
shows that its summand at $l<t$ is
$(8c/9)l^{-2}+O(l^{-3}+l/t^3)$. Thus, uniformly in $r\le t$,
\begin{equation*}
 v_{r,t}=8r^3/9+O(r^2+r^4/t),\qquad
 u_{r,t}\le Cr,\qquad v_{r,t}\le Cr^3 .
\end{equation*}

\emph{A lower tail bound.}
For fixed $r$, the passage times on a common path increase to the
unrestricted passage time as $t\to\infty$. Monotone convergence
applied to the first two moments gives unrestricted means
$u_r\sim2r/3$ and variances $v_r\sim8r^3/9$ as $r\to\infty$.
By the strong Markov property successive passages to ancestors are
independent. Starting at level $r$, the time to $a$ therefore has
mean $\sum_{l\le r}u_l\asymp r^2$ and variance
$\sum_{l\le r}v_l=O(r^4)$. Applying the Paley--Zygmund inequality
at the first visit to level $r$ gives constants $c_1,c_2>0$ with
\begin{equation*}
 \Pp(L>c_1r^2)\ge c_2\Pp(D\ge r)\gtrsim r^{-5}.
\end{equation*}
Taking $r=\lceil\sqrt{y/c_1}\,\rceil$ yields
$\Pp(L>y)\gtrsim y^{-5/2}$ and hence $QL^{5/2}=\infty$.

\emph{Upper bounds by retaining finitely many levels.}
For a reversible chain write $R$ for a cycle length, $\mu_x$ for the
mean number of visits to $x$ and $d_x$ for the mean time from $x$ to
$a$. Splitting a cycle at a marked visit to $x\ne a$ gives
\begin{equation}\label{eq:tree-cubic}
 \frac{\E(R^3-R)}6
 =\E\sum_{l=1}^{R-1} l(R-l)=\sum_{x\ne a}\mu_x d_x^2 .
\end{equation}
In fact the reversed prefix and the suffix are paths from $x$ stopped
at $a$. Each ordered pair of such paths determines a unique marked
cycle. By detailed balance its probability equals the product of the
two path probabilities times $\pi_x/\pi_a=\mu_x$. Summing the product
of their lengths proves the last equality, even for infinite moments.

For $R_t$ the mean time to $a$ from level $r$ is
$\sum_{l\le r}u_{l,t}\le Cr^2$, and the total mean number of visits
to that level is $a_r+a_{r+1}$. Each level thus contributes at most
a constant to the right side of \eqref{eq:tree-cubic}, so $QR_t^3=O(t)$.
To obtain higher moments, count nondecreasing $j$-tuples of times in
$\{0,\ldots,R_t-1\}$. For each choice of the first $j-1$ times,
conditional on the retained path up to the last of these times, the
expected number of final choices is at most $Ct^2$. At time zero this
mean is $QR_t\le M$, and elsewhere it is the mean time to $a$.
As the number of tuples lies between $R_t^j/j!$ and $R_t^j$,
\begin{equation*}
 QR_t^j\le j!\,Ct^2 QR_t^{j-1}\quad(j\ge4),\qquad
 QR_t^4=O(t^3),\quad QR_t^6=O(t^7).
\end{equation*}
On $\{r\le D<2r\}$ we have $L=R_{2r}$. Hence, for $0<p\le 5/2$,
\begin{equation*}
 Q[L^p\one_{\{r\le D<2r\}}]
 \le (QR_{2r}^3)^{p/3}\Pp^{\,1-p/3}(D\ge r)
 \le C r^{2p-5}.
\end{equation*}
Summing over $r=1,2,4,\ldots$ proves $QL^p<\infty$ for $p<5/2$,
since on $\{D=0\}$ all moments are finite. Starting the sum at
$r=t$ and doubling $r$ at each step also gives
\begin{equation*}
 Q(L-R_t)=O(t^{-3}),\qquad Q[(L-R_t)^2]=O(t^{-1}).
\end{equation*}
Here we used $0\le L-R_t\le L\one_{\{D>t\}}$.

\subsection{Entries into subtrees and the fitted moments}\label{sec:tree-subtrees}

Here and below the edge sums omit self-transitions. Orient each
edge $e$ away from $a$, including the two edges of the branch $a,s,z$.
In one retained cycle let $C_e$ be the number of
crossings of $e$ in this direction and $V_e$ the number of visits to
the subtree entered, including its initial vertex. We suppress the
dependence of $V_e$ on $t$. Write $C_e^{\,(m)},V_e^{\,(m)}$ for
the sums over the first $m$ cycles. Omit terms with zero entry count
in ratios. The same notation applies to the radial chain, where a
subtree on the main path consists of the levels at or beyond an edge.

\emph{The fitted passage means.}
Every edge is crossed equally often in both directions in each
complete cycle. The fitted chain is therefore reversible. Fitting
and then deleting visits below the retained part gives the same
kernel as fitting the retained paths. Indeed, each transition from a
boundary vertex to a child returns to that vertex with probability
one and contributes one self-transition after deletion. The other
departure counts on the retained part are unchanged.

For an observed edge $e$ with child $i$ and parent $j$, the fitted
mean time from $i$ to $j$ is $V_e^{\,(m)}/C_e^{\,(m)}$.
To see this, let $d(x)$ be the fitted mean time from $x$ to $j$
in the retained chain, with $d(j)=0$. Write $e\preceq x$ when $e$
lies on the path from $a$ to $x$. Multiplying the first-step equations
by the retained departure counts and summing over the subtree gives,
with $n_{xy}^{\,(t)}$ denoting the retained transition counts,
\begin{equation*}
 V_e^{\,(m)}
 =\sum_{x:e\preceq x}\sum_y n_{xy}^{\,(t)}\{d(x)-d(y)\}
 =C_e^{\,(m)}d(i),
\end{equation*}
since opposite internal crossings cancel.

The fitted mean time $\widehat d_x$ from $x$ to $a$ in the retained
chain is the sum of the fitted passage means over $e\preceq x$.
By \eqref{eq:balance} the fitted mean visit counts $\widehat\mu_x$ satisfy
$\sum_{x:e\preceq x}\widehat\mu_x=V_e^{\,(m)}/m$.
Now $R^2-R=2\sum_{l=1}^{R-1}(R-l)$, so the fitted mean of
$R_t^2-R_t$ is $2\sum_{x\ne a}\widehat\mu_x\widehat d_x$.
For the cubic moment use \eqref{eq:tree-cubic} and
$\widehat d_x^{\,2}\le t\sum_{e\preceq x}(V_e^{\,(m)}/C_e^{\,(m)})^2$.
Interchanging the vertex and edge sums gives
\begin{align}
 \widehat Q_m R_t^2
   &=F_m R_t+\frac2m\sum_e\frac{(V_e^{\,(m)})^2}{C_e^{\,(m)}},
       \label{eq:tree-square}\\
 \widehat Q_m(R_t^3-R_t)
   &\le\frac{6t}{m}\sum_e\frac{(V_e^{\,(m)})^3}{(C_e^{\,(m)})^2}
     \le 6t^2 F_m R_t^3 .\label{eq:tree-cube-bound}
\end{align}
For the last inequality, convexity with weights proportional to the
entry counts of the individual cycles gives
\begin{equation*}
 \frac{(V_e^{\,(m)})^j}{(C_e^{\,(m)})^{j-1}}
 \le mF_m\!\left[\frac{V_e^j}{C_e^{j-1}}\one_{\{C_e>0\}}\right],
 \qquad j=2,3,
\end{equation*}
where the integrand is zero for $C_e=0$. At each depth the subtrees
are disjoint, so the sum of $V_e^j$ over that depth is at most
$R_t^j$.

\emph{The contribution of one cycle.}
Fix an edge entering level $r$. Conditional on $C_e=n\ge1$, the
$n$ sojourns in its subtree are independent parent passage times.
In fact, remove the parts from entry at the child until return to
the parent, marking their positions in the remaining path. For a
fixed such path, the probability of a completion factors into its
outside probability, including the $n$ entries, times the product of
the $n$ passage probabilities. The latter sum to one over all
completions. This also proves the conditional assertion with just
$n$ specified. In particular
\begin{equation*}
 Q[V_e\mid C_e=n]=nu_{r,t},\qquad
 Q[V_e^2/C_e\mid C_e=n]=nu_{r,t}^2+v_{r,t}.
\end{equation*}

For the binary tree let $U_{k,t}$ sum $V_e^2/C_e$ over edges
entering levels $k$ through $t$ of the binary part. At level $r$ the
sum of $QC_e$ is $a_r$, by the occupation formula and the unit mass
at $a$. The sum of $\Pp(C_e>0)$ is $h_r$. Thus for $1\le k\le t$,
\begin{equation}\label{eq:tree-U}
 QU_{k,t}=\sum_{r=k}^t(a_r u_{r,t}^2+h_r v_{r,t})
         =\frac{4c}{9}\log(t/k)+O(1),\qquad
 U_{k,t}\le tR_t^2 .
\end{equation}
Indeed, by Section~\ref{sec:tree-passage},
$a_r u_{r,t}^2=O(r^{-2})$ and
$h_r v_{r,t}=4c/(9r)+O(r^{-2}+t^{-1})$. The error in
\eqref{eq:tree-U} is therefore uniform in both endpoints.

For later use let $u_e$ denote the unrestricted mean passage time to
the parent. With $V_e$ now counting all visits to the subtree,
$QV_e=(QC_e)u_e$ by the same decomposition. Summing the true mean
time remaining at each visit, as in \eqref{eq:tree-square}, gives
for either chain
\begin{equation*}
 QL^2=M+2\sum_e (QV_e)u_e=M+2\sum_e (QC_e)u_e^2 .
\end{equation*}
The interchange of sums here uses nonnegativity.

This calculation also identifies the loop sum on any rooted tree
with possible holding probabilities and $QL^2<\infty$. Let $v_e$ be the
variance of the unrestricted passage time from the child to its parent
and let $h_e=Q(C_e>0)$. Then
\begin{equation}\label{eq:tree-lambda}
 \Lambda=\sum_e h_e v_e .
\end{equation}
Indeed, conditional on $C_e^{\,(m)}=n>0$, the total $V_e^{\,(m)}$
is a sum of $n$ independent passage times, by the same decomposition
over the $m$ cycles. Its conditional second moment divided by $n$ is
$nu_e^2+v_e$. Use \eqref{eq:tree-square} without truncation and subtract
the preceding expression for $QL^2$. Since $\E F_m L^2=QL^2$, we obtain
$m\E B_m/2=\sum_e v_e\{1-(1-h_e)^m\}$. Taking $m=1$ in
\eqref{eq:meanloop} gives \eqref{eq:tree-lambda}, also for infinite sums.

\subsection{The fitted return time on the two chains}

\begin{proof}[Proof of Theorem~\ref{thm:tree}]
Section~\ref{sec:tree-passage} proves the assertion on moments.
For the radial chain, the levels contribute
$\sum_{r\ge1}\Pp(D\ge r)v_r<\infty$ to \eqref{eq:tree-lambda},
since $\Pp(D\ge r)=O(r^{-5})$ and $v_r=O(r^3)$. The two branch edges
have finite passage variances. Theorem~\ref{thm:moment} gives
both modes of convergence and \eqref{eq:C} at all diverging lengths.
For the binary tree the contribution at level $r$ is
$h_r v_r\sim4c/(9r)$. Hence $\Lambda=\infty$ and, by
\eqref{eq:meanloop}, $m\E B_m/2\ge\Lambda$ for every $m\ge1$.
This proves the assertion on expectations. We next determine the
almost sure order of the truncated moments.

\emph{Subtrees visited in a single cycle.}
On the binary tree take $n=2^J\le m<2n$ and $k=4J$.
Each vertex at level $k$ has probability $h_k/2^k$ of being visited
in a cycle. By independence and a union bound, the probability that
two of the first $2n$ cycles visit a common vertex at this level is
at most
\begin{equation*}
 \binom{2n}{2}2^k(h_k/2^k)^2\le 2n^2 h_k^2/2^k .
\end{equation*}
The bounds are summable in $J$. By Borel--Cantelli, eventually each
edge at depth at least $k$ is visited by at most one sample cycle,
since a common deeper vertex would entail a common ancestor at
level $k$. For such edges the convexity bound for $j=2$ is an equality.
Consequently, almost surely for all large $J$ and all $t\ge k$,
\begin{equation*}
 2F_m U_{k,t}\le\widehat Q_m R_t^2-F_mR_t
       \le 2F_m U_{1,t}+O(1).
\end{equation*}
The contribution from the two fixed branch edges stays bounded by
the strong law.

\emph{A maximal estimate within a block.}
Let $t=t_J\ge2$ be deterministic, constant over $n\le m<2n$, and
satisfy $\sum_J t_J^5/2^J<\infty$. For any of the variables
\begin{equation*}
 Z=U_{1,t},\quad U_{k,t}\ \ (k\le t),\quad R_t^3/t,\quad t^3(L-R_t)
\end{equation*}
we have $QZ^2\le Ct^5$. For either sum over subtrees use
$t^2QR_t^4$ by \eqref{eq:tree-U}. For the last two variables use
$t^{-2}QR_t^6$ and $t^6Q[(L-R_t)^2]$ from Section~\ref{sec:tree-passage}.
Since $m\ge n$, Kolmogorov's maximal inequality yields
\begin{align*}
 \Pp\left(\max_{n\le m<2n}|F_m Z-QZ|>\varepsilon\right)
 &\le \Pp\left(\max_{j\le 2n}\left|
     \sum_{\ell=1}^j\{Z(C_\ell)-QZ\}\right|>n\varepsilon\right)\\
 &\le 2QZ^2/(n\varepsilon^2).
\end{align*}
Hence the maxima tend almost surely to zero for each of the indicated
variables. In particular, by \eqref{eq:tree-cube-bound},
\begin{equation*}
 F_m R_t^3=O(t),\qquad \widehat Q_m R_t^3=O(t^3),\qquad
 F_m(L-R_t)=O(t^{-3}).
\end{equation*}

\emph{Truncation at length $b$.}
For $x>0$ take $b=x\sqrt m$ or $b=x\sqrt{m\log m}$.
Choose $t$ as the integer part of $b^{1/3}$ evaluated at $m=n$.
Then $t^3\asymp b$ throughout the block, $t\ge k$ eventually and
$t^5/n=O((1+J)^{5/6}2^{-J/6})$ is summable. Using the two bounds
for $\widehat Q_m R_t^2-F_mR_t$ with \eqref{eq:tree-U} gives
\begin{equation*}
 \frac{8c}{9}\log(t/k)-O(1)\le\widehat Q_m R_t^2
     \le\frac{8c}{9}\log t+O(1),
\end{equation*}
since $F_mR_t\le M_m\to M$.
To pass to $H_m(b)$, put $h_b(y)=y(y\wedge b)$ for $y\ge0$.
This function is increasing and $2b$-Lipschitz, with
$0\le y^2-h_b(y)\le y^3/b$. By \eqref{eq:balance}, the mean omitted
length under $\widehat Q_m$ is $F_m(L-R_t)$, since it counts visits
to omitted vertices. Thus
\begin{equation*}
 \widehat Q_m R_t^2-\widehat Q_m R_t^3/b
 \le H_m(b)\le\widehat Q_m R_t^2+2b F_m(L-R_t).
\end{equation*}
Both errors are $O(1)$ by the maximal estimate. Since
$\log t\sim(\log m)/6$ and $\log k=o(\log m)$, the required limit
is $(8c/9)/6=A$. Intersect the events for positive rational $x$ and
use monotonicity to obtain both limits simultaneously for every $x>0$.

\emph{The conditional limit when $N/m\to\lambda$.}
Put $b=\sqrt{N\log m}$ and $K=K_N^{\,*}$. Since $\sqrt{N/m}$ stays
between two positive constants, the preceding limits give
$H_m(\varepsilon b)/\log m\to A$ for every $\varepsilon>0$. Hence
\begin{equation*}
 \varepsilon b\,\widehat Q_m[L\one_{\{L>\varepsilon b\}}]
 \le 2\{H_m(\varepsilon b)-H_m(\varepsilon b/2)\}=o(\log m).
\end{equation*}
Write $L_b=L\one_{\{L\le b\}}$. The bound at $\varepsilon=1$
and $b^2=N\log m$ give
\begin{align*}
 \frac{N}{b}\widehat Q_m(L-L_b)&=o(1),\\
 \widehat Q_m L_b^2&=H_m(b)-b\widehat Q_m(L-L_b)\sim A\log m .
\end{align*}
Thus the maximum absolute difference between the centred sums of
$L$ and $L_b$ up to index $N$, divided by $b$, tends to zero in
conditional $L^1$, since its expectation is bounded by twice the
first expression. Also $\widehat Q_mL_b\le M_m$, so
$\Var_{\widehat Q_m}(L_b)\sim A\log m$. For $0<\varepsilon<1$,
\begin{equation*}
 \frac{N}{b^2}\widehat Q_m[L^2\one_{\{\varepsilon b<L\le b\}}]
 \le \frac{b}{\log m}\widehat Q_m[L\one_{\{L>\varepsilon b\}}]
 \longrightarrow0 .
\end{equation*}
This gives Lindeberg's condition after centring, since the means
are bounded. At $k_0=\lfloor N/M\rfloor$ the centred sum divided
by $b$ therefore has conditional limit $\mathcal N(0,A/M)$.

By Section~\ref{sec:boot-prelim}, $K/N\xrightarrow{\Pp^{\,*}}1/M$
under \eqref{eq:word} alone. The random-index argument of
Section~\ref{sec:boot-sufficiency} applies to $L_b$ with the new
normalization. In a window of $\lfloor\delta N\rfloor$ indices on
either side of $k_0$ the maximal inequality bounds the probability
of a centred increment exceeding $\varepsilon b$ in absolute value by
$2\delta N\Var_{\widehat Q_m}(L_b)/(\varepsilon b)^2\le C\delta/\varepsilon^2$.
Letting $\delta\downarrow0$, restoring the omitted lengths and using
$N/K\xrightarrow{\Pp^{\,*}}M$ gives
\begin{equation*}
 \mathcal L^{\,*}\!\left(\sqrt{N/\log m}\,(F_K^{\,*}L-M_m)\right)
 \ \Longrightarrow\ \mathcal N(0,MA).
\end{equation*}

Finally put $I=N_{as}$ and $J_z=N_z$. By \eqref{eq:balance},
$\widehat Q_mI=F_mI\to c$ and $\widehat Q_mJ_z=F_mJ_z\to c$.
The fitted probability of returning from $s$ to $a$ tends to $1/2$,
so the conditional second moments of $J_z$ are uniformly bounded
for large $m$. Applying the maximal inequality up to index $N$ and
using $K/N\xrightarrow{\Pp^{\,*}}1/M$ gives
\begin{equation*}
 F_K^{\,*}I-F_m I=O_{\Pp^{\,*}}(N^{-1/2}),\qquad
 F_K^{\,*}J_z-F_m J_z=O_{\Pp^{\,*}}(N^{-1/2}).
\end{equation*}
With conditional probability tending to one the simulated sample
visits $z$, and the ratio $F_K^{\,*}J_z/F_K^{\,*}I$ differs from
$\overline N_z$ by $O_{\Pp^{\,*}}(N^{-1/2})$. Its variation therefore
vanishes on the scale $\sqrt{N/\log m}$. Differentiating the fitted
response in its length coordinate at the limiting means gives
$(10-M)/M^3>0$. The asserted limit follows by the delta method.
As it has no atom at zero, the conditional probability of any fixed
bounded interval on the $\sqrt N$ scale tends to zero.
\end{proof}

In particular, Theorem~\ref{thm:tree} applies to two trajectories of
$n$ transitions each when both fits use complete cycles, since $m=K_n$
gives $n/m\xrightarrow{\mathrm{a.s.}}M$. Any decision based solely on
the observed return lengths has the same distribution for the two chains
at every sample size. Hence no such decision can consistently distinguish
the two cases of validity and failure at this simulation length.

\subsection{How short must the simulated trajectory be?}

The calculation also explains which depths determine the boundary
of validity. Up to a small multiple of $\log m$ we can control the
weighted sum of squared errors in the fitted passage means.
At a larger multiple of $\log m$, distinct cycles
visit disjoint subtrees. For depth $t$ the expected length omitted is
\begin{equation*}
 Q(L-R_t)=\sum_{r>t}(a_r+a_{r+1})\sim\frac{2c}{3t^3}.
\end{equation*}
Multiplication by $\sqrt N$ in \eqref{eq:C} suggests the boundary
$\sqrt N\asymp\log^3 m$. We show that validity fails already at this
boundary.

\begin{corollary}\label{cor:cutoff}
On the binary tree, for almost every original trajectory and every sequence $N_m\to\infty$,
\begin{equation*}
 \eqref{eq:C}\quad\Longleftrightarrow\quad N_m=o\big(\log^6 m\big).
\end{equation*}
The same equivalence holds for validity of \eqref{eq:boot} for the particular choice
$q=\delta_z$, $f=\one_{\{a\}}$.
\end{corollary}
\begin{proof}
Put $b=\sqrt{N_m}$ and again use the blocks $n=2^J\le m<2n$.
For any chosen depth $t$ proportional to $J$ and constant on a block,
$\sum_J t^5/2^J<\infty$. The maximal estimate in the proof of
Theorem~\ref{thm:tree} therefore gives, almost surely,
\begin{equation*}
 t^3 F_m(L-R_t)=O(1),\qquad \widehat Q_m R_t^3=O(t^3).
\end{equation*}
Only two choices of $t$ will be needed. We work on a single event
of probability one throughout.

\emph{Sufficiency.}
Take $t=\lfloor J/2\rfloor$. For each retained edge $e$ use $u_{e,t}$
and $v_{e,t}$ for its parent passage mean and variance, including the
two edges of the added branch. Consider the weighted squared error
\begin{equation*}
 Z_{m,t}=\frac1m\sum_{e:C_e^{\,(m)}>0}
    \frac{(V_e^{\,(m)}-u_{e,t}C_e^{\,(m)})^2}{C_e^{\,(m)}} .
\end{equation*}
Conditional on $C_e^{\,(n)}=l>0$, the $l$ passage times across the
$n$ cycles are independent with the stated moments. Indeed, the
factorization in Section~\ref{sec:tree-subtrees} holds given the
$n$ individual entry counts for this edge alone, and the law of the
sum of the passage times depends on them only through $l$. Its conditional variance is $l v_{e,t}$.
There are $O(2^t)$ retained edges and $v_{e,t}\le Ct^3$, whence
\begin{equation*}
 \E Z_{n,t}=\frac1n\sum_e v_{e,t}\Pp(C_e^{\,(n)}>0)
 \le C\,2^t t^3/n .
\end{equation*}

To control all $m$ in the block, fix $t$ and let $\mathcal U_m$
be generated by the unordered first $m$ cycles and the ordered
subsequent cycles. Going from $m$ to $m-1$ observations deletes a
uniformly chosen cycle conditionally on $\mathcal U_m$. Thus the
conditional means of $F_{m-1}C_e,F_{m-1}V_e$ are $F_mC_e,F_mV_e$.
The summand in $Z_{m,t}$, including the factor $1/m$, equals
$(y-u_{e,t}x)^2/x$ at $(x,y)=(F_mC_e,F_mV_e)$. This function is
convex for $x>0$ with the extension zero at $(0,0)$ by homogeneity.
Jensen's inequality gives $\E[Z_{m-1,t}\mid\mathcal U_m]\ge Z_{m,t}$.
Applying Doob's inequality in the order $2n-1,\ldots,n$ yields
\begin{equation*}
 \Pp\left(\max_{n\le m<2n}Z_{m,t}>\delta\right)
 \le \delta^{-1}\E Z_{n,t}\le C\delta^{-1}J^3 2^{-J/2}.
\end{equation*}
The bound is summable in $J$, so $Z_{m,t}\to0$ almost surely.

By the triangle inequality and $u_{e,t}\le u_e$,
\begin{equation*}
 \left(\frac1m\sum_{e:C_e^{\,(m)}>0}
             \frac{(V_e^{\,(m)})^2}{C_e^{\,(m)}}\right)^{1/2}
 \le Z_{m,t}^{1/2}+\left(F_m\sum_e C_e u_e^2\right)^{1/2}.
\end{equation*}
The last sum uses all edges in the original cycles. Its expectation
is $(QL^2-M)/2$ by Section~\ref{sec:tree-subtrees}. Hence the strong
law and \eqref{eq:tree-square} give
$\limsup_m\widehat Q_m R_t^2\le QL^2$. If $b=o(J^3)$, then
\begin{equation*}
 H_m(b)\le\widehat Q_mR_t^2+2bF_m(L-R_t)\le QL^2+o(1).
\end{equation*}
The reverse lower limit follows by retaining $L\le d$ for fixed $d$
in \eqref{eq:word} and then letting $d\to\infty$.

\emph{An excess second moment at larger depths.}
Now take $k=4J$ and $t=8k$. For $k\le r\le2k$ and $r\le l<2r$,
the formula for $a_{l+1}u_{l+1,t}$ in
Section~\ref{sec:tree-passage} gives $u_{l+1,t}\ge c_3 r$ for
some $c_3>0$, by retaining levels $2r+1$ to $4r\le t$.
Using these $l$ in the sum for $a_r v_{r,t}$ gives
\begin{equation*}
 a_r v_{r,t}\ge c_3^2 r^2\sum_{l=r}^{2r-1}a_{l+1}
 \ge c_4/r,\qquad v_{r,t}\ge c_5 r^3
\end{equation*}
with positive constants independent of $J$. Since $h_r\asymp r^{-4}$,
\eqref{eq:tree-U} gives $QU_{k,t}\ge c_6\sum_{r=k}^{2k}r^{-1}$
for some $c_6>0$. The maximal estimate gives
$F_mU_{k,t}-QU_{k,t}\to0$ almost surely. By the disjointness proved
in Theorem~\ref{thm:tree}, the contribution to \eqref{eq:tree-square}
from depths $k$ through $t$ equals $2F_m U_{k,t}$ eventually.
Its lower limit is therefore bounded below by some $\eta>0$.

The contribution from shallower edges must be retained as well.
Fix finitely many of them, including the added branch, and count
their subtree visits only up to a fixed depth $d$ containing all of
them. For large $J$ this decreases the numerators in
\eqref{eq:tree-square} and leaves the denominators unchanged. The
strong law gives a limiting contribution $2\sum_e(QC_e)u_{e,d}^2$
for this finite sum. Let $d\to\infty$ and then exhaust the edges.
By monotone convergence the resulting bound is $QL^2-M$.
Moreover $F_mR_t=M_m-F_m(L-R_t)\to M$. We have shown
\begin{equation*}
 \liminf_m\widehat Q_mR_t^2\ge QL^2+\eta .
\end{equation*}

\emph{Necessity, including the boundary.}
If $b$ is not $o(J^3)$, select a subsequence with $b\ge\varepsilon J^3$
for some $\varepsilon>0$. Along it $\widehat Q_mR_t^3/b\le C_\varepsilon$
eventually, with $C_\varepsilon$ deterministic by the preceding bounds.
Fix $d<t$. A cycle reaching beyond $t$ must already
have more than $d$ retained times, so $\{R_t\le d\}=\{L\le d\}$
and the two lengths agree there. By \eqref{eq:word} and the preceding
lower bound, $z_m=\widehat Q_m[R_t^2\one_{\{R_t>d\}}]$ satisfies
$\liminf_m z_m\ge\eta$ for each fixed $d$. Since
$y^4/h_b(y)\le y^2+y^3/b$ for $y>0$, Cauchy--Schwarz gives
\begin{equation*}
 z_m^2\le\widehat Q_m[h_b(R_t)\one_{\{R_t>d\}}]\,
          (z_m+\widehat Q_m R_t^3/b).
\end{equation*}
The map $z\mapsto z^2/(z+C_\varepsilon)$ is increasing on $z\ge0$.
Using $h_b(L)\ge h_b(R_t)$ and adding the contribution on $L\le d$
gives, along the subsequence,
\begin{equation*}
 \liminf_m H_m(b)\ge
 Q[L^2\one_{\{L\le d\}}]+\frac{\eta^2}{\eta+C_\varepsilon}.
\end{equation*}
The last term is independent of $d$. Letting $d\to\infty$ excludes
\eqref{eq:C}. The estimates on the two deterministic depths were
obtained before choosing the subsequence, so the assertion holds
simultaneously for all sequences of simulation horizons.

\emph{The particular response.}
With $I=N_{as}$ and $J_z=N_z$ as above, set
\begin{equation*}
 h(u,v,w)=1/u-(3+2w/v)/u^2,\qquad
 (QL,QI,QJ_z)=(M,c,c).
\end{equation*}
The formula at the start of this section gives
$\widehat S_m=h(F_mL,F_mI,F_mJ_z)$ eventually almost surely.
These three empirical means are also the means under $\widehat Q_m$
by \eqref{eq:balance} and the fitted transition counts. The same
representation holds for the refitted response with conditional
probability tending to one by Section~\ref{sec:boot-prelim}.
The derivative at the true means gives the centred variable
\begin{equation*}
 G=\frac{10-M}{M^3}(L-M)-\frac{2}{M^2c}(J_z-I).
\end{equation*}
The delta method gives $\widehat S_m-S=F_mG+o_{\Pp}(m^{-1/2})$.
Comparing with \eqref{eq:aslin} shows that $\sqrt m F_m(G-\Phi)$
tends to zero in probability. Its ordinary central limit theorem
then forces $Q[(G-\Phi)^2]=0$. Since the length derivative
$(10-M)/M^3$ is nonzero and the other variables are fixed counts,
Section~\ref{sec:boot-necessity} applies to $h$ with this $G$.
Thus \eqref{eq:boot} for this response alone implies \eqref{eq:C}.
The converse follows from Theorem~\ref{thm:boot}.
\end{proof}

For the same response on the tree, the variance calculated under the
fitted law satisfies $V_C(\widehat P_m)\to\infty$ almost surely.
Indeed, put $W=(L,I,J_z)^{\,\mathsf T}$ and let $h$ be as in the
proof of Corollary~\ref{cor:cutoff}. The fitted law gives
$\widehat Q_m W=F_m W$. Since centred transition counts belong to the
score space, differentiation as in Corollary~\ref{cor:modelvar} gives
the fitted canonical gradient
$\nabla h(F_m W)^{\,\mathsf T}(W-F_m W)$.
The components of $\nabla h(F_m W)$ converge, with
$\partial_1h(F_m W)\to(10-M)/M^3\ne0$. Also $I\le1$ and
$\widehat Q_m J_z^2$ is bounded for large $m$ by the geometric law
used in the proof of Theorem~\ref{thm:tree}. The reverse triangle
inequality in $L^2(\widehat Q_m)$ now gives
\begin{equation*}
 \sqrt{V_C(\widehat P_m)}
 \ge |\partial_1h(F_m W)|\,\big(\widehat Q_m L^2-M_m^2\big)^{1/2}-O(1).
\end{equation*}
The assertion follows from $M_m\to M$ and
$\widehat Q_m L^2\ge H_m(\sqrt m)\to\infty$ by Theorem~\ref{thm:tree}.

For $m=K_n$ the cutoff has the same form with $\log n$ in place of
$\log m$, since $K_n/n\to1/M$ almost surely. Under the convention using
all departures, Supplementary Proposition~B.1 gives the same cutoff for
validity in probability for the family of responses to bounded rewards
and finitely supported replacement rows at deterministic diverging horizons. For sample averages we assume
also $N_n=o(n^2)$. Indeed, on any subsequence with
$\sqrt{N_n}\ge\varepsilon\log^3 n$ the strictly positive excess just
proved precludes even convergence in probability to $QL^2$.

\section{Simulation lengths for birth and death chains}\label{sec:birth}

Can a simulation of length $m$ give a valid bootstrap even if the fitted
second moment is almost surely unbounded along a subsequence? We answer
this question for a family of birth and death chains on $\mathbb N_0$ and
determine how the answer depends on the simulation length.
Take $a=0$, $p_{01}=1$ and, for $r\ge1$,
\begin{equation*}
 p_{r,r-1}=\frac{2}{3t_r},\qquad p_{r,r+1}=\frac{1}{3t_r},
 \qquad p_{rr}=1-\frac1{t_r},\qquad 1\le t_r<\infty .
\end{equation*}
The embedded walk returns to zero almost surely. We initially allow any
finite $t_r$ and impose positive recurrence through the moment condition
below. At each positive level the chain observed at changes of state moves down
with probability $2/3$. Each visit of this embedded chain to $r\ge1$ gives a
geometric sojourn of mean $t_r$ on $\{1,2,\ldots\}$. Given the embedded
path, these sojourns are independent. Put
\begin{equation*}
 x_r=2^{-r}t_r^2,\qquad
 \lambda_r=1+\log^+(1/x_r),\qquad \log^+ y=\max\{0,\log y\}.
\end{equation*}

\begin{theorem}\label{thm:birth}
We have $QL^2<\infty$ if and only if $\sum_r x_r<\infty$. Under this
condition $\widehat Q_mL^2\to QL^2$ in probability. Convergence holds
almost surely if and only if $\sum_r x_r\lambda_r<\infty$, and in $L^1$
if and only if $\sum_r r x_r<\infty$.

Still assuming $QL^2<\infty$, fix a deterministic nondecreasing sequence
$(g_k)_{k\ge1}$ with $g_k\ge1$. Suppose that
$N_m/(m g_{\lfloor\log_2 m\rfloor})\to1$ almost surely. Then
\begin{equation}\label{eq:birth-test}
 H_m(\sqrt{N_m})\xrightarrow{\mathrm{a.s.}} QL^2
 \quad\Longleftrightarrow\quad
 \sum_{r\ge1}x_r\min\{\lambda_r,g_r\}<\infty .
\end{equation}
If the series diverges, almost surely
\begin{equation*}
 \liminf_m H_m(\sqrt{N_m})=QL^2,\qquad
 \limsup_m H_m(\sqrt{N_m})=\infty .
\end{equation*}
\end{theorem}

In this family, $N_m=m$ always gives a valid bootstrap under
\eqref{eq:moment}. To see how close a longer simulation can come to the
boundary in \eqref{eq:birth-test}, take
\begin{equation*}
 t_r=1+\frac{2^{r/2}}{\sqrt r\,\{\log(r+1)\}^{p/2}},\qquad p>1 .
\end{equation*}
Here $x_r\asymp 1/\{r(\log r)^p\}$ and $\lambda_r\sim\log r$. The
fitted second moment converges almost surely precisely for $p>2$ and
never converges in $L^1$. For $1<p\le2$ and $\beta\ge0$, take
$g_k=(\log k)^\beta$ for all large $k$. The series in
\eqref{eq:birth-test} then has terms of order
$1/\{r(\log r)^{p-\min\{1,\beta\}}\}$. Thus for
$N_m\sim m(\log\log m)^\beta$ almost sure validity for the mass at
zero holds precisely for $\beta<p-1$. In particular, at $p=2$ it holds
for length $m$ and fails for length asymptotic to $m\log\log m$.
The fitted second moment still converges in probability.

The proof of Theorem~\ref{thm:birth} is given in Supplementary
Appendix~D. To see the origin of the minimum in \eqref{eq:birth-test},
consider $2^k\le m<2^{k+1}$. On levels where $\lambda_r\le g_r$ we
control the full second moment of the visit counts. On the other
levels we retain visits up to level $k$ and bound the contribution
from higher levels by the truncation at $\sqrt{N_m}$. For necessity
we identify sample sizes at which a single cycle determines all
transition counts above a high level. This accounts for the large
fluctuations of the fitted second moment.

Among the nondecreasing multipliers of Theorem~\ref{thm:birth}, we
can now determine the shortest order of simulation that detects failure
of almost sure convergence of the full moment throughout this family.

\begin{corollary}\label{cor:birth}
For $g$ and $N_m$ as in Theorem~\ref{thm:birth}, almost sure validity
of \eqref{eq:C} implies $\widehat Q_mL^2\to QL^2$ almost surely for
every chain in this family satisfying \eqref{eq:moment} if and only if
$\liminf_{r\to\infty}g_r/\log r>0$. In particular, a simulation of
length $\lceil m\log\log m\rceil$ for large $m$ suffices.
\end{corollary}
\begin{proof}
When $\lambda_r>3\log(r+1)$, $x_r\le e/(r+1)^3$ and hence
$x_r\lambda_r\le 3e\log(r+1)/(r+1)^3$ by monotonicity of $x\mapsto x\{1+\log^+(1/x)\}$ on $(0,\infty)$.
On the remaining
indices a positive lower limit gives $\min\{\lambda_r,g_r\}\ge c\lambda_r$
eventually. Conversely, for lower limit zero choose disjoint intervals
$[n_j,2n_j)$ with $\log n_j\ge2^j$ and $g_{2n_j}\le2^{-j}\log n_j$.
Take $x_r=1/(n_j\log n_j)$ on each such interval and $x_r=2^{-r}$
elsewhere, with $t_r=(2^rx_r)^{1/2}\ge1$ for large enough $n_j$.
Each interval contributes at most $g_{2n_j}/\log n_j\le2^{-j}$ to
the series in \eqref{eq:birth-test} and at least one to
$\sum_r x_r\lambda_r$. Off these intervals even $\sum_r r x_r$
is finite. The conclusion follows from Theorem~\ref{thm:birth}.
\end{proof}

\section{The queue with a change at the empty state}\label{sec:queue}

\subsection{Calculation of the limiting variances}\label{sec:queue-var}

For the queue of Section~\ref{sec:intro} let the transition probabilities of an increase,
a decrease and no change at a positive level be $0.3,0.5,0.2$, respectively. At zero the
probabilities of an increase and no change are $0.3,0.7$. Take $a=0$, $q=\delta_3$ and
$f=\one_{\{1\}}$. The numerical values specify the chain used to assess the estimators.
In estimating the response the transition probabilities are unknown and no equality
between rows is imposed.

The invariant law is geometric with ratio $3/5$, so $M=5/2$, $\mu_i=(3/5)^i$ and
$\theta=0.24$. Before the first hit of zero the drift is $-1/5$. Stopping at
$\tau_0\wedge n$ gives $\E_i(\tau_0\wedge n)\le5i$ by nonnegativity. Since the increments
are bounded we may now stop at $\tau_0$, giving $d_i=5i$. In fact, for
small $\lambda>0$, $\eta=0.3\exp(\lambda)+0.5\exp(-\lambda)+0.2<1$.
Dropping the paths absorbed at the next step gives
\begin{equation*}
 \E_i[\exp(\lambda X_{n+1})\one_{\{\tau_0>n+1\}}]
 \le \eta\,\E_i[\exp(\lambda X_n)\one_{\{\tau_0>n\}}] .
\end{equation*}
Hence $\Pp_i(\tau_0>n)\le\exp(\lambda i)\eta^n$ for $i>0$.
Conditioning on the first step from zero shows that $L$ has an exponential moment.

Starting above zero, the transition from one to zero occurs exactly once, at absorption.
Its expected count is $0.5U_{i1}$, so $U_{i1}=2$ for every $i\ge1$. Thus $g(i)=2-1.2i$
for $i\ge1$, $M_q=16$ and $S=-0.736$ by \eqref{eq:responsecycle}.

Starting at three, the excess of downward over upward crossings of the edge
$(\ell-1,\ell)$ before absorption is $\one_{\{\ell\le3\}}$. Taking expectations gives
$0.5U_{3\ell}-0.3U_{3,\ell-1}=\one_{\{\ell\le3\}}$. Since $U_{30}=0$ and
$0.3\mu_{\ell-1}=0.5\mu_\ell$, division by $0.5\mu_\ell$ and summation give
\begin{equation*}
 r_i=\frac{U_{3i}}{\mu_i}
     =\sum_{\ell=1}^{i\wedge3}\frac{2}{\mu_\ell}
     =5\{(5/3)^{i\wedge3}-1\}.
\end{equation*}
The first-visit decomposition gives $\mu_3=\alpha_3 U_{33}$, whence $\alpha_3=1/r_3$ and
$\rho_3=1-\alpha_3/\mu_3$. The conditional mean of $W_s$ over departures from level $i$
is $r_i$. Since $W_s$ is either zero or $1/\alpha_3$, its conditional variance is
$r_i(1/\alpha_3-r_i)$. Thus only levels one and two contribute to \eqref{eq:gain}.

Put $v_i=\Var_{p_i}(g)$ and $w_i=\Var_{p_i}(c_i g-Sd)$. Direct substitution gives
$v_1=0.1744$ and $v_i=1.0944$ for $i\ge2$. Of the expected $15$ steps from three until
absorption, two start at one. Hence (C.2) of Supplementary Appendix~C gives
$\sigma_3^2=2v_1+13v_2=14.576$. By \eqref{eq:gradient}, $w_i=\sum_jp_{ij}\psi^2(i,j)$.
For $i\ge3$, $c_i=c_3$ and both $g$ and $d$ are affine on the possible destinations, so
$w_i=w_3$. Theorem~\ref{thm:main}, \eqref{eq:gain} and \eqref{eq:visitgain} now give
\begin{align*}
 M^2 V_C&=w_0+\mu_1 w_1+\mu_2 w_2+\frac{\mu_3}{1-3/5}w_3,\\
 M^2(V_{\mathrm F}-V_C)&=\sum_{i=1}^2\mu_i v_i r_i(1/\alpha_3-r_i),\\
 M^2(V_{\mathrm O}-V_{\mathrm F})&=\rho_3\sigma_3^2/\alpha_3 .
\end{align*}
The limiting variances per cycle are therefore
\begin{equation*}
 V_C\approx 8.605,\qquad V_{\mathrm F}\approx 14.620,\qquad
 V_{\mathrm O}\approx 46.148 .
\end{equation*}
The plug-in reduces asymptotic variance by $41.14\%$ relative to first visits and by
$81.35\%$ relative to all visits.

For intermediate numbers of visits we can calculate the entire variance
curve. For $q=\delta_i$, $i\ne a$, put $B_k(r)=\sum_{\ell=1}^k r^{\ell-1}$. Then
\begin{equation}\label{eq:queue-curve}
 V^{\,(k)}=V_{\mathrm F}+\frac{\sigma_i^2}{M^2\alpha_i}
 \left\{\frac{\sum_{\ell=1}^k(2\ell-1)\rho_i^{\ell-1}}{B_k^2(\rho_i)}-1\right\}.
\end{equation}
Indeed the accumulated weight at a departure from $x$ is
$(J_i\wedge k)/(\alpha_i B_k(\rho_i))$ in the notation of Supplementary Appendix~C.
Since $(J_i\wedge k)^2=\sum_{\ell=1}^k(2\ell-1)\one_{\{J_i\ge\ell\}}$, (C.3)
gives
\begin{equation*}
 \langle(J_i\wedge k)^2\rangle_x
   =\alpha_i U_{ix}\sum_{\ell=1}^k (2\ell-1)\rho_i^{\ell-1}.
\end{equation*}
Subtract the case $k=1$ in (C.1) and use (C.2). The
term in braces tends to $\rho_i$, in agreement with \eqref{eq:visitgain}.

\subsection{Simulation and interval coverage}

\begin{figure}[!tp]
 \centering
 \includegraphics[width=\linewidth]{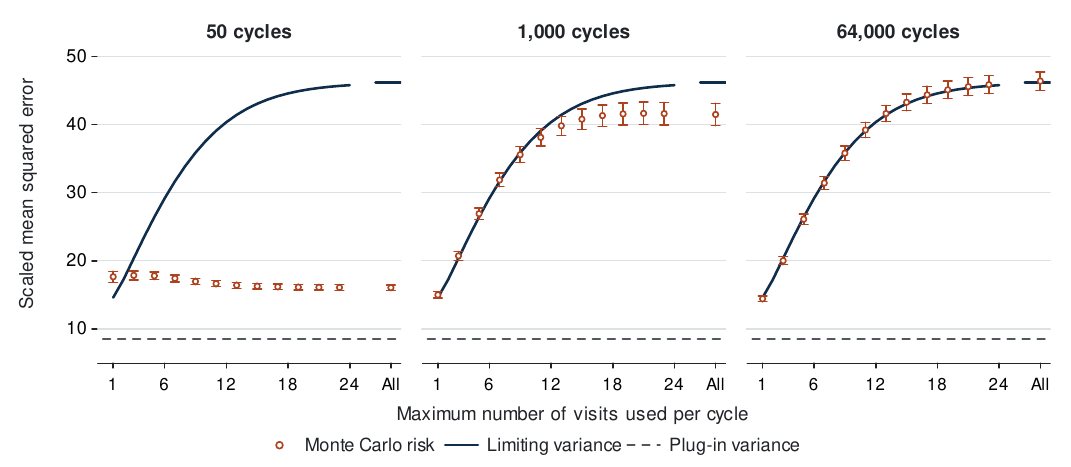}
 \caption{Effect of the number of visits to level three used per cycle. Circles give the
  mean squared error multiplied by the number of cycles. Vertical bars extend two Monte
  Carlo standard errors on either side. The solid line joins the limiting variances in
  \eqref{eq:queue-curve}, with the separate segment for all visits. The dashed line gives
  the plug-in variance $V_C$.}\label{fig:visits}
\end{figure}

We simulated $10\,000$ independent trajectories starting at zero in
R~4.5.3 \cite{RCore2026}, using the Mersenne Twister with seed
$20261225+j-1$ for trajectory $j$. For each trajectory we calculated
all three estimates first at a prescribed number of returns and then
at a prescribed number of transitions, retaining only complete cycles.
The two sample sizes in each pair of rows of Table~\ref{tab:queue}
are related by the mean cycle length $M=5/2$. Figure~\ref{fig:visits}
shows how the risk varies with the number of visits used per cycle.

For each pair of methods we subtract their squared errors on each trajectory and multiply
the difference by the observation budget. The standard error of the reported difference
is the sample standard deviation of these paired values divided by $\sqrt{10\,000}$.

The first-visit and overlapping variances are estimated by the empirical second moments
of the corresponding influence functions in Supplementary Appendix~C, with empirical
moments substituted throughout. These estimates are consistent by the strong law applied
to the entries and products of the cycle statistics. For the plug-in we use the
regression of Section~\ref{sec:variance}. Upcrossing and downcrossing counts agree across
each boundary in every complete cycle, so only one column per pair is needed in the
regression. For the numerical calculation we scale the nonzero columns to unit norm and
treat eigenvalues of the Gram matrix no larger than $10^{-12}$ times its largest
eigenvalue as zero. With $m$ complete cycles and estimated cycle variance $\widehat V$,
the standard error is $(\widehat V/m)^{1/2}$. We use two-sided normal
intervals. If no complete cycle visits three, we assign zero to all
three estimates for the calculation of risk and report no interval.

\begin{table}[!tp]
\centering
\caption{Risk and interval coverage for the response at the empty queue.}\label{tab:queue}
\small\setlength{\tabcolsep}{3.3pt}
\begin{tabular}{rrrrrrrrrr}
\toprule
& &\multicolumn{3}{c}{Risk}&\multicolumn{2}{c}{Difference}&\multicolumn{3}{c}{Coverage (\%)}\\
\cmidrule(lr){3-5}\cmidrule(lr){6-7}\cmidrule(lr){8-10}
Cycles & Misses & P & F & O & F $-$ P & O $-$ F & P & F & O \\
\midrule
50 & 641 & 11.82 & 17.67 & 16.07 & $5.85$ (0.39) & $-1.59$ (0.35) & 72.39 & 65.40 & 43.42 \\
250 & 0 & 10.50 & 17.70 & 34.49 & $7.20$ (0.28) & $16.79$ (0.78) & 88.42 & 86.91 & 68.81 \\
1000 & 0 & 8.79 & 15.01 & 41.47 & $6.22$ (0.19) & $26.45$ (0.80) & 92.98 & 92.75 & 81.60 \\
4000 & 0 & 8.50 & 14.61 & 43.03 & $6.10$ (0.18) & $28.42$ (0.68) & 94.58 & 94.49 & 89.12 \\
16000 & 0 & 8.54 & 14.43 & 45.83 & $5.89$ (0.17) & $31.40$ (0.66) & 94.85 & 95.38 & 92.85 \\
64000 & 0 & 8.54 & 14.44 & 46.37 & $5.90$ (0.17) & $31.93$ (0.63) & 95.18 & 95.21 & 94.19 \\
\midrule
Steps & Misses & P & F & O & F $-$ P & O $-$ F & P & F & O \\
\midrule
125 & 310 & 30.53 & 43.05 & 39.91 & $12.52$ (0.82) & $-3.14$ (0.74) & 68.86 & 62.47 & 39.41 \\
625 & 0 & 25.28 & 42.49 & 85.55 & $17.21$ (0.65) & $43.06$ (2.05) & 88.17 & 86.71 & 68.59 \\
2500 & 0 & 21.67 & 37.34 & 104.12 & $15.67$ (0.49) & $66.78$ (2.03) & 92.92 & 92.74 & 81.47 \\
10000 & 0 & 21.20 & 36.44 & 107.79 & $15.24$ (0.44) & $71.35$ (1.72) & 94.42 & 94.63 & 89.04 \\
40000 & 0 & 21.38 & 36.13 & 114.92 & $14.75$ (0.41) & $78.79$ (1.65) & 94.78 & 95.12 & 92.82 \\
160000 & 0 & 21.37 & 36.22 & 116.05 & $14.84$ (0.42) & $79.84$ (1.57) & 95.26 & 95.18 & 94.07 \\
\bottomrule
\end{tabular}%
\par\smallskip
\begin{minipage}{0.97\linewidth}\footnotesize
P, F and O denote the plug-in, first-visit and overlapping estimators. Risk is mean
squared error multiplied by the number of cycles or transitions in the first column. Risk
differences are computed before rounding. Paired Monte Carlo standard errors are in
parentheses. Coverage is the percentage of nominal $95\%$ intervals containing the
response among trajectories for which an interval was computed. Misses count
trajectories with no complete cycle visiting three.
\end{minipage}
\end{table}

With $50$ cycles the probability of missing level three is
$(1-\alpha_3)^{50}\approx0.0588$. In $641$ of the $10\,000$ trajectories
no complete cycle visited three, so no interval was computed. The mean and standard deviation of this binomial count are
approximately $587.82$ and $23.52$, respectively. Among the remaining trajectories
the interval based on all visits covers the response in only $43.42\%$
of cases. At this sample size using all visits gives a smaller empirical
risk than using first visits, by $1.59$ with paired standard error $0.35$.

At every reported sample size of at least $250$ cycles, the empirical
risks of the three estimators have the same ordering as their limiting
variances in Proposition~\ref{prop:visits}. At $1000$ cycles the
empirical risk follows the variance curve closely for the first few visits
and falls below it for large $k$. At $64\,000$ cycles the excess risk of
all visits over first visits is $31.93$ with paired standard error $0.63$,
compared with $V_{\mathrm O}-V_{\mathrm F}\approx31.53$. The plug-in
risks for $64\,000$ cycles and $160\,000$ transitions are $8.54$ and
$21.37$, respectively. The corresponding limits are $V_C\approx8.605$
and $M V_C\approx21.51$. The coverage of the interval based on all visits
is still $94.19\%$ at $64\,000$ cycles.

The experiment concerns the three estimators and their intervals. It does
not examine the bootstrap criterion. Since $L$ has an exponential moment in
this example, \eqref{eq:C} holds for every diverging simulation length by
Theorem~\ref{thm:moment}.

\section{Discussion}\label{sec:discussion}

The empirical transition matrix plays two roles in the estimation of
a stationary response. We use it to estimate the response and to
simulate trajectories for assessing the accuracy of the estimate.
A finite second moment of the return time suffices for efficiency in
the local models of Theorem~\ref{thm:main}. For the bootstrap, the
behaviour of the return time under the fitted law also matters.

The comparison in Section~\ref{sec:projection} explains the difference.
For the first-visit estimator, a deleted loop must account for every
visit to the proposed destination. For the variance of the return time,
every loop whose deletion leaves a feasible sample contributes.
In \eqref{eq:loop} its weight is the length of the loop times the number of
samples compatible with the remaining counts. In Section~\ref{sec:tree},
recording the level instead of the vertex preserves every observed
return time and the estimate of the response, yet changes the range of
valid simulation lengths. Thus the original return-time distribution
alone cannot characterize the validity of the Markov bootstrap.

For the stationary probabilities in the question of
\citet[Section~6(a)]{AthreyaFuh1992}, Theorem~\ref{thm:boot} reduces
validity for every finite collection of states to validity for the mass
of the return state. The question about hitting times remains separate.

The queue in Section~\ref{sec:queue-var} illustrates how cycles which never
reach the proposed destination can improve the estimate of the response.
For this chain, both the variance estimate based on observed cycles and
the variance calculated under the fitted law are consistent, by
Proposition~\ref{prop:variance}, Theorem~\ref{thm:moment} and
Corollary~\ref{cor:modelvar}. On the binary tree the first estimate
remains consistent whereas the second diverges almost surely for the
response in Section~\ref{sec:tree}.

To approximate the limiting distribution of the response one can
resample the projected observations as in Corollary~\ref{cor:resample}.
If a new trajectory is required, Corollary~\ref{cor:adaptive} gives
a choice of simulation length. Both procedures use complete cycles.
For a fit based on all departures, Supplementary Appendix~B shows why
even a bounded return time need not preserve almost sure conditional
validity.

How short can the simulation be if validity for the mass of the return
state is to imply convergence of the fitted second moment for every
chain satisfying \eqref{eq:moment}? Theorem~\ref{thm:all} gives a
sufficient length. For the birth and death chains of Section~\ref{sec:birth},
Corollary~\ref{cor:birth} gives the sharp order among the nondecreasing
multipliers considered there.

\section*{Funding}
This research did not receive any specific grant from funding agencies in the public,
commercial, or not-for-profit sectors.

\section*{Declaration of competing interest}
The authors declare that they have no known competing financial interests or personal
relationships that could have appeared to influence the work reported in this paper.

\section*{Data availability}
The numerical experiment uses only simulated trajectories.
Section~\ref{sec:queue} specifies the transition probabilities, the
random number generator and the seed.

\section*{Declaration of generative AI and AI-assisted technologies in the manuscript
preparation process}
In revising this paper, the authors used ChatGPT (OpenAI, December 2026,
\mbox{\url{https://chatgpt.com}}) to assist with proofreading, the exposition and the
literature review.

The authors also used feedback from ChatGPT to check and refine some of the mathematical
arguments. They take full responsibility for the final content of the paper and its
supplementary~material.

\begingroup
\small
\setlength{\bibsep}{1pt plus 0.5pt}

\endgroup

\clearpage
\renewcommand{\thepage}{S\arabic{page}}
\setcounter{page}{1}
\pdfbookmark[0]{Supplementary material}{supplement}

\begin{center}
{\large Supplementary material for\par}\smallskip
{\LARGE\bfseries Transition counts, stationary responses and the\\[3pt]
bootstrap for countable Markov chains\par}
\bigskip
{\large Salim Bouzebda\textsuperscript{1,*}\qquad Samis Trevezas\textsuperscript{2,3}\par}
\medskip
\begin{minipage}{0.96\linewidth}
\centering\small
\textsuperscript{1}Universit\'e de Technologie de Compi\`egne, Alliance Sorbonne Universit\'e,
Laboratoire de Math\'ematiques Appliqu\'ees de Compi\`egne, 57 avenue de Landshut,
CS 60319, 60203 Compi\`egne Cedex, France\par\smallskip
\textsuperscript{2}Department of Mathematics, National and Kapodistrian University of Athens,
Panepistimiopolis, 15784 Athens, Greece\par\smallskip
\textsuperscript{3}Universit\'e Paris-Saclay, CentraleSup\'elec, MICS,
3 rue Joliot-Curie, 91190 Gif-sur-Yvette, France\par\medskip
\textsuperscript{*}Corresponding author.
\href{mailto:salim.bouzebda@utc.fr}{\texttt{salim.bouzebda@utc.fr}}\qquad
\href{mailto:strevezas@math.uoa.gr}{\texttt{strevezas@math.uoa.gr}}
\end{minipage}
\end{center}

\medskip
\noindent\textbf{Contents.}
We use the notation of the article. Appendix~\ref{app:local} completes
the proof of Theorem~2.1 and examines the conditions for regularity
and convergence of the quadratic risk. Appendix~\ref{app:endpoints}
treats the version of Theorem~5.1 in which the fit includes the last
incomplete cycle. Appendix~\ref{app:visits} proves Proposition~2.2 and
provides the identities used in the queue example of Section~9.
Appendix~\ref{app:birth} proves Theorem~8.1 on simulation lengths
for birth and death chains.
Unprefixed numbers and condition~(C) refer to the article. Results
and equations in this supplement carry the letter of the appendix.

\renewcommand{\theequation}{\thesection.\arabic{equation}}
\counterwithin{equation}{section}
\appendix
\renewcommand{\thesection}{\Alph{section}}
\makeatletter
\renewcommand{\@seccntformat}[1]{%
  \ifstrequal{#1}{section}{\appendixname~}{}%
  \csname the#1\endcsname.\hspace{0.5em}}
\makeatother

\section{Local experiments and quadratic risk}\label{app:local}

\subsection{Differentiation of the cycle law}

The perturbation in (2) defines the parameter. For inference, we
vary the original transition matrix and keep the replacement row $q$ fixed. Let $P_u$ be
an irreducible positive recurrent submodel through $P$ on the same state space, indexed
by $u$ in a neighbourhood of zero in $\R^p$. Denote its cycle law by $Q_u$. Assume
differentiability in quadratic mean at zero with score $s\in[L^2_0(Q)]^p$, that is,
\begin{equation*}
 a_u=\sqrt{Q_u}-\sqrt Q,\qquad
 e_u=a_u-\tfrac12u^{\,\mathsf T}s\sqrt Q,\qquad
 \|e_u\|_{\ell^2}=o(\|u\|).
\end{equation*}
The score term is set equal to zero off the support of $Q$. At each word of positive
probability, squaring the expansion gives derivative $s(c)Q(c)$. For two tuples in
(16), the product probabilities agree under every $Q_u$. Differentiating
and dividing by the common positive probability at zero gives
\begin{equation*}
 \sum_{j=1}^k s(c_j)=\sum_{j=1}^k s(c'_j)
\end{equation*}
for the two tuples $(c_j)$ and $(c'_j)$. Thus each score coordinate is orthogonal to the
contrasts. By Lemma~3.3 it belongs to $\calH$.

We use the weighted differentiability condition
\begingroup
\renewcommand{\theHequation}{criterion.WSD}
\begin{equation}\tag{WSD}\label{eq:WSD}
 \sum_{c\in\calC}(1+L(c))
 |Q_u(c)-Q(c)-u^{\,\mathsf T}s(c)Q(c)|=o(\|u\|).
\end{equation}
\endgroup
We first verify that this adds precisely the derivative of the mean length specified in
Theorem~2.1. Write
\begin{equation*}
 Q_u-Q-u^{\,\mathsf T}sQ=2\sqrt Q\,e_u+a_u^2 .
\end{equation*}
The weighted absolute sum of the first term is at most
$2\{Q[(1+L)^2]\}^{1/2}\|e_u\|_{\ell^2}=o(\|u\|)$ by (1). Since
$L\le1+L\le2L$ and the second term is nonnegative, the triangle inequality in both
directions reduces \eqref{eq:WSD} to $\sum_c L(c)a_u^2(c)=o(\|u\|)$. Summing the identity
with weight $L$ gives
\begin{equation*}
 Q_uL-M-u^{\,\mathsf T}Q(Ls)
   =\sum_c L(c)a_u^2(c)+o(\|u\|),
\end{equation*}
which proves the equivalence.

A useful sufficient condition is local boundedness of $Q_uL^2$. Indeed
$\|La_u\|_{\ell^2}^2\le2(Q_uL^2+QL^2)$, and $La_u$ tends coordinatewise to zero.
Approximation by finitely supported sequences therefore gives weak convergence to zero in
$\ell^2$. In
\begin{equation*}
 \sum_c L(c)a_u^2(c)
 =\langle La_u,e_u\rangle_{\ell^2}
    +\tfrac12u^{\,\mathsf T}\langle La_u,s\sqrt Q\rangle_{\ell^2}
\end{equation*}
the first term is $o(\|u\|)$ by Cauchy--Schwarz and the second by weak convergence in
each of the $p$ coordinates.

For each $Z$ among $L,Y,A_j,D_j,Y_j$ we have $|Z|\le C L$.
Thus \eqref{eq:WSD} gives derivative $Q(sZ)$ for $Q_uZ$. In particular,
if $\theta_u=Q_uY/Q_uL$ has derivative $\dot\theta$, then
$Q_u(Y_j-\theta_uD_j)$ has derivative $Q(sH_j)-(QD_j)\dot\theta$.
All the denominators in (4) are positive at zero.
The differentiation leading to (6) and the projection in
Section~3 now give
\begin{equation*}
 S(P_u)-S=u^{\,\mathsf T}Q(s\phi)+o(\|u\|)
         =u^{\,\mathsf T}Q(s\Phi)+o(\|u\|).
\end{equation*}

Quadratic mean differentiability alone does not suffice. On the nonnegative integers let
the chain descend deterministically from $i>0$ to $i-1$, with the jump from $a=0$
distributed as $L-1$. Take $Q$ geometric on the positive lengths with mean three and set
$Q_t=(1-t^4)Q+t^4R_t$, where $R_t$ is geometric of mean $|t|^{-3}$ for $0<|t|<1$. These
are cycle laws on the same words. Since
$\sum_c(\sqrt{Q_t(c)}-\sqrt{Q(c)})^2\le\sum_c|Q_t(c)-Q(c)|\le2t^4$, the score is zero.
But $Q_tL=3+|t|+O(t^4)$. For $q=\delta_a$ and $f=\one_{\{a\}}$, the response is
$1/M-1/M^2$ and its change is $-|t|/27+o(|t|)$.

\subsection{Submodels generating the tangent space}\label{app:rows}

We show that the weighted condition leaves a dense set of scores. We shall also use the
following estimate in Appendix~\ref{app:visits}. For any finite $F$ containing $a$ let
$K_F=\sum_{i\in F}N_i$. Then, for some $\epsilon>0$ depending on $F$,
\begin{equation}\label{eq:finitevisits}
 Q[L^2\exp(\epsilon K_F)]<\infty .
\end{equation}
To see this, observe the chain at successive visits to $F$, starting at $a$ and stopping
at the first return to $a$. The number of steps of the embedded chain is $K_F$. From
every state in $F$ there is a positive probability of reaching $a$ in a bounded positive
number of steps. Finiteness of $F$ and iteration over blocks give $Q(K_F>k)\le C\eta^k$
for some $\eta<1$.

The time between embedded visits, starting at $a$, is bounded by $L$. Starting at
$i\in F\setminus\{a\}$ it is bounded by $\tau_a$, with
\begin{equation*}
 \alpha_i\E_i\tau_a^2=Q D_i^2\le QL^2
\end{equation*}
by the strong Markov property. Conditioning further on the next embedded state preserves
the finite second moment for every possible pair, with a uniform bound because there are
only finitely many pairs. Given the embedded path of $k$ steps, each duration has the
conditional law for its pair of endpoints by the Markov property. Cauchy--Schwarz bounds
the conditional second moment of their sum by $Ck^2$. Summing against the geometric bound
proves \eqref{eq:finitevisits}.

Now take a bounded row-centred array $b$ with all its nonzero rows in $F$ and put
$p_{ij}(u)=p_{ij}(1+u b_{ij})$ for scalar $u$ with $|u|\|b\|_\infty<1/2$. This gives the
same support. Excursions outside $F$ follow the original rows, and the embedded chain is
still finite and irreducible, so return is certain. On positive words,
\begin{equation*}
 \frac{Q_u(c)}{Q(c)}
 =\prod_{ij}(1+u b_{ij})^{N_{ij}(c)}
 \le \exp(|u|\|b\|_\infty K_F(c)).
\end{equation*}
In particular the perturbed return time has locally bounded second moment. The log of the
square root of the product has first and second derivatives bounded by $C K_F$. Taylor's
formula thus gives
\begin{equation*}
 \left|\sqrt{Q_u(c)/Q(c)}-1-\tfrac12 u B_b(c)\right|
 \le C u^2 K_F^2(c)\exp(C|u|K_F(c)).
\end{equation*}
For small enough $|u|$, \eqref{eq:finitevisits} bounds the $L^2(Q)$ norm of the right
side by $C u^2$. These submodels are differentiable in quadratic mean with score $B_b$
and satisfy \eqref{eq:WSD}. By the density established in Section~3.3, their scores span a dense subspace of $\calH$. Together
with the preceding inclusion, this identifies the tangent space and the canonical
gradient.

\subsection{Attainment of the information bound}

\begin{proof}[Completion of the proof of Theorem~2.1]
\emph{Observation of complete cycles.}
Put $\mathcal Z_m=m^{-1/2}\sum_{\ell=1}^m s(C_\ell)$, $I=Q(ss^{\,\mathsf T})$
and $u_m=h_m/\sqrt m$, where $h_m\to h$. By differentiability in quadratic
mean, the likelihood on the support of $Q^{\otimes m}$ satisfies
\begin{equation*}
 \sum_{\ell=1}^m\log\frac{Q_{u_m}(C_\ell)}{Q(C_\ell)}
   =h_m^{\,\mathsf T}\mathcal Z_m-\tfrac12 h_m^{\,\mathsf T}Ih_m+\op(1),
 \qquad \mathcal Z_m\ \Longrightarrow\ \mathcal N(0,I)
\end{equation*}
under $Q^{\otimes m}$ \cite[Chapters~7, 8 and 25]{vdV1998}.
The alternative gives probability at most
$m\sum_{c:Q(c)=0}e_{u_m}^2(c)=o(1)$ to tuples outside this support.
Conversely, on $B_u=\{c:Q(c)>0,\ Q_u(c)=0\}$ we have
$\sqrt Q=-e_u-\tfrac12u^{\,\mathsf T}s\sqrt Q$. Thus
\begin{equation*}
 Q(B_u)\le 2\|e_u\|_{\ell^2}^2+
 \tfrac12\|u\|^2 Q[\|s\|^2\one_{B_u}]=o(\|u\|^2),
\end{equation*}
since $\one_{B_u}\to0$ pointwise on the support of $Q$. Under the central
law the chance of a zero likelihood is at most $mQ(B_{u_m})=o(1)$.
The limiting likelihood ratio has mean one, so contiguity holds even
when $I$ is singular. By (8) the
normalized estimation error and central sequence are, up to $\op(1)$, the normalized sum
of independent copies of $(\Phi,s)$. Their joint Gaussian limit has cross-covariance
$Q(s\Phi)$. By Le Cam's third lemma the limiting mean shift of
$\sqrt m(\widehat S_m-S)$ under $Q_{h_m/\sqrt m}^{\otimes m}$ equals
$h^{\,\mathsf T}Q(s\Phi)$. Subtracting the local parameter cancels this shift. For
$\calH\ne\{0\}$ the scalar submodels of Section~\ref{app:rows} give the variance bound
\begin{equation*}
 \sup_{b:\,QB_b^2>0}
 \frac{\big[Q(B_b\Phi)\big]^2}{Q(B_b^2)}=Q\Phi^2 .
\end{equation*}
Indeed, Cauchy--Schwarz gives the upper bound on the quotient and the scores $B_b$ are
dense in $\calH$. Let $\varphi$ be the characteristic function of the limit
of any regular estimator. For every such scalar submodel the convolution theorem makes
$\varphi(t)\exp(v_b t^2/2)$ a characteristic function, where $v_b$ is the displayed
quotient. Along $v_b\to Q\Phi^2$, the limit is continuous at zero and is again a
characteristic function. This proves the claimed Gaussian component, attained by
(8). If $\calH=\{0\}$ or $\Phi=0$, the bound is zero.

\emph{Observation up to a fixed time.}
Consider an experiment consisting of the initial segment up to the first visit to $a$ and
$r_n=\lceil n/M+n^{3/4}\rceil$ subsequent independent cycles. This choice uses the
central value of $M$ under all local alternatives. The initial segment has asymptotically
the same law under $P$ and $P_{h_n/\sqrt n}$ for $h_n\to h$. Indeed, quadratic mean
differentiability gives convergence in total variation of the cycle laws. For each
$i\ne a$, fix a positive prefix ending at $i$ before returning to $a$. Ratios of the
probabilities of its one-step extensions to its probability give convergence of the row
at $i$. Use the first step for $i=a$. The probabilities of all finite initial segments
therefore converge, since the starting distribution is fixed. Their limiting
probabilities sum to one by recurrence, which gives total variation convergence on this
countable space. We may thus replace the initial segment by an independent draw from its
central law at a cost tending to zero in total variation. The same
argument applies if the initial segment is included when observing a
fixed number of complete cycles.

At the central law, the probability that the $r_n$ cycles alone cover fewer than $n$
steps is at most
\begin{equation*}
 \frac{r_n\Var_Q(L)}{(r_n M-n)^2}=O(n^{-1/2})
\end{equation*}
by Chebyshev's inequality. Contiguity gives the same vanishing probability under the
local alternatives. Thus any estimator from $n$ transitions can be applied in the
augmented experiment by cutting at $n$ and assigning an arbitrary value on the
exceptional event. All local limit laws are preserved.

Since $r_n/n\to1/M$, the central sequence and information at scale $n^{-1/2}$ in the
augmented experiment are
\begin{equation*}
 n^{-1/2}\sum_{\ell=1}^{r_n}s(C_\ell),\qquad Q(ss^{\,\mathsf T})/M .
\end{equation*}
The preceding convolution argument therefore gives the lower bound $M Q\Phi^2$ for the
original experiment. For attainment, $K_n/n\to1/M$ almost surely at the central law. By
(20) and the index replacement in Section~4,
\begin{equation*}
 \sqrt n(\widehat S_{K_n}-S)=
 \frac M{\sqrt n}\sum_{\ell=1}^{r_n}\Phi(C_\ell)+\op(1).
\end{equation*}
Indeed, replacing $\lfloor n/M\rfloor$ by $r_n$ in this sum changes
the normalized term by a centred variable of variance
$M^2|r_n-\lfloor n/M\rfloor|Q\Phi^2/n=o(1)$.
The joint central limit theorem gives cross-covariance $Q(s\Phi)$ in the limit, because
$M r_n/n\to1$. Le Cam's third lemma again yields the shift $h^{\,\mathsf T}Q(s\Phi)$.
This is precisely the shift in the local parameter proved above. After centring at that
parameter the limiting law is $\mathcal N(0,M Q\Phi^2)$ for every local alternative under
consideration.
\end{proof}

\subsection{Risk at a deterministic time}

Let $D$ be the initial delay until the first visit to $a$. After this visit the cycles
are independent of $D$. The tail of $D$ determines whether the normal limit also gives
the limit of the quadratic risk when $S\ne0$.

\begin{proposition}\label{prop:risk}
If $n\Pp(D>n)\to0$, then $n\E[(\widehat S_{K_n}-S)^2]\to M V_C$. When $S\ne0$, this delay
condition is also necessary for the stated risk limit with the zero convention.
\end{proposition}
\begin{proof}
\emph{The typical range of cycle counts.}
Fix $0<c<1/(2M)$. On $K_n\ge cn$, the linear term $\sqrt n F_{K_n}\Phi$ is bounded in
absolute value by $(c\sqrt n)^{-1}\max_{j\le n}|\sum_{\ell\le j}\Phi(C_\ell)|$. Its
square is uniformly integrable by the bounded approximation argument preceding
(20). The remainder tends to zero in $L^2$ on this event by
(20). As $K_n/n\to1/M$ almost surely, Theorem~2.1 yields
\begin{equation*}
 n\E[(\widehat S_{K_n}-S)^2\one_{\{K_n\ge cn\}}]\longrightarrow M V_C .
\end{equation*}
The disjoint event $D>n$ contributes $nS^2\Pp(D>n)$, proving necessity for $S\ne0$.

\emph{Small cycle counts.}
Assume the delay condition and put $j_n=\lceil cn\rceil$. On $K_n<cn$ either $D>n/2$ or
$j_nM_{j_n}>n/2$. On the second event $j_n(M_{j_n}-M)^2\ge c' n$ for some $c'>0$ and all
large $n$, since $cM<1/2$. The probability is $o(n^{-1})$ by uniform integrability of the
left side. Thus $n\Pp(K_n<cn)\to0$ under the delay condition. To handle a possibly large
estimate at a small index, set
\begin{equation*}
 Z_k=\one_{\{\exists j\in\calK:F_k A_j<\alpha_j/2\}}
                +\sum_{j\in\calK}D^{\,\mathrm{cut}}_{j,k}.
\end{equation*}
The first-visit estimate is bounded by a constant on the good hit event and by $Ck$
everywhere. Conditional Jensen and (18) give
$\widehat S_k^{\,2}\le C+Ck^2\E[Z_k\mid\mathcal T_k]$. The event $\{K_n=k\}$ is
determined by $D,\mathcal T_k,C_{k+1}$. Given $\mathcal T_k$, the pair $(D,C_{k+1})$ is
independent of the first $k$ cycles. It follows that
\begin{equation*}
 \E[\one_{\{K_n=k\}}\E[Z_k\mid\mathcal T_k]]
 =\E[Z_k\one_{\{K_n=k\}}].
\end{equation*}
The constant term in the error bound, including $k=0$, contributes $o(1)$ on $K_n<cn$.
Writing $U_{k+1}=(k+1)M_{k+1}$ for the length of the first $k+1$ cycles, the remaining
risk is bounded, up to $o(1)$ and a constant factor, by
\begin{equation*}
 \sum_{k\ge1} k^2 n\E[Z_k\one_{\{D+U_{k+1}>n\}}].
\end{equation*}
By independence of $D$,
\begin{equation*}
 n\E[Z_k\one_{\{D+U_{k+1}>n\}}]
 \le n\Pp(D>n/2)\E Z_k
     +2\E[U_{k+1}Z_k\one_{\{U_{k+1}>n/2\}}].
\end{equation*}
This tends to zero for fixed $k$ once $\E[U_{k+1}Z_k]<\infty$. Since
$\sup_n n\Pp(D>n/2)<\infty$, dominated convergence for the series reduces the proof to
\begin{equation*}
 \sum_{k\ge1} k^2\E[(1+U_{k+1})Z_k]<\infty .
\end{equation*}

\emph{Summability.} Write $B_k$ for the event in the indicator in $Z_k$.
Since $\E(1+U_{k+1})^2=O(k^2)$ and $\Pp(B_k)\le C\exp(-c_1k)$ for some
$c_1>0$, Cauchy--Schwarz bounds its contribution before multiplication by
$k^2$ by $Ck\exp(-c_1k/2)$. For a fixed $j$, let $p=1-\alpha_j$.
Independence of the next cycle, (19) and Lemma~4.1 give
\begin{equation*}
 \E[(1+U_{k+1})D^{\,\mathrm{cut}}_{j,k}]
 \le (1+M)p^k d_j+k p^{k-1}Q[L(1-A_j)]d_j+p^k c_j^{\,\mathrm{cut}} .
\end{equation*}
Here we take $p^0=1$, including for $p=0$. Each bound is summable after
multiplication by $k^2$, which proves the assertion.
\end{proof}

\subsection{The role of the derivative of the mean length}\label{app:necessity}

A single response suffices to establish necessity of the derivative
condition in Theorem~2.1 for regularity of the plug-in estimator. Fix $j\ne a$, take $q=\delta_a$ and
$f=\one_{\{j\}}$. Write $S_j$ for this response and $\Phi_j$ for its
gradient in (7). By (2) and (3),
\begin{equation*}
 S_j(P_u)=-\frac{Q_uN_j}{(Q_uL)^2},\qquad
 \widehat S_{j,m}=-\frac{F_mN_j}{M_m^2}.
\end{equation*}

\begin{proposition}\label{prop:regular}
Assume (1) at $P$ and differentiability in quadratic mean of the cycle
law at zero in a submodel as in Appendix~A.1. The following statements
are equivalent.
\begin{enumerate}
\item[(i)] $Q_uL=M+u^{\,\mathsf T}Q(Ls)+o(\|u\|)$.
\item[(ii)] $S_j(P_u)$ is differentiable at zero.
\item[(iii)] $\widehat S_{j,m}$ is regular in this submodel for observation
of $m$ complete cycles.
\end{enumerate}
\end{proposition}
\begin{proof}
\emph{The numerator.}
By the prefix argument in Appendix~A.3, $P_u(i,y)\to P(i,y)$ for
each pair $i,y$.
Choose a path from $j$ to $a$ which does not return to $j$ and has positive
probability at zero. Its probability is bounded below by some $\epsilon>0$
for all small $u$. Applying the strong Markov property at successive visits
gives $Q_u(N_j\ge k)\le(1-\epsilon)^{k-1}$ for $k\ge1$. Thus $Q_uN_j^2$
is locally bounded. The argument for $La_u$ in Appendix~A.1, with $N_j$
in place of $L$, gives
\begin{equation*}
 Q_uN_j=\mu_j+u^{\,\mathsf T}Q(N_js)+o(\|u\|).
\end{equation*}

\emph{The denominator.}
This proves (i) implies (ii). Conversely, $\mu_j>0$, so under (ii) the
function $Q_uL=(-Q_uN_j/S_j(P_u))^{1/2}$ is differentiable at zero.
Denote its derivative by $d$. By Appendix~A.1,
\begin{equation*}
 u^{\,\mathsf T}\{d-Q(Ls)\}=\sum_c L(c)a_u^2(c)+o(\|u\|).
\end{equation*}
Taking $u=th$ and $u=-th$, dividing by $t>0$ and letting $t\downarrow0$
gives $h^{\,\mathsf T}\{d-Q(Ls)\}\ge0$ and $h^{\,\mathsf T}\{d-Q(Ls)\}\le0$
for every $h$. Thus $d=Q(Ls)$, proving (i).

\emph{Local centring.}
Theorem~2.1 gives (iii) under (i). For the converse the central expansion
(8) needs only (1). Here the linear term is $F_m\Phi_j$ with
\begin{equation*}
 \Phi_j=\frac{2\mu_j}{M^3}(L-M)-\frac{N_j-\mu_j}{M^2},
\end{equation*}
as in Section~5.3. For every $h_m\to h$, the likelihood
expansion in Appendix~A.3 and Le Cam's third lemma give, under
$Q_{h_m/\sqrt m}^{\otimes m}$,
\begin{equation*}
 \sqrt m\,(\widehat S_{j,m}-S_j(P))
 \ \Longrightarrow\ \mathcal N(h^{\,\mathsf T}Q(s\Phi_j),Q\Phi_j^2).
\end{equation*}
Regularity gives the same variance and zero mean after centring at
$S_j(P_{h_m/\sqrt m})$. The difference of the two centrings is
deterministic. Tightness bounds the scaled difference and uniqueness of
translation of a probability law identifies each of its limit points.
Consequently
\begin{equation*}
 \sqrt m\,\{S_j(P_{h_m/\sqrt m})-S_j(P)\}
 \longrightarrow h^{\,\mathsf T}Q(s\Phi_j).
\end{equation*}
If differentiability with derivative $Q(s\Phi_j)$ failed, choose a
sequence $u_r\to0$, $u_r\ne0$, along which the absolute remainder divided
by $\|u_r\|$ stays bounded away from zero. Pass to a subsequence such that
$m_r=\lfloor\|u_r\|^{-2}\rfloor$ increases strictly and
$\sqrt{m_r}u_r\to h$ for a unit vector $h$. Set $h_{m_r}=\sqrt{m_r}u_r$
and $h_m=h$ elsewhere. The preceding limit contradicts the choice of
$u_r$. This proves (ii).
\end{proof}

\subsection{Quadratic risk along local alternatives}

Both (8) and Proposition~\ref{prop:risk} give quadratic risk limits at the fixed law $P$. Even a locally bounded second moment of $L$ does not, in general,
give convergence of the local risks to the variance of the regular limit.

In the descending chain of Appendix~A.1 replace the mean of $R_t$ by
$|t|^{-2}$, keeping the mixing weight $t^4$. Here $t$ indexes the
statistical submodel, with transition matrix denoted by $P_t$. The score is again zero,
$Q_tL=3+t^2-3t^4$ and $t^4R_tL^2=2-t^2$. Thus (i) of
Proposition~\ref{prop:regular} holds. For $q=\delta_a$ and $f=\one_{\{a\}}$
put $r(x)=x^{-1}-x^{-2}$. Then $S(P_t)=r(Q_tL)$ and
$\widehat S_m=r(M_m)$. Let $t_m=m^{-1/2}$ for $m\ge2$. Write $\Pp_m,\E_m$
for probability and expectation in the mixture experiment with $m$
independent cycles of law $Q_{t_m}$. With $Z$ exponential of mean one,
we have
\begin{equation*}
 \lim_{m\to\infty}m\E_m[(\widehat S_m-S(P_{t_m}))^2]
 =Q\Phi^2+\E[(r(3+Z)-r(3))^2]>Q\Phi^2 .
\end{equation*}
Indeed the number $B$ of draws from $R_{t_m}$ is binomial with parameters
$m$ and $m^{-2}$. Conditional on $B=0$ the sample has the central law.
Since $r(Q_{t_m}L)-r(3)=O(m^{-1})$, (8) and Cauchy--Schwarz give the
first term. Conditional on $B=1$, the exceptional length divided by $m$
has tail $(1-1/m)^{\lfloor mx\rfloor}$ at $x\ge0$, and the sum of the other lengths
divided by $m$ converges in probability to three. Boundedness and
continuity of $r$ on $[1,\infty)$ and $m\Pp_m(B=1)\to1$ give the second
term. It is positive since $r$ decreases strictly on $[3,\infty)$.
Finally $m\Pp_m(B\ge2)\le m\E_m[B(B-1)]/2=O(m^{-1})$.

\section{The terminal excursion}\label{app:endpoints}

The last observed state need not coincide with the initial state. This matters when the
fitted transition probabilities are used to generate a trajectory, as in Method~I of
Athreya and Fuh \cite{AthreyaFuh1992}. We specify the convention for the last
observation.

Start at $a$ and let $\overline P_n$ be the matrix of relative transition frequencies
from all $n$ transitions, with the number of departures as row denominator. Use a
self-transition in a row without departures. Write $m=K_n$ (setting $H_0=0$) and
$\overline Q_n=Q_{\overline P_n}$. Simulate $N=N_n$ transitions from $\overline P_n$,
starting at $a$, and fit $\overline P_N^{\,*}$ by the same rule. In the statements
concerning a fitted cycle law or a response, assign value zero to undefined quantities,
including responses with a missing destination. We restrict the fitted kernel to the
class of the initial state when this class is closed.
For stationary means we use all departures in the two samples. Put
\begin{equation*}
 \overline f_n=\frac1n\sum_{s=0}^{n-1}f(X_s),\qquad
 \overline f_N^{\,*}=\frac1N\sum_{s=0}^{N-1}f(X_s^{\,*}),
\end{equation*}
where $X_s^{\,*}$ is the simulated chain. The following proposition
distinguishes the centring of these averages from that of the responses.

\begin{proposition}\label{prop:terminal}
Under (1), let $N=N_n\to\infty$ be deterministic. The convergence
$H_m(\sqrt N)\xrightarrow{\Pp} QL^2$ is equivalent to weak convergence
in probability of
\begin{equation*}
 \mathcal L^{\,*}\!\left(\sqrt N\{S(\overline P_N^{\,*})-S(\overline P_n)\}\right)
 \quad\text{to}\quad \mathcal N(0,M Q\Phi^2)
\end{equation*}
for every fixed bounded $f$ and every finitely supported probability row $q$.
If $N=o(n^2)$, the same moment convergence is also equivalent to weak
convergence in probability of
\begin{equation*}
 \mathcal L^{\,*}\!\left(\sqrt N\,(\overline f_N^{\,*}-\overline f_n)\right)
 \quad\text{to}\quad \mathcal N(0,Q[(Y-\theta L)^2]/M)
\end{equation*}
for every fixed bounded $f$.
\end{proposition}

\begin{proof}
We first compare the cycle laws obtained with and without the terminal transitions. The
comparison must hold uniformly in the truncation level, since the simulation horizon can
grow arbitrarily fast in the assertion concerning responses.

\emph{The rows affected by the terminal excursion.}
Extend the observed trajectory beyond $n$ and write $C_{K_n+1}$ for the cycle beginning
at the last return at or before $n$. For any finite family $\mathcal F$ of words,
\begin{equation*}
 \Pp(C_{K_n+1}\notin\mathcal F)
 \le \sum_{c\notin\mathcal F} L(c)Q(c).
\end{equation*}
Indeed, let $u_s$ denote the probability of a renewal at time $s$, with
$u_0=1$. For a word of length $l$ the disjoint possibilities give
\begin{equation*}
 \Pp(C_{K_n+1}=c)=Q(c)\sum_{s=(n-l+1)_+}^{n}u_s\le l Q(c).
\end{equation*}
Since $QL<\infty$, choose $\mathcal F$ of
positive-probability words making the right side arbitrarily small. For each edge $(i,j)$
in these words the number of occurrences in the complete cycles, divided by $n$, tends
almost surely to $QN_{ij}/M>0$. Hence, except on a set of arbitrarily small probability
for large $n$, the terminal word belongs to $\mathcal F$ and every such edge occurs at
least $\kappa n$ times in the complete cycles for some fixed $\kappa>0$.

On this event the two fitted matrices are irreducible on the same visited set and have
the same support. Write $I$ for the states of the words in $\mathcal F$, including $a$.
The extra counts $e_{ij}$ and $e_i=\sum_je_{ij}$ contributed by the terminal part are
bounded by the maximum length in $\mathcal F$. For each positive edge in an affected row,
writing $\overline p_{ij}$ for the entry of $\overline P_n$, we have
\begin{equation*}
 \log\frac{\overline p_{ij}}{\widehat p_{ij}}
 =\log(1+e_{ij}/n_{ij})-\log(1+e_i/n_i).
\end{equation*}
Here $n_{ij},n_i$ are the complete-cycle counts. Whenever an extra count is positive its
denominator is at least $\kappa n$. The absolute log ratio is thus bounded by $C/n$ even
for edges of very small fitted probability. Summing along a word and using
$|x-y|\le(x+y)|\log x-\log y|$ for positive $x,y$ gives
\begin{equation*}
 |\overline Q_n(c)-\widehat Q_m(c)|
 \le\frac Cn\{\overline Q_n(c)+\widehat Q_m(c)\}\sum_{i\in I}N_i(c).
\end{equation*}
This also holds for words outside the common support.

\emph{A bound uniform in the truncation level.}
Put $h_b(x)=x(x\wedge b)$ for $x\ge0$, $b\ge1$. We show that for either fitted cycle law
$R$ and every $i\in I$,
\begin{equation*}
 R[N_i h_b(L)]\le C R h_b(L)
\end{equation*}
with $C$ depending only on $\mathcal F$ and $\kappa$. For $a$ this is immediate from
$N_a=1$. Fix $i\ne a$. Each word of $\mathcal F$ has probability bounded below under both
matrices, since all its edges have fitted probabilities bounded below. Hence $RA_i$ is
bounded below. Following the suffix after the last occurrence of $i$ in one such word
gives a uniformly positive probability of reaching $a$ before revisiting $i$. Thus $RN_i$
is bounded by the mean of a geometric variable with success probability bounded away from
zero.

Let $P'$ be the matrix of $R$ and $P'_{\mathrm{rev}}$ its time reversal under its
stationary law. The product of the reversed transition probabilities along the reversed
word equals the original product, by cancellation of the stationary masses. Thus the
reversed cycle has the same length and the same number of visits to $i$. By the Markov
property at successive visits in the two directions,
\begin{align*}
 R\sum_{s<L}\one_{\{X_s=i\}} h_b(L-s)
   &=(RN_i)\E_i^{P'}h_b(\tau_a),\\
 R\sum_{s<L}\one_{\{X_s=i\}} h_b(s)
   &=(RN_i)\E_i^{P'_{\mathrm{rev}}}h_b(\tau_a).
\end{align*}
In either direction the remaining time at the first visit to $i$ is at most $L$, so each
expectation on the right is bounded by $R h_b(L)/(RA_i)$. Using
$h_b(L)\le4\{h_b(s)+h_b(L-s)\}$ gives the claimed bound.

Combining the two comparisons and summing over words yields
\begin{equation*}
 \sum_c h_b(L(c))|\overline Q_n(c)-\widehat Q_m(c)|
 \le\frac Cn\{\overline Q_n h_b(L)+H_m(b)\}.
\end{equation*}
The left side dominates $|\overline Q_n h_b(L)-H_m(b)|$. For $n>2C$ we may therefore
bound $\overline Q_n h_b(L)$ by $(1+C/n)H_m(b)/(1-C/n)$. Since $H_m(1)=M_m\to M$ almost
surely, we obtain
\begin{align*}
 \sup_{b\ge1}\left|\frac{\overline Q_n h_b(L)}{H_m(b)}-1\right|
   &=O_{\Pp}(n^{-1}),\\
 \sum_c L(c)|\overline Q_n(c)-\widehat Q_m(c)|
   &=O_{\Pp}(n^{-1}).
\end{align*}
On $m=0$ take the ratio as one. In particular (4) and
(2) give $S(\overline P_n)-\widehat S_m=O_{\Pp}(n^{-1})$. Indeed,
all the moments in these ratios are integrals of functions bounded by $CL$, and the hit
probabilities at the finitely many destinations converge in probability to strictly
positive limits.

\emph{Application to the simulated trajectory.}
By (22) and the second estimate, $\overline Q_n$ converges in $L$-weighted
total variation to $Q$ in probability. From any subsequence extract a further one along
which this convergence holds almost surely and the fitted class containing $a$ is
eventually closed. Fix a trajectory with these properties. In the simulated experiment
the terminal-word bound now has right side
$\sum_{c\notin\mathcal F}L(c)\overline Q_n(c)$, which can again be made uniformly small
for large $n$. The count of each edge in $\mathcal F$ over the complete simulated cycles
divided by $N$ tends in conditional probability to $QN_{ij}/M$ by
Section~5.1 with $R_m$ replaced by $\overline Q_n$. Enlarge $\mathcal F$
to contain, for each $j\in\calK$, one positive-probability word visiting
$j$. With conditional probability arbitrarily close to one, all edges of
these words occur at least $\kappa N$ times in complete simulated cycles,
for some $\kappa\in(0,1)$, and the terminal word belongs to $\mathcal F$.
Both fitted row denominators are at most $N$. Thus for both refits the hit
probability of each $j$ is at least $\kappa^{\max_{c\in\mathcal F}L(c)}$.
The mean length of the complete simulated cycles tends to $M$ in
conditional probability by Section~5.1. The comparison at $b=1$ now
bounds the differences of all moments in (4) by $O_{\Pp^{\,*}}(N^{-1})$.
Their ratios have bounded derivatives on the indicated events with the
mean length bounded by $2M$. Applying (2) gives
\begin{equation*}
 S(\overline P_N^{\,*})-\widehat S^{\,*}=O_{\Pp^{\,*}}(N^{-1}),
\end{equation*}
where $\widehat S^{\,*}$ uses the $K_N^{\,*}$ complete simulated cycles.

The extension of Theorem~5.1 to deterministic sequences of kernels described
in Section~5.1 centres $\widehat S^{\,*}$ at $S(\overline P_n)$ itself.
The only endpoint error to be multiplied by $\sqrt N$ is therefore the simulated one.
Moreover, the uniform ratio estimate shows that $\overline Q_n h_{\sqrt N}(L)\to QL^2$ in
probability if and only if $H_m(\sqrt N)\to QL^2$ in probability. For sufficiency, take a
further subsequence on which the former moment convergence holds almost surely and apply
Theorem~5.1 for each fixed $f,q$. For necessity, extract a further subsequence
on which the assumed conditional weak convergence holds almost surely for the single
response used in Section~5.3. The same theorem then forces the
moment convergence along it. This proves both implications by the subsequence criterion,
with the one-state case immediate.

\emph{Stationary means.}
The difference between $\overline f_n$ and the complete-cycle average
is bounded by $2\|f\|_\infty L(C_{K_n+1})/n$ for $m>0$. This is $O_{\Pp}(n^{-1})$
by the terminal-word bound. Also $\pi_{\overline P_n}f-\widehat\theta_m=O_{\Pp}(n^{-1})$
by the weighted comparison and (3). Along the above subsequences the
simulated average $\overline f_N^{\,*}$ differs from $\widehat\theta^{\,*}$ by
$O_{\Pp^{\,*}}(N^{-1})$.

In comparing $\sqrt N(\overline f_N^{\,*}-\overline f_n)$ with
$\sqrt N(\widehat\theta^{\,*}-\pi_{\overline P_n}f)$, the centring error vanishes in
probability because $\sqrt N/n\to0$ under $N=o(n^2)$. The same subsequence argument
applies, now using only $f=\one_{\{a\}}$ for necessity.
\end{proof}

Almost sure convergence can fail under this convention even for bounded return times. On
a star let $p_{aa}=1/2$, $p_{ai}=2^{-i-1}$ and $p_{ia}=1$ for $i\ge1$. Almost surely
infinitely many $n$ end at a previously unvisited leaf $i$. It is absorbing under
$\overline P_n$ and is chosen at $a$ with probability $1/n_a$, where $n_a$ counts
departures from $a$. For $N=n$, the conditional probability of absorption by time $n/2$
is at least
\begin{equation*}
 1-(1-1/n_a)^{\lfloor n/4\rfloor},
\end{equation*}
since before absorption there is a departure from $a$ at least every two steps. On
absorption by time $n/2$, the simulated occupation proportion of $a$ is at most $1/2$. By
the renewal strong law $n_a/n\to 1/(QL)=2/3$, so the probability lower bound tends to
$1-\exp(-3/8)>0$. The conditional laws of the centred and scaled occupation proportions
therefore fail to be tight along these times.

The order restriction on $N$ for sample averages can matter even for
bounded cycles. Start the deterministic alternating chain at $a$ and
take $f=\one_{\{a\}}$. For odd $n$ the original average is
$1/2+1/(2n)$, whereas the simulated average for $N=n^2$ is
$1/2+1/(2n^2)$. The fitted matrix is exact and the centred, scaled
difference tends to $-1/2$ instead of zero.

\section{Weights at successive visits}\label{app:visits}

\subsection{Linearization and projection}

We prove Proposition~2.2. Each visit rule has the same projection $\Phi$.
Comparing the variances thus reduces to comparing the residuals. We first give a
representation of these residuals on the prefixes of a cycle, then compare the prefixes
by marking one visit. Finally we compute the mixed terms of (10).

For $s<L$ let $J_i(s)=\sum_{t=0}^s\one_{\{X_t=i\}}$ and put
\begin{equation*}
 W_{i,s}^{\,w}=\frac1{\beta_i^{\,w}}\sum_{k=1}^{J_i(s)}w_{ik},
 \qquad W_s^{\,w}=\sum_{i\in\calK}q_i W_{i,s}^{\,w} .
\end{equation*}
Thus $W_s^{\,\mathrm F}=W_s$ in Theorem~2.1. The geometric law of $N_i$ given
$A_i=1$ gives $\beta_i^{\,w}=\alpha_i\sum_{k\ge1}w_{ik}\rho_i^{k-1}$. In particular
$\beta_i^{\,\mathrm O}=\mu_i$.

Taking $F=\calK\cup\{a\}$ in \eqref{eq:finitevisits} gives
$Q[L^2(1+\sum_{i\in\calK}N_i)^2]<\infty$. Each weighted passage sum is bounded by
$CL(1+\sum_{i\in\calK}N_i)$, so the vector $v_w$ of $L,Y$ and the triples
$A_i^{\,w},D_i^{\,w},Y_i^{\,w}$ is square integrable.

Obtain $\phi_w$ from (6) by replacing $A_i,\alpha_i,H_i$ by
$A_i^{\,w},\beta_i^{\,w},Y_i^{\,w}-\theta D_i^{\,w}$, respectively. The terms involving
$M_q$ and $S$ are unchanged since $QD_i^{\,w}/\beta_i^{\,w}=d_i$. Differentiating the
ratios gives
\begin{equation*}
 \widetilde S_w(F_m)-S=F_m\phi_w+o_{L^2}(m^{-1/2}).
\end{equation*}
We justify the remainder because the passage sums may exceed a single cycle length. Since
$w_{i1}=1$ and all weights are nonnegative, $F_m A_i^{\,w}\ge F_m A_i$. On
$F_m A_i\ge\alpha_i/2$ for every $i\in\calK$, the error of either ratio
$(F_m Z)/(F_m A_i^{\,w})$, $Z=D_i^{\,w},Y_i^{\,w}$, is
$(F_m-Q)(Z-zA_i^{\,w})/(F_m A_i^{\,w})$ with $z=QZ/\beta_i^{\,w}$. For the product
of the estimated stationary mean and passage duration, write its error
as $\widehat\theta_m(\widehat d-d_i)+(\widehat\theta_m-\theta)d_i$,
where $\widehat d=F_m D_i^{\,w}/F_m A_i^{\,w}$. Since
$|\widehat\theta_m|\le\|f\|_\infty$ and $M_m\ge1$, the error of the response is bounded
there by $C\|(F_m-Q)v_w\|$. Write $G_m$ for this good event, $R_{w,m}$
for the remainder after subtracting $F_m\phi_w$ from the estimation
error and $U_m=\|(F_m-Q)v_w\|$. Differentiability at $Qv_w$ yields a
bounded function $\omega$ tending to zero at zero such that
$|R_{w,m}|\one_{G_m}\le U_m\omega(U_m)$. On $G_m^c$ the estimate is
$O(m)$ since each remaining length is at most $mM_m$. Thus
\begin{equation*}
 m\E R_{w,m}^2\le
 \E[mU_m^2\omega^2(U_m)]
 +Cm^3\Pp(G_m^c)+2\E[m(F_m\phi_w)^2\one_{G_m^c}].
\end{equation*}
The first and last terms vanish by uniform integrability of $mU_m^2$
and $m(F_m\phi_w)^2$, respectively, as in Section~4. Indeed $U_m\to0$
in probability and $\Pp(G_m^c)\to0$. The exponential bound on this
probability also makes the middle term tend to zero.

Apply the multivariate central limit theorem to $\Phi$ and any finite list of the
$\phi_w$ and use (8). For a fixed number of transitions apply the index
replacement of Section~4 to the partial sums of $v_w-Qv_w$ and $\Phi$,
using (20) for the plug-in, and then differentiate the ratios. This gives
the factor $M$.

For a function $B_s$ of the prefix $(X_0,\ldots,X_s)$ write
\begin{equation*}
 \langle B\rangle_x=Q\sum_{s<L}\one_{\{X_s=x\}}B_s,\qquad
 \mathbb E_x^\circ B=\langle B\rangle_x/\mu_x .
\end{equation*}
This defines a probability on prefixes ending at $x$. Conditioning at the $k$th visit and
summing the expected subsequent visits to $x$ gives
\begin{equation*}
 \langle W_i^{\,w}\rangle_x
   =\frac{1}{\beta_i^{\,w}}\sum_{k\ge1} w_{ik}\,Q(T_{i,k}<L)U_{ix}
   =U_{ix},\qquad \mathbb E_x^\circ W^{\,w}=r_x .
\end{equation*}
As in Section~3, summing the increments of $g$ from each visit to the
end of the cycle gives
\begin{equation*}
 M\phi_w=\sum_{s<L}\left\{(W_s^{\,w}-M_q/M)\Delta g(X_s,X_{s+1})
                       -S\Delta d(X_s,X_{s+1})\right\}.
\end{equation*}
Here $W_s^{\,w}$ can be unbounded. To justify the isometry, stop the sum just before time
$n$ and condition $M\phi_w$ on the path through $n\wedge L$. On $\{T_{i,k}<L\}$ the
reward term for this visit before multiplication by its weight is
\begin{equation*}
 \sum_{s=T_{i,k}}^{L-1}\{f(X_s)-\theta\}-h_i
   =\sum_{s=T_{i,k}}^{L-1}\Delta g(X_s,X_{s+1}).
\end{equation*}
A visit at or after $n$ has zero expected contribution by conditioning at the visit
itself. For an earlier visit the conditional expectation of the reward remaining at $n<L$
is $g(X_n)$, so the right side is simply cut at $n\wedge L$. We can condition termwise
since the weighted absolute rewards are bounded in sum by $CL(1+\sum_{i\in\calK}N_i)$.
The two square integrable terms common to all rules were treated in Section~3. Thus the
stopped sum is exactly the conditional expectation of $M\phi_w$ and it converges in
$L^2$. Subtracting the two common martingales gives $L^2$ convergence for
the weighted part separately. For any transition score $B_b$ in (5),
orthogonality of martingale differences at distinct times gives
\begin{equation*}
 M Q[(\phi_w-\Phi)B_b]
 =\sum_x\langle W^{\,w}-r_x\rangle_x
             \sum_y p_{xy}\Delta g(x,y)b_{xy}=0 ,
\end{equation*}
since the prefix weight is known before the departure. The terms involving $M_q$ and $S$ cancel. Cauchy--Schwarz and the preceding $L^2$ convergence
justify the summation. Thus $\Pi_{\calH}\phi_w=\Phi$. With
$v_x=\Var_{p_x}(g)$ the martingale isometry gives
\begin{equation}\label{eq:rankvariance}
 M^2(V_w-V_C)=\sum_x\mu_x v_x\,\mathbb E_x^\circ[(W^{\,w}-r_x)^2].
\end{equation}
In particular, estimation of the stationary mean and of the cycle length contributes the
same projected terms to every rule. We also record the identity
\begin{equation}\label{eq:stoppedvar}
 \sigma_i^2=\sum_{x\ne a}U_{ix}v_x .
\end{equation}
Indeed, start the chain at $i$ and use the last reward decomposition up to $\tau_a$. The
stopped sum is square integrable by $\alpha_i\E_i\tau_a^2\le QL^2$. The martingale
isometry gives the expected sum of the conditional variances $v_{X_s}$ before absorption,
as asserted.

\subsection{A convex order on each set of prefixes}

Fix $x$. For two weight systems $u,w$ suppose that, for each $i$, the distribution on the
positive integers with masses
\begin{equation*}
 p_i^{\,w}(k)=\alpha_i w_{ik}\rho_i^{k-1}/\beta_i^{\,w}
\end{equation*}
is stochastically larger than $p_i^{\,u}$, allowing equality. We show that
$W^{\,u}\le_{\mathrm{cx}} W^{\,w}$ under $\mathbb E_x^\circ$, that is, every convex
function with finite expectations has a smaller or equal expectation at $W^{\,u}$.

When $U_{ix}>0$, the measure $\langle W_i^{\,w}\,\cdot\,\rangle_x/U_{ix}$ is a
probability. Expand the sum defining $W_i^{\,w}$ by marking a visit to $i$. A prefix
marked at visit $k$ splits uniquely into three parts.
The first part goes from $a$ to the first visit to $i$ before returning to $a$. Next come
$k-1$ successive first-return paths from $i$ to $i$ avoiding $a$. The last part goes from
$i$ to $x$ avoiding $a$. It may have length zero and may include further visits to $i$.
The probabilities of the edges multiply. Summed over the possible paths, the first part
has mass $\alpha_i$, each return has mass $\rho_i$, and the last part has mass $U_{ix}$.
Indeed a prefix up to any departure from $x$ has the probability of its edges, since
return to $a$ thereafter is certain. This gives the mark law $p_i^{\,w}$. Given the rank,
the parts are independent with the respective normalized laws. If $\rho_i=0$ only the
first rank is possible. In particular, summing over the unmarked parts at fixed rank
gives
\begin{equation}\label{eq:mark}
 \langle\one_{\{J_i\ge k\}}\rangle_x
     =\alpha_i\rho_i^{k-1}U_{ix}.
\end{equation}

Take the two quantiles at a common uniform random variable. The rank for $w$ is at least
that for $u$. Use the same first and last parts and the same sequence of return paths.
Inserting the extra returns can only increase the number of visits to each destination.
Consequently, for every bounded coordinatewise nondecreasing function $h$ of
$J=(J_i)_{i\in\calK}$,
\begin{equation*}
 \langle (W_i^{\,w}-W_i^{\,u})h(J)\rangle_x\ge0 .
\end{equation*}
When $U_{ix}=0$ both terms vanish. Multiply by $q_i$ and sum. Taking
$h(J)=\one_{\{W^{\,u}>z\}}$ for any real $z$ gives
\begin{equation*}
 \mathbb E_x^\circ\big[(W^{\,w}-z)_+-(W^{\,u}-z)_+\big]
 \ge \mathbb E_x^\circ\big[(W^{\,w}-W^{\,u})\one_{\{W^{\,u}>z\}}\big]\ge0 .
\end{equation*}
The means agree, so the positive-part inequalities give the asserted convex order by
piecewise linear approximation.

First visits put all mass at rank one. For nonincreasing $w_{ik}$ the law $p_i^{\,w}$ is
obtained from the geometric law $p_i^{\,\mathrm O}$ by weighting by a nonincreasing
function, which decreases each upper tail. Indeed the covariance of a nonincreasing
weight with an upper-tail indicator is nonpositive, as seen by writing twice the
covariance as the expectation of the product of their differences on two independent
copies. Truncating the geometric law at successively higher ranks increases it
stochastically. This proves the inequalities by \eqref{eq:rankvariance}.

For the first $k$ visits the accumulated weight, denoted by $W^{\,(k)}$, tends pointwise
to $W^{\,\mathrm O}$. Its square is bounded by $C(\sum_{i\in\calK}J_i)^2$, integrable since
$\mu_x\mathbb E_x^\circ[(\sum_{i\in\calK}J_i)^2]
\le Q[L(\sum_{i\in\calK}N_i)^2]<\infty$ by Cauchy--Schwarz and
\eqref{eq:finitevisits}. Thus the second moments converge at each $x$.
The convex order just proved gives monotonicity at each $x$, so monotone
convergence of the variances in \eqref{eq:rankvariance} gives
$V^{\,(k)}\uparrow V_{\mathrm O}$.

\emph{Strict increase with the number of visits.}
Suppose $\rho_i\sigma_i^2>0$. Choose $x$ with $U_{ix}v_x>0$, by \eqref{eq:stoppedvar}.
Take a prefix of positive probability up to the first hit of $i$ and continue to $x$
along a shortest positive path avoiding $a$. This gives exactly one visit to $i$, also
when $x=i$. At the visit to $i$ insert $k+1$ copies of a positive first-return path from
$i$ avoiding $a$. Even a destination $j$ on the inserted path which was absent from the
original prefix now has at least $k+1$ visits. To check the sign explicitly, write
$B_k(r)=\sum_{l=0}^{k-1}r^l$ as in Section~9. For a prefix with $J_j=d$,
the difference between the two normalized weights is
\begin{equation*}
 \frac1{\alpha_j}
 \left(\frac{d\wedge(k+1)}{B_{k+1}(\rho_j)}
             -\frac{d\wedge k}{B_k(\rho_j)}\right).
\end{equation*}
It is nonpositive for $d\le k$ and constant and strictly positive for $d\ge k+1$, since
$B_k(\rho_j)>k\rho_j^k$. Each count changed by insertion is at least $k+1$ afterwards,
and the count at $i$ started at one. Since $q_i>0$, the weighted difference increases
strictly at $i$, and no other term decreases. Both prefixes have positive mass.
Consequently $D=W^{\,(k+1)}-W^{\,(k)}$ satisfies $\mathbb E_x^\circ D^2>0$. Taking the
bounded function $h=W^{\,(k)}$ in the comparison gives
$\mathbb E_x^\circ[DW^{\,(k)}]\ge0$. The increase in second moment at $x$ is
$\mathbb E_x^\circ[D^2+2DW^{\,(k)}]>0$, which proves strict increase in
\eqref{eq:rankvariance}.

\subsection{The mixed terms}

Write $I_i(s)=\one_{\{T_i\le s\}}$, so that $W_i^{\,\mathrm F}=I_i/\alpha_i$ and
$W_i^{\,\mathrm O}=J_i/\mu_i$. For $i\ne j$, counting the two orders of the visits gives
\begin{align*}
 \langle I_i I_j\rangle_x
   &=b_{i\mid j}H_{ij}U_{jx}+b_{j\mid i}H_{ji}U_{ix},\\
 \langle J_i J_j\rangle_x
   &=\mu_i U_{ij}U_{jx}+\mu_j U_{ji}U_{ix}.
\end{align*}
In the first line a departure from $x$ is counted from the later of the two first visits
onwards. In the second line each ordered pair with $i$ before $j$ contributes all
departures from $x$ from that visit to $j$ onwards. Conditioning first at $j$ and then at
$i$ gives the first term. For equal indices, separating equal and strictly ordered times
yields
\begin{equation*}
 \langle I_i^2\rangle_x=\alpha_i U_{ix},\qquad
 \langle J_i^2\rangle_x=\mu_i(2U_{ii}-1)U_{ix}.
\end{equation*}
In particular, for a known centred reward the every-visit term
$\sum_x v_x\langle J_iJ_j\rangle_x/(\mu_i\mu_j)$ is the occupation sum in
\citet[Proposition~2]{MouQian2024}, with the terminal visit to $a$ treated as absorption.

All these counts are nonnegative, so we may change the order of summation. Use
$U_{ij}=H_{ij}U_{jj}$ for $i\ne j$, $\mu_i=\alpha_i U_{ii}$, $U_{ii}=1/(1-\rho_i)$ and
$\alpha_i=b_{i\mid j}+b_{j\mid i}H_{ji}$. For brevity put
\begin{equation*}
 D_{ij}(x)=\langle W_i^{\,\mathrm O}W_j^{\,\mathrm O}
                  -W_i^{\,\mathrm F}W_j^{\,\mathrm F}\rangle_x .
\end{equation*}
On the diagonal, the coefficient of $U_{ix}$ is
\begin{equation*}
 \frac{2U_{ii}-1}{\mu_i}-\frac1{\alpha_i}
 =\frac{\rho_i}{\alpha_i}.
\end{equation*}
For $i\ne j$, the respective coefficients of $U_{jx}$ in the two products are
$U_{ij}/\mu_j$ and $b_{i\mid j}H_{ij}/(\alpha_i\alpha_j)$. Their difference is
\begin{equation*}
 \frac{H_{ij}}{\alpha_i\alpha_j}(\alpha_i-b_{i\mid j})
 =\frac{H_{ij}H_{ji}}{\alpha_i\alpha_j}\,b_{j\mid i}.
\end{equation*}
Interchanging the indices gives the coefficient of $U_{ix}$. Thus
$\sum_x v_x D_{ij}(x)=\Gamma_{ij}$ by \eqref{eq:stoppedvar} and (10).
In subtracting the two instances of \eqref{eq:rankvariance} the first moments agree at
each $x$. We obtain
\begin{equation*}
 M^2(V_{\mathrm O}-V_{\mathrm F})
    =\sum_{i,j\in\calK}q_iq_j\sum_x v_xD_{ij}(x),
\end{equation*}
which proves (11).

For the vector of responses to the rows $\delta_i$, $i\in\calK$, the preceding
linearizations hold jointly. In each coordinate the projected part is the same for both
visit rules. Orthogonality to all the projected parts and the mixed calculation above
therefore give the difference $\Gamma/M^2$ of the limiting covariance matrices. Every
entry is nonnegative. Since $q_i>0$ on $\calK$, vanishing of the sum requires each
diagonal term to vanish. Conversely, $H_{ij}H_{ji}>0$ implies $\rho_i,\rho_j>0$, so
vanishing of the diagonal terms forces both reward variances in this mixed term to
vanish. This completes the proof of Proposition~2.2.

\section{Proof of Theorem~8.1}\label{app:birth}

We use the notation of Section~8 of the article. The cycles start at zero,
and a sojourn at level $r\ge1$ has mean $t_r$. Recall that
$x_r=2^{-r}t_r^2$ and $\lambda_r=1+\log^+(1/x_r)$.
We first relate the return-time moments to the numbers of visits to
individual levels. We then prove the convergence assertions and the
sufficiency of the series condition in (36). The last part of the proof
establishes necessity.

\subsection{Visits and passage times}\label{app:birth-visits}

Let $D$ be the greatest level attained in a cycle. Solving the hitting
probability equations for the embedded walk gives
\begin{equation*}
 h_r=\Pp(D\ge r)=\frac{1}{2^r-1},\qquad \Pp(D=d)\asymp 2^{-d}.
\end{equation*}
Indeed the probability of hitting $r$ before zero from $1\le s\le r$ is
$(2^s-1)/(2^r-1)$. Given $D=d$, the embedded walk up to its first
visit to $d$ is conditioned to reach $d$ before zero. Its upward
probability at $1\le s<d$ is $(2^{s+1}-1)/\{3(2^s-1)\}\ge2/3$.
Thereafter the walk is conditioned to hit zero before $d+1$, so its
downward probability is at least $2/3$. In either part a visit to a
level has probability at least $(2/3)(1-1/2)=1/3$ of being the last
one there in that part. This follows by taking a step in the direction
of the drift and comparing the probability of return with that of the
walk with constant drift. Thus the numbers of embedded visits have
uniformly bounded second moments. Since a geometric sojourn has second
moment at most $2t_r^2$, we have $\E[N_r^2\mid D=d]\le C t_r^2$.

For any nonnegative weights $z_r$, Minkowski's inequality followed by
Cauchy--Schwarz gives
\begin{equation}\label{eq:birth-weight}
 Q\left[\left(\sum_{r\ge1}z_rN_r\right)^2\one_{\{D=d\}}\right]
 \le C2^{-d}\left(\sum_{r\le d}z_rt_r\right)^2
 \le C'\sum_{r\le d}2^{-(d-r)/2}z_r^2 x_r .
\end{equation}
For $z_r=1$ the first sojourn at $d$ gives a lower bound $c x_d$
for the left side since $\Pp(D=d)\asymp 2^{-d}$.
Since $L=1+\sum_{r\ge1}N_r$, summing over $d$ proves the assertion
about $QL^2$. Below we assume
$\sum_r x_r<\infty$, which also implies positive recurrence.

Write $e_r=(r-1,r)$ and let $C_{e_r}=N_{r-1,r}$ count the upcrossings
of this edge in a cycle. Balance of the crossings gives
$w_r=QC_{e_r}=2^{1-r}$, since $w_1=1$ and $w_{r+1}=w_r/2$.
Hence $\mu_r=QN_r=3w_rt_r/2$. Let $\xi_{r,t}$ count the visits to
$[r,t]$ starting at $r$ until the first hit of $r-1$, with mean
$u_{r,t}$ and variance $v_{r,t}$. We allow $t=\infty$, omitting that
index in the unrestricted case. By the passage decomposition in
Section~7.2, the expected visits to $s\ge r$
during a passage are $\mu_s/w_r$. Consequently
\begin{equation*}
 w_ru_{r,t}=\sum_{s=r}^t\mu_s,\qquad
 w_r\{\E\xi_{r,t}^2+u_{r,t}\}=2\sum_{s=r}^t w_su_{s,t}^2 .
\end{equation*}
For the second identity sum the remaining number of counted visits,
including the current one, over the counted visits. At level $l$ its
conditional mean is $\sum_{s=r}^l u_{s,t}$. Interchange the sums and
use the first identity.

Now $u_r=(3/2)\sum_{s\ge r}2^{r-s}t_s\ge3$. Put
$T_r=\sum_{s\ge r}2^{r-s}u_s^2$. Since $u_r^2+u_r\le4T_r/3$,
$2T_r/3\le v_r=2T_r-u_r^2-u_r\le2T_r$. By (35),
\begin{equation*}
 \Lambda=\sum_r h_rv_r\asymp\sum_s s2^{-s}u_s^2\asymp\sum_s s x_s .
\end{equation*}
For the last comparison use $u_s\ge t_s$ and
$2^{-s}u_s^2\le C\sum_{l\ge s}2^{-(l-s)/2}x_l$ by Cauchy--Schwarz.
This proves the $L^1$ assertion by Theorem~6.2.

\subsection{The fitted moments}

For a set of levels $I$ put $Y(I)=\sum_{s\in I}N_s$,
$V_r(I)=\sum_{s\in I,\,s\ge r}N_s$, $V_r^{\,(m)}(I)=mF_m V_r(I)$ and
$J_r=mF_m C_{e_r}$. For $0\in I$, (32) takes the form
\begin{equation}\label{eq:birth-square}
 \widehat Q_m Y^2(I)=F_mY(I)+\frac2m\sum_{r:J_r>0}
                       \frac{(V_r^{\,(m)})^2(I)}{J_r}.
\end{equation}
Indeed, the fitted mean number of visits to $I$ on a passage from $r$
to $r-1$ is $V_r^{\,(m)}(I)/J_r$. At a counted visit to $s>0$ the
mean remaining count, including this visit, is the sum of these means
over $r\le s$. Summing over such visits gives
$\widehat Q_m[Y(I)\{Y(I)-1\}]/2$, since zero is counted once at the
start. This argument also applies to nonconsecutive levels.

For $2^k\le m<2^{k+1}$ take $t=k+j$ with $j\ge0$ fixed. As in the
proof of Corollary~7.2, let
\begin{equation*}
 Z_{m,t}=\frac1m\sum_{r\le t:J_r>0}
       \frac{\{V_r^{\,(m)}([0,t])-u_{r,t}J_r\}^2}{J_r}.
\end{equation*}
Given $J_r$, the $J_r$ passages from $r$ to $r-1$ are independent.
Their counts in $[r,t]$ have variance $v_{r,t}$. Hence
\begin{equation*}
 \E Z_{2^k,t}\le2^{-k}\sum_{r\le t}v_{r,t}
 \le C2^{-k}\sum_{s\le t}u_s^2 .
\end{equation*}
Indeed $\sum_{r\le s}w_s/w_r\le2$. The bound is summable in $k$ since
$\sum_s2^{-s}u_s^2<\infty$. The reverse maximal inequality used for
$Z_{m,t}$ in that proof bounds
$\Pp(\max_{2^k\le m<2^{k+1}} Z_{m,t}>\varepsilon)$ by
$\E Z_{2^k,t}/\varepsilon$. Thus $Z_{m,t}\to0$ almost surely. For
$l\ge1$ we have, omitting zero denominators throughout,
\begin{equation*}
 \frac1m\sum_{r\ge l}\frac{(V_r^{\,(m)})^2([0,t])}{J_r}
 \le 2Z_{m,t}+2F_m\sum_{r\ge l}C_{e_r}u_r^2 .
\end{equation*}
The strong law gives a vanishing upper limit as $l\to\infty$.
For fixed $r$, $F_mV_r([0,t])\to w_ru_r$ almost surely by comparison
with a fixed truncation and the full count. Hence \eqref{eq:birth-square}
gives $\widehat Q_mY^2([0,t])\to M+2\sum_r w_ru_r^2=QL^2$ almost surely.
If all observed cycles stay in $[0,t]$, so does the fitted path.
The exceptional probability is at most $2^{k+1}h_{t+1}\le C2^{-j}$.
Letting $j\to\infty$ proves convergence of $\widehat Q_mL^2$ in probability.
Along a subsequence this convergence holds almost surely. Since
$H_m(\sqrt{N_m})\le\widehat Q_mL^2$, its lower limit is at most
$QL^2$ almost surely. The reverse bound follows from (22)
on every fixed length range.

\emph{Levels retained at all sample sizes.}
Let $A\subseteq\{1,2,\ldots\}$ satisfy $\sum_{r\in A} x_r\lambda_r<\infty$.
We show that the contribution of the levels in $A$ satisfies
\begin{equation}\label{eq:birth-tail}
 \lim_{l\to\infty}\limsup_{m\to\infty}
 \frac1m\sum_{r\ge l}\frac{(V_r^{\,(m)})^2(A)}{J_r}=0
 \qquad\text{almost surely}.
\end{equation}
Put $q_d=Q[Y^2(A)\one_{\{D=d\}}]$ and
$\rho(x)=x\{1+\log^+(1/x)\}$ for $x>0$, with $\rho(0)=0$.
Then $\sum_d\rho(q_d)<\infty$ by \eqref{eq:birth-weight}.
Indeed $\rho$ is nondecreasing, and the monotonicity of $\rho(x)/x$
gives subadditivity. Also $\rho(cx)\le c\{1+\log^+(1/c)\}\rho(x)$
for $c>0$. Thus the sum is bounded by
$C\sum_{r\in A}\rho(x_r)\sum_{j\ge0}(1+j)2^{-j/2}$.

Set $b_d=1+\lceil3\max\{0,\log_2(1/q_d)\}\rceil$, taking $b_d=\infty$ if
$q_d=0$. Let $K_r^{\,(m)}$ count the observed cycles reaching $r$, so
$K_r^{\,(m)}\le J_r$. Bound $V_r^{\,(m)}(A)$ by the sum of $Y(A)$ over these
cycles. Split this sum according as $D-r\le b_D$ or $D-r>b_D$ and use
$(x+y)^2\le2x^2+2y^2$. For the first part, Cauchy--Schwarz with $K_r^{\,(m)}$
terms gives, after summing the squared sums divided by $mJ_r$ over
$r\ge l$, the bound
\begin{equation*}
 F_m[(1+b_D)Y^2(A)\one_{\{D\ge l\}}].
\end{equation*}
Indeed a cycle can enter this sum for at most $1+b_D$ values of $r$.
The integrand is integrable by the preceding estimate, with a zero
contribution assigned when $q_D=0$.

For the other part write $\sum'$ for summation over cycles with
$D-r>b_D$. Its squared sum divided by $K_r^{\,(m)}$ is bounded by
\begin{equation*}
 \left(\sum'\frac{Y^2(A)}{(D-r)^2}\right)
 \left(\frac1{K_r^{\,(m)}}\sum'(D-r)^2\right).
\end{equation*}
The cycles reaching $r$, in order of occurrence, form an independent
sample from $Q$ given $D\ge r$. The second factor is the sample mean
of $(D-r)^2\one_{\{D-r>b_D\}}$ over the first $K_r^{\,(m)}$ members of
this sequence, with value zero for an empty sample. Apply the reverse
maximal inequality to the first $l$ sample means, conditioning on the
unordered initial sample and the ordered future, and let $l\to\infty$.
The probability that the factor ever exceeds one is bounded by
$\sum_{d-r>b_d}(d-r)^2\Pp(D=d)/h_r$. Summing over $r$ gives at most
\begin{equation*}
 C\sum_{d:q_d>0}\sum_{s>b_d}s^2 2^{-s}
 \le C'\sum_{d:q_d>0}(1+b_d)^2 2^{-b_d}<\infty .
\end{equation*}
Indeed $2^{-b_d}\le q_d^3$ for $0<q_d<1$, so the summand is
$O(q_d)$ as $q_d\downarrow0$, and $\sum_d q_d<\infty$.
Thus almost surely the second factor is bounded by one for all large
$r$, uniformly in $m$. Summing the first factor over $r\ge l$ and
dividing by $m$ gives at most
$(\sum_{s\ge1}s^{-2})F_m[Y^2(A)\one_{\{D\ge l\}}]$. The strong law
applied to the two integrable bounds proves \eqref{eq:birth-tail}.

\emph{Sufficiency.}
Suppose the series in (36) converges. Take
$A=\{r\ge1:\lambda_r\le g_r\}$ and $I_k=[0,k]\cup A$ on the integer
levels. Since $V_r(I_k)\le V_r([0,k])+V_r(A)$, the two tail estimates
and the fixed-edge limits give $\widehat Q_mY^2(I_k)\to QL^2$ almost
surely by \eqref{eq:birth-square}. The same argument with all positive
levels in $A$ proves almost sure convergence of the full moment when
$\sum_r x_r\lambda_r<\infty$.

For the omitted visits put $W=\sum_{r\ge1,\,r\notin A}\sqrt{g_r}\,N_r$.
By \eqref{eq:birth-weight}, $QW^2\le C\sum_{r\notin A,\,r\ge1}g_rx_r<\infty$.
Monotonicity gives $\sqrt{g_k}\{L-Y(I_k)\}\le W\one_{\{D>k\}}$. We claim
that almost surely
\begin{equation}\label{eq:birth-high}
 2^{-k/2}\sum_{i=1}^{2^{k+1}}W(C_i)\one_{\{D(C_i)>k\}}\longrightarrow0 .
\end{equation}
For every $\varepsilon>0$,
$\sum_k2^k\Pp(W>\varepsilon 2^{k/2})\le C_\varepsilon QW^2$ by summing
first at fixed $W$. Also
\begin{equation*}
 \sum_k2^k\{Q[W\one_{\{D>k\}}]\}^2\le C QW^2 .
\end{equation*}
Indeed $2^{k/2} Q[W\one_{\{D>k\}}]$ is bounded by
$C\sum_{d>k}2^{-(d-k)/2}\{Q[W^2\one_{\{D=d\}}]\}^{1/2}$. Apply
Cauchy--Schwarz with these geometric weights and sum over $k$.
Write $T_k^\circ$ for the left side of \eqref{eq:birth-high}. If $T_k^\circ>\varepsilon$
and no summand exceeds $\varepsilon/2$, the sum of products over distinct
ordered pairs is at least $T_k^\circ(T_k^\circ-\varepsilon/2)>\varepsilon^2/2$. By independence,
\begin{equation*}
 \Pp(T_k^\circ>\varepsilon)\le 2^{k+1}\Pp(W>\varepsilon 2^{k/2}/2)
 +\frac{8}{\varepsilon^2}\,2^k\{Q[W\one_{\{D>k\}}]\}^2 .
\end{equation*}
Both terms are summable, proving \eqref{eq:birth-high}. For $2^k\le m<2^{k+1}$
we have $\sqrt{N_m}F_m[L-Y(I_k)]\le 2T_k^\circ$ eventually, almost surely.
By (3) and the $2b$-Lipschitz property of
$y\mapsto y(y\wedge b)$, with $b=\sqrt{N_m}$,
\begin{equation*}
 H_m(b)\le\widehat Q_mY^2(I_k)+2bF_m[L-Y(I_k)] .
\end{equation*}
Together with the lower limit this proves sufficiency.

\subsection{An isolated visit to a high level}

Suppose now that $\sum_d x_dc_d=\infty$, where $c_d=\min\{\lambda_d,g_d\}$.
For large $d$ put $j_d=\lceil\log_2(1/x_d)\rceil$. Then $j_d\to\infty$
and $c_d\le Cj_d$. We may restrict the divergent sum to indices with
\begin{equation}\label{eq:birth-indices}
 d>2j_d,\qquad g_{d-2j_d}\ge c_d/2 .
\end{equation}
Indeed, among indices with $j_d=j$ at most $2j$ violate the first
inequality. For any remaining index violating the second, $g$ crosses
the level $2^{\lfloor\log_2 c_d\rfloor}\in(c_d/2,c_d]$ between $d-2j$ and $d$. There are $O(\log(2+j))$ such powers since $c_d\le Cj$. Each
power is crossed at most once and excludes at most $2j$ indices.
The total discarded mass is at most $C'\sum_j j^2\log(2+j)2^{-j}$.

Fix an integer $R\ge1$ and for the retained indices set
\begin{equation*}
 m_d=\lfloor t_d^2c_d/R\rfloor,\qquad l_d=d-\lfloor j_d/2\rfloor .
\end{equation*}
Since $t_d^2=2^d x_d\ge2^{d-j_d}$, we have $m_d\to\infty$ and
$\lfloor\log_2 m_d\rfloor\ge d-2j_d$ eventually.
In a single cycle consider the event $E_d$ that $D=d$, the first
sojourn at $d$ lasts at least $t_d/2$ and
$\sum_{r=l_d}^d C_{e_r}\le C(d-l_d+1)$. We have
$\Pp(E_d)\ge c2^{-d}$ for a fixed sufficiently large $C$. Indeed,
conditionally on $D=d$, the bound on the number of embedded visits in
Appendix~\ref{app:birth-visits} and Markov's
inequality give the crossing bound with probability at least $1/2$.
Independently the geometric sojourn satisfies its bound with probability
at least $1/2$ since $(1-1/t_d)^{\lceil t_d/2\rceil-1}
\ge 1-(\lceil t_d/2\rceil-1)/t_d$.

For each observation index $i$, take the union of $\{C_i\in E_d\}$
over $d$ with $m_d/2<i\le m_d$. These events are disjoint for fixed $i$
because the maximum is specified exactly. The unions are independent over
$i$ and their probabilities sum to at least a constant times
$\sum_d m_d 2^{-d}=\infty$. Thus infinitely many of them occur, even
though the $m_d$ need not be increasing. On the other hand, the
probability that a cycle in $E_d$ and a different cycle reaching $l_d$
both occur among the first $m_d$ is at most
\begin{equation*}
 m_d^2 h_d h_{l_d}\le C x_d^{3/2}\lambda_d^2 .
\end{equation*}
Since $x_d^{1/2}\lambda_d^2\to0$ and $\sum_d x_d<\infty$, the bound is
summable. The first Borel--Cantelli lemma now shows that almost surely,
for infinitely many $d$, the selected cycle alone determines the counts
from $l_d$ up.

At such $m=m_d$ the sojourn gives $n_d=mF_mN_d\ge t_d/2$. By Cauchy--Schwarz,
\begin{equation*}
 \mathcal R_d=\sum_{r=1}^d\frac1{J_r}
 \ge\frac{(d-l_d+1)^2}{\sum_{r=l_d}^d J_r}\ge c\lambda_d .
\end{equation*}
The fitted edge conductances relative to unit mass at zero are $J_r/m$.
By the hitting probability calculation of Section~7.1
the fitted probability of reaching $d$ is $1/(m\mathcal R_d)$.
Since $\widehat Q_m N_d=n_d/m$, the conditional mean of $N_d$ on
reaching $d$ is $n_d\mathcal R_d$. At least half the mean is contributed
by values at least half the mean. Thus, for $b=\sqrt{N_m}$,
\begin{align*}
 H_m(b)&\ge\widehat Q_m[N_d(N_d\wedge b)]
 \ge\frac{n_d}{2m}\min\{n_d\mathcal R_d/2,b\}\\
 &\ge c'\min\{R\lambda_d/c_d,\sqrt R\}\ge c'\sqrt R .
\end{align*}
Here $b^2\ge mc_d/4$ eventually by \eqref{eq:birth-indices}, and $c'$
is independent of $R$. Intersecting the events of probability one for
all $R$ gives the infinite upper limit. Finally $t_d\ge1$ implies
$\lambda_d\le1+d\log 2$. Taking $g_d=1+d$ gives necessity for the full
second moment as well, completing the proof of Theorem~8.1.\hfill$\square$

\end{document}